\documentclass[11pt]{amsart}
\usepackage{wasysym,eufrak,cite}
\usepackage[bookmarksnumbered, colorlinks, linktocpage, plainpages]{hyperref}
\usepackage{epsfig}
\usepackage{float}
\usepackage{indentfirst}
\usepackage{amsmath}
\usepackage{amsfonts}
\usepackage{amssymb}
\usepackage{amscd,amsthm}
\usepackage{geometry}
\usepackage{mathrsfs}
\usepackage{setspace}
\usepackage{tikz}
\usepackage{leftindex}
\usepackage{booktabs}
\usepackage{tabularx}
\usepackage{array}
\usepackage{multirow}

\usepackage{ragged2e}
\usepackage{extarrows}

\newtheorem{theorem}{Theorem}[section]

\newtheorem{notation}[theorem]{Notation}

\newtheorem{lemma}[theorem]{Lemma}
\newtheorem{proposition}[theorem]{Proposition}
\theoremstyle{definition}
\newtheorem{mydef}[theorem]{Definition}
\newtheorem{example}[theorem]{Example}

\theoremstyle{remark}
\newtheorem{rem}[theorem]{Remark}
\numberwithin{equation}{section}
\newcommand{\abs}[1]{\lvert#1\rvert}
\newcommand\fx[2]{\left<#1,#2\right>}%

\newcommand{\re}{\text{Re}\,}

\newcommand{\spc}{\mathbb{C}}

\newcommand\fsh[1]{\|#1\|}%

\def\R{\mathbb{R}}

\begin{document}
	
	\title[]
	{Decomposition structures and {transfer maps} for hypercomplex operator theory}
	
	\author{Qinghai Huo}

\email[Q.~Huo]{2022800145@hfut.edu.cn}
\address{School of Mathematics,		Hefei University of Technology,		 Hefei 230601, China}

\author{Irene Sabadini}

\email[I.~Sabadini]{irene.sabadini@polimi.it}
\address{Politecnico di Milano, Dipartimento di Matematica, Via E. Bonardi 9, 20133 Milano, Italy}

\author{Zhenghua Xu}

\email[Z.~Xu]{zhxu@hfut.edu.cn}
\address{School of Mathematics,		Hefei University of Technology,		 Hefei 230601, China}

\date{}


\thanks{Q. Huo is  supported  partially by  the Fundamental Research Funds for the Central Universities (No. JZ2025HGTB0171) and China Scholarship Council (No. 202506690055).  Z. Xu is partially supported by   Fundamental Research Funds for the Central Universities (No. JZ2025HGTG0250) and China Scholarship Council (No. 202506690052).}

\begin{abstract}
	We develop a transfer method from complex-linear operators to the class of operators commuting with an anti-linear operator \(J\), based on a decomposition structure \((J,\Pi)\) on a complex Banach space \(V\). By a decomposition structure we mean that \(J\) is an anti-linear isometry with \(J^2=\epsilon\mathcal I\), \(\epsilon\in\{\pm1\}\), and \(\Pi\) is a bounded complex projection such that  $\ker \Pi=J\Pi(V)$. The method is general and is implemented by two canonical maps, called extension  and lifting maps. Within the \(J\)-commuting operator class, they are uniquely characterized by \(\operatorname{ext}_{\Pi}(T)\Pi=T\Pi\) and \(\Pi\operatorname{lif}_{\Pi}(T)=\Pi T\), respectively. In the bounded setting, both transfer  maps are real-linear retractions onto the \(J\)-commuting operator class. Under extension, the transferred scalar acts on the right of the operator, whereas under lifting it acts on the left; this difference in ordering reflects the noncommutativity.
	
Firstly, transferring the complex resolvent and the Riesz--Dunford calculus recovers the standard left and right \(S\)-resolvents and \(S\)-functional calculi in the quaternionic and Clifford settings. More importantly, the same transfer method applies to spectral resolutions and spectral operators, yielding transferred spectral measures, spectral integration, and scalar--radical decompositions.	
Our results hold  for general Clifford algebras \(\mathbb R_{p,q}\), with \(q\geqslant1\) and \(p+q\geqslant2\).

\end{abstract}

\maketitle

\tableofcontents

\section{Introduction}

\subsection{Motivation and aim of the paper}
Let \(V\) be a complex Banach space endowed with an anti-linear operator \(J\) {and  denote by $\mathcal B(V)$ the set of all bounded linear operators on $V$},  let
\[
\mathcal B_J(V):=\{T\in\mathcal B(V):TJ=JT\}
\]
denote the class of bounded operators {commuting with $J$}. A basic difficulty in working in this set is that natural constructions in \(\mathcal B(V)\), the complex operator algebra, need not remain in \(\mathcal B_J(V)\). The purpose of this paper is to introduce a general transfer method which, starting from complex operator-theoretic constructions in \(\mathcal B(V)\), canonically brings the resulting objects back into \(\mathcal B_J(V)\). The method is based on the so-called decomposition structure \((J,\Pi)\) and on two associated transfer maps, called extension and lifting. Well-developed theories such as the \(S\)-functional calculus, spectral measures, or Dunford spectral-operator theory  serve as test theories for the transfer method: they allow us to verify that resolvents, functional calculi, spectral measures, and spectral decompositions can be recovered from complex operator theory by the same structural procedure. However, as we shall discuss below, the scope of the method is not restricted to these examples; its purpose is to provide a general way of transferring operator-theoretic constructions from \(\mathcal B(V)\) to the {\(J\)-commuting} setting whenever the natural complex construction leaves the class \(\mathcal B_J(V)\).

Quaternionic and Clifford operator theories contain several functional calculi and spectral constructions whose defining formulas share a common structure: resolvent kernels built from
\(Q_s(T)^{-1}=(T^2-2\operatorname{Re}(s)T+|s|^2\mathcal I)^{-1}\),
combined with a factor containing a scalar placed either to the right or to the left of the operator.
The universality theorem of Colombo--Gantner--Kimsey--Sabadini places the \(S\)-functional calculus in a broad class of Banach modules over associative real algebras \cite{Colombo2022adv}. This suggests a structural question: \emph{is there a common operator-theoretic method by which complex constructions pass to these hypercomplex settings?} The main contribution of this paper is an affirmative answer to this question for complex Banach spaces carrying a decomposition structure \((J,\Pi)\). Rather than starting from specific Cauchy kernels or from a specific functional calculus, we isolate the structural tools which allow complex operator-theoretic constructions to be transferred to hypercomplex settings.

The modern \(S\)-functional calculus grew out of the work of Colombo,
Sabadini, Struppa and collaborators on noncommutative functional
calculus and slice hyperholomorphicity
\cite{Colombo2008funcalculus,Colombo2009IsraelJM,
	Colombo2009onsome,colombo2010JGP,colombo2011noncomfunctcalculus, Gantner2018bookSspec, Gantner2019bookSclosed}.
Its scope was subsequently enlarged substantially, see e.g. the
universality theorem recalled above. On the spectral-theorem
side, see the survey \cite{ColSabOT2026}, quaternionic normal operators have been studied through the
\(S\)-spectral theorem of Alpay--Colombo--Kimsey \cite{Alpay2016JMP}, and,
in the Clifford setting, through the normal spectral theorem of
Colombo--Kimsey \cite{Colombo2022AMPCliffordNormal} while quaternionic projection-valued measures
are studied in Ghiloni--Moretti--Perotti
\cite{ghiloni2013slicefct,Ghiloni2017RMPsronopvm}. Earlier complex
reductions and spectral systems go back to Viswanath
\cite{Viswanath1969PhD,Viswanath}, while Gantner developed an intrinsic,
one-sided spectral theory and spectral operator theory of quaternionic
spectral operators \cite{Gantner2020MAMSintr}. These works are the
starting point and comparison framework for the present paper.

A further motivation comes from octonionic analysis.

	The study of octonionic functional analysis dates back
	to the work of Goldstine and Horwitz on Hilbert spaces
	with nonassociative scalars
	\cite{goldstine1964hilbert,goldstine1964hilbert2}.
	More recent developments have established para-linearity \cite{huoqinghai2020nonass}
	as a natural counterpart of linearity in octonionic
	functional analysis, leading to octonionic versions of
	the Riesz representation and Hahn--Banach theorems,
	as well as spectral results for self-adjoint
	para-linear operators
	\cite{huoqinghai2022Riesz,huo2025BLMSHB,
		huoqinghai2025Oselfadjoint}.

The $S$-spectrum approach has led to a very successful
theory of hypercomplex functional calculus, but its
extension to the octonions meets substantial obstacles,
which are mainly due to nonassociativity: several
algebraic identities underlying the traditional
$S$-resolvent approach, in particular those involving
products of scalar multiplications and operators,
have no direct octonionic counterpart.

However, unlike the  $S$-functional calculus
construction, the transfer-based approach developed
in this paper can be applied to the octonionic setting
to obtain an octonionic Riesz--Dunford functional
calculus, as shown in our recent work
\cite{Huo2026RieszDunford}.
	Moreover, the resulting octonionic spectra need not
	be axially symmetric and therefore cannot, in general,
	be described by the  quadratic
	$S$-spectral construction.
This was one of the main reasons for developing the
transfer method systematically,
at an abstract level in the associative setting
	considered here.

\subsection{Decomposition structures and transfer maps} To formulate the transfer method, let \((J,\Pi)\) be a pair on a complex
Banach space \(V\), where \(J\) is an anti-linear isometry with
\[
J^2=\epsilon\mathcal I,\qquad \epsilon\in\{1,-1\},
\]
and \(\Pi\) is a bounded complex projection satisfying
\[
 \ker \Pi=J\Pi(V).
\]
We call \((J,\Pi)\) a \emph{decomposition structure}. Associated with it
are two canonical transfer maps defined by
\[
\operatorname{ext}_{\Pi}(A)=A\Pi+\epsilon JA\Pi J,
\qquad
\operatorname{lif}_{\Pi}(A)=\Pi A+\epsilon J\Pi AJ.
\]
They are characterized by complementary uniqueness properties:
\(\operatorname{ext}_{\Pi}(A)\) is the unique operator commuting with \(J\)
which has the same restriction to \(\Pi(V)\) as \(A\), whereas
\(\operatorname{lif}_{\Pi}(A)\) is the unique such operator with the same
\(\Pi\)-projected output. Equivalently, within the \(J\)-commuting operator
class they are uniquely characterized by
\[
\operatorname{ext}_{\Pi}(A)\Pi=A\Pi,
\qquad
\Pi\operatorname{lif}_{\Pi}(A)=\Pi A;
\]
see Proposition~\ref{prop:transfer universal}. Thus extension and lifting
are the two canonical ways of transferring a complex operator to the
\(J\)-commuting class. In the bounded setting both maps are real-linear retractions of \(\mathcal B(V)\) onto \(\mathcal B_J(V)\) (Lemma~\ref{lem:ext bd  proj}), and they commute with bounded intertwiners preserving the decomposition structures (Proposition~\ref{prop:transfer naturality}).

For \(s\in\spc\), the two transfer maps agree on the scalar operator
\(s\mathcal I\), and we write
\[
s_{\Pi}
:=
\operatorname{ext}_{\Pi}(s\mathcal I)
=
\operatorname{lif}_{\Pi}(s\mathcal I);
\]
see Lemma~\ref{lem:spi}. In particular,
\[
(\sqrt{-1}_{\Pi})^2=-\mathcal I.
\]
Moreover,
\[
\operatorname{ext}_{\Pi}(sA)
=
\operatorname{ext}_{\Pi}(A)s_{\Pi},
\qquad
\operatorname{lif}_{\Pi}(sA)
=
s_{\Pi}\operatorname{lif}_{\Pi}(A);
\]
see Lemma~\ref{lem:spi product}. Thus extension and lifting transfer the
same complex scalar action with opposite operator ordering. This distinction
becomes relevant in the noncommutative quaternionic and Clifford setting.

The advantage of this point of view is already visible at the resolvent
level. The abstract calculation of Lemma~\ref{lem:s-T ext lif} gives
\begin{equation}\label{eq:intro abstract resolvent transfer}
	\operatorname{ext}_{\Pi}(z-T)^{-1}
	=
	Q_z(T)^{-1}(\bar z_{\Pi}-T),
	\qquad
	\operatorname{lif}_{\Pi}(z-T)^{-1}
	=
	(\bar z_{\Pi}-T)Q_z(T)^{-1}.
\end{equation}
The two formulas display the same opposite ordering already exhibited by
the above scalar-transfer identities. In quaternionic and Clifford
settings, the two expressions in
\eqref{eq:intro abstract resolvent transfer} become the  left and
right \(S\)-resolvents.

\subsection{Transfer of the holomorphic functional calculus}\label{subsec:1.3}
 The same transfer principle applies to the Riesz--Dunford functional
calculus. For \(T\in\mathcal B_J(V)\) and a function \(f\) holomorphic on
a neighborhood of \(\sigma(T)\), we define the transfer calculi as
\[
f_{\operatorname{ext}_{\Pi}}(T)
:=
\operatorname{ext}_{\Pi}(f(T)),
\qquad
f_{\operatorname{lif}_{\Pi}}(T)
:=
\operatorname{lif}_{\Pi}(f(T));
\]
see Definition~\ref{def:fextflif}. Applying the extension and lifting maps
to the complex Riesz--Dunford calculus yields the established left and right
\(S\)-functional-calculus formulas, while for intrinsic functions both
constructions reduce to the complex calculus on each slice. The
transferred formulas and their basic algebraic properties are given in
Theorem~\ref{thm:dunf bd}. Thus the \(S\)-functional calculus is a concrete test for the transfer method: its left (resp. right) version is exactly the image of the complex calculus under extension (resp. lifting), and the position of the scalar in the left and right \(S\)-resolvents is precisely the operator ordering described in Lemma \ref{lem:spi product}.

Quaternionic spaces provide the basic example. After choosing
orthogonal imaginary units \(i\) and \(j\), right multiplication by \(j\)
becomes the anti-linear operator \(J\) on the complex slice \(\mathbb C_i\).
For Clifford algebras we work with \(\mathbb R_{p,q}\) under the
standing assumptions
\[
q\geqslant1,\qquad p+q\geqslant2.
\]
These hypotheses guarantee the existence of a negative unit \(1\)-vector defining a complex
slice and an orthogonal nonisotropic direction defining the required
anti-linear symmetry. The resulting mixed-signature framework allows
both signs \(J^2=\pm\mathcal I\).

The transfer viewpoint makes precise how much left scalar multiplication is required by each functional calculus. On the one hand, for intrinsic functions the transferred operator coincides, on any slice \(\mathbb C_i\), with the complex Riesz--Dunford operator \(\widetilde h(T_i)\), which is right quaternionic linear and independent of \(i\) (Lemma~\ref{lem:intrinsic slice reduction}). Hence the intrinsic \(S\)-functional calculus depends only on the one-sided (right) module structure; this is consistent with Gantner's one-sided theory \cite{Gantner2020MAMSintr}, and here it follows directly from the complex calculus. On the other hand, the left \(S\)-functional calculus of a nonintrinsic slice hyperholomorphic function requires the left multiplications by all quaternions (or Clifford numbers), which are needed to recombine the complex components of the function; this is why the functional-calculus part is developed under two-sided module hypotheses. Between these two extremes, the transfer maps themselves only require a compatible left \(\mathbb C_i\)-action: on a right \(\mathbb H\)-module with a bounded left \(\mathbb C_i\)-action commuting with the right multiplication, \(\operatorname{ext}_{\Pi_i}\) and \(\operatorname{lif}_{\Pi_i}\) are retractions of \(\mathcal B(V_{\mathbb C_i})\) onto the right \(\mathbb H\)-linear operators (Remark~\ref{prop:left C right H}). Consequently, every \(\mathbb C_i\)-valued holomorphic function on a neighbourhood of the slice spectrum gives rise to right \(\mathbb H\)-linear operators through extension and lifting, that is, to a \(\mathbb C_i\)-valued \(S\)-functional calculus on left-\(\mathbb C_i\), right-\(\mathbb H\) bimodules, without any full left quaternionic multiplication. A full left \(\mathbb H\)-multiplication is an additional datum which is not determined by the decomposition structure (Proposition~\ref{prop:not full H left mult}). In this sense, our results may be viewed as a further development of Gantner's approach, and they clarify the algebraic requirements underlying the different functional calculi.

\subsection{Transfer of  spectral resolutions and spectral operators}
An important feature of our method is that it is not tied to
holomorphic contour integrals. If a complex spectral operator commuting
with \(J\) has resolution of the identity \(E\), the covariance of \(E\)
under \(J\) allows the spectral data to be transferred through the same
structure. More precisely, the complex resolution produces the corresponding
half-plane and axially symmetric spectral measures
(see Theorem~\ref{thm:spectral op thm}), and the associated spectral
integrals are transferred by the extension and lifting maps
(see Lemma~\ref{lem:spectral integral transfer}). In particular, the
scalar-type representation transfers accordingly
(see Theorem~\ref{thm:scalar type transfer}).

	To describe this transfer explicitly, put
	$V_0:=\operatorname{Ran}E(\mathbb R)$ and
	$V_1:=\operatorname{Ran}E(\spc\setminus\mathbb R)$.
	Then $V=V_0\oplus V_1$, and the spectral projection
	$\Pi_E:=E(\spc^+)|_{V_1}$ determines a decomposition
	structure $(J|_{V_1},\Pi_E)$ on $V_1$
	(see Theorem~\ref{thm:spectral J1Pi thm}).
	For an operator $A=A_0\oplus A_1$ preserving
	$V_0$ and $V_1$, the corresponding spectral extension
	and lifting maps are defined by

\[
\begin{aligned}
	\operatorname{ext}_E(A)
	&:=A_0\oplus\operatorname{ext}_{\Pi_E}(A_1),\\
	\operatorname{lif}_E(A)
	&:=A_0\oplus\operatorname{lif}_{\Pi_E}(A_1).
\end{aligned}
\]
In particular, the induced
	complex scalar operator is
	$s_E:=s\mathcal I_{V_0}\oplus s_{\Pi_E}$.
The basic properties of the extension and lifting maps,
including uniqueness, scalar-ordering identities, and
compatibility with operator products, carry over to
$\operatorname{ext}_E$ and $\operatorname{lif}_E$
in the corresponding spectral setting
(see Lemmas~\ref{lem:uniquen extE}
and~\ref{lem:extE prop}).

	The extension and lifting maps coincide on the spectral
	projections $E(\Delta)$,  and give rise to two
	$\mathcal B_J(V)$-valued spectral measures:
	$\widetilde E$ on the Borel sets of  closed upper half-plane  $\mathscr B(\spc^{\geqslant})$
	and $E_S$ on conjugation-invariant Borel sets $\mathscr B_S(\spc)$;
	see Section~\ref{sec:abstract spectral theory}.

The transfer persists for the scalar--radical decomposition. If
\(T\in\mathcal B_J(V)\) is a spectral operator with radical part \(N\)
and resolution of the identity \(E\), then for every function \(f\)
holomorphic on a neighborhood of \(\sigma(T)\),
\[
\begin{aligned}
	f_{\operatorname{ext}_E}(T)
	&=
	\sum_{n=0}^{\infty}\frac{N^n}{n!}
	\int_{\spc^{\geqslant}}
	d\widetilde E(s)\,(f^{(n)}(s))_E,\\
	f_{\operatorname{lif}_E}(T)
	&=
	\sum_{n=0}^{\infty}\frac{1}{n!}
	\int_{\spc^{\geqslant}}
	(f^{(n)}(s))_E\,d\widetilde E(s)\,N^n,
\end{aligned}
\]
where both series converge in the uniform operator topology; see
Theorem~\ref{thm:Dunford ext lif}.

	In this spectral setting, the two transferred operators coincide:
	\[
	f_{\operatorname{ext}_E}(T)
	=
	f_{\operatorname{lif}_E}(T).
	\]
That is, the extension and lifting formulas retain their respective
operator orderings, but yield the same operator in this spectral setting.

\subsection{Structural consequences}

In this paper, we show that resolvents, functional calculi, spectral measures and spectral
decompositions arise from the same pair of transfer maps rather than as
unrelated constructions. The relation may be summarized as follows:

\begin{table}[htbp]
	\centering
	\caption{{Transfer of complex spectral objects to hypercomplex operator theory}}
	\label{tab:complex_hypercomplex_transfer}
	
	\renewcommand{\arraystretch}{2.75}
	\setlength{\tabcolsep}{6pt}
	
	\begin{tabular}{
			|>{\centering\arraybackslash}m{0.27\textwidth}
			|>{\centering\arraybackslash}m{0.18\textwidth}
			|>{\centering\arraybackslash}m{0.46\textwidth}|}
		\hline
		
		\textbf{Complex object}
		&
		\textbf{Transfer map}
		&
		\textbf{Hypercomplex object}
		\\
		\hline
		
		\multirow{2}{*}{
			\shortstack{
				resolvent operator\\
				$(s-T)^{-1}$}}
		&
		$\operatorname{ext}_{\Pi}$
		&
		$S_L^{-1}(s,T)$
		\\
		\cline{2-3}
		
		&
		$\operatorname{lif}_{\Pi}$
		&
		$S_R^{-1}(s,T)$
		\\
		\hline
		
		\multirow{2}{*}{
			\shortstack{
				Riesz--Dunford\\
				functional calculus\\
				$f(T)$}}
		&
		$\operatorname{ext}_{\Pi}$
		&
		left $S$-functional calculus
		$f_{\operatorname{ext}_{\Pi}}(T)
		:=\operatorname{ext}_{\Pi}(f(T))$
		\\
		\cline{2-3}
		
		&
		$\operatorname{lif}_{\Pi}$
		&
		right $S$-functional calculus
		$f_{\operatorname{lif}_{\Pi}}(T)
		:=\operatorname{lif}_{\Pi}(f(T))$
		\\
		\hline
		
		\shortstack{
			spectral operator $T$\\
			with resolution $E$}
		&
		\shortstack{
			$E$ induces\\
			$\operatorname{ext}_{E}$ and $\operatorname{lif}_{E}$}
		&
		$\widetilde E(\Delta)
		=\operatorname{ext}_{E}(E(\Delta))
		=\operatorname{lif}_{E}(E(\Delta))$
		\par
		$=E([\Delta])$,
		$\Delta\in\mathscr B(\spc^{\geqslant})$
		\\
		\hline
		
		\multirow{2}{*}{
			$\displaystyle\int_{\spc} f(s)\,dE(s)$}
		&
		$\operatorname{ext}_{E}$
		&
		$\displaystyle
		\int_{\spc^{\geqslant}}
		d\widetilde E(s)\,f(s)_E$
		\\
		\cline{2-3}
		
		&
		$\operatorname{lif}_{E}$
		&
		$\displaystyle
		\int_{\spc^{\geqslant}}
		f(s)_E\,d\widetilde E(s)$
		\\
		\hline
		
	\end{tabular}
\end{table}

A further application of the transfer-based approach
is to the octonionic setting, where the classical
$S$-resolvent construction does not directly extend.
Since the transfer method does not rely on the specific algebraic
identities of the \(S\)-resolvent approach, but only on a decomposition
structure and on the two transfer maps, it is suited to be adapted
to settings in which those identities fail.

	This adaptability is demonstrated by the octonionic functional
	calculus developed in \cite{Huo2026RieszDunford}, where the transfer
	constructions require suitable modifications involving para-linear
	operators and their extension and lifting procedures.

 As discussed in Subsection~\ref{subsec:1.3},
	the transfer framework further clarifies why intrinsic
	functional calculus can be developed on one-sided
	quaternionic modules, as in Gantner's theory
	\cite{Gantner2020MAMSintr}, while more general
	functional calculi require additional left scalar structures.
{
	These scalar requirements are summarized in
	Table~\ref{tab:scalar-structures}.
	
	\begin{table}[htbp]
		\centering
			\renewcommand{\arraystretch}{1.6}
		\setlength{\tabcolsep}{6pt}
		\caption{Module structures for quaternionic functional calculi.}
		
		\begin{tabular}{
				|>{\centering\arraybackslash}m{0.44\textwidth}
				|>{\centering\arraybackslash}m{0.46\textwidth}|}
			\hline
			\textbf{Construction}
			& \textbf{Module structure} \\
			\hline
			intrinsic calculus
			& right $\mathbb H$-modules \\
			\hline
			$\mathbb C_i$-valued calculus (transfer calculus)
			& left-\(\mathbb C_i\), right-\(\mathbb H\) bimodules \\
			\hline
			general $\mathbb H$-valued  calculus ($S$-functional calculus)
			& $\mathbb H$-bimodules \\
			\hline
		\end{tabular}
		
			\label{tab:scalar-structures}
\end{table}}

Spectral theory for quaternionic normal operators has been developed along two different lines. In the spectral-system approach, which goes back to Viswanath \cite{Viswanath1969PhD,Viswanath} and was developed by Alpay-Colombo-Kimsey \cite{Alpay2016JMP} and further elaborated by Gantner \cite{Gantner2020MAMSintr}, an operator is described by a spectral measure on the axially symmetric Borel sets together with an imaginary operator, without requiring a left multiplication. In the approach of Ghiloni--Moretti--Perotti \cite{ghiloni2013slicefct,Ghiloni2017RMPsronopvm}, a left quaternionic multiplication is also needed for a right quaternionic Hilbert space, and the spectral representation is expressed through an intertwining quaternionic projection-valued measure. The transfer method provides a common structural explanation of the two approaches.

Let \(T\in\mathcal B_J(V)\) be a spectral operator with resolution of the identity \(E\), and set \(V_1=\operatorname{Ran}E(\spc\setminus\mathbb R)\). The spectral projection \(E(\spc^+)\) defines a decomposition structure only on the nonreal spectral subspace \(V_1\) (Theorem~\ref{thm:spectral J1Pi thm}). In a Hilbert space the decomposition structure extends from \(V_1\) to the whole space \(V\) (Theorem~\ref{thm:hilbert spectral op thm}); the corresponding compatible complex structure is then defined on all of \(V\) and plays the role of left multiplication by an imaginary unit in the second approach. Schematically,
\[
\begin{aligned}
	\text{Banach space }V:\quad
	&\text{transfer on }V_1
	&\quad&\longleftrightarrow\quad
	\text{spectral-systems approach},\\
	\text{Hilbert space }V:\quad
	&\text{transfer on }V
	&\quad&\longleftrightarrow\quad
	\text{left-quaternionic-multiplication approach}.
\end{aligned}
\]
This explains both the common features and the differences of the two theories. In both cases the spectral measure on the closed upper half-plane and the spectral measure on axially symmetric Borel sets are obtained by transferring the classical complex spectral measure (Theorem~\ref{thm:spectral op thm}).

This method applies also to general
Clifford algebras $\mathbb R_{p,q}$, with
$q\geqslant 1$ and $p+q\geqslant 2$, and allows to develop
a spectral-operator theory on right Banach
$\mathbb R_{p,q}$-modules without requiring
left Clifford multiplication. We characterize
Clifford spectral operators in terms of their
complex slice realizations, establish the
uniqueness and reconstruction of the associated
spectral systems, and obtain slice-independent
Dunford scalar--radical decompositions
(see Theorems~\ref{thm:Clifford spectral operator}
and~\ref{thm:Clifford Dunford realization}).

The principal contribution of this paper is the
development of the transfer method itself, rather
than another construction of an existing functional calculus. The
quaternionic and Clifford $S$-functional calculi
provide concrete applications through which the
method can be examined and its effectiveness
demonstrated. More importantly, the fact that the
same method applies to Dunford spectral-operator
theory, which involves spectral measures and
spectral integration rather than holomorphic
contour integrals, shows that its scope extends
beyond functional calculus. The underlying
decomposition structures and transfer maps are
not tied to these particular applications, and
we expect that they may also be useful in other
parts of operator theory, such as operator
semigroups and the theory of sectorial operators.
These further applications are left for future
investigation.

\bigskip

\textbf{Plan of the paper.} Section~2 develops decomposition
structures and the abstract extension and lifting maps. Section~3
transfers the complex holomorphic functional calculus. Section~4 gives
the quaternionic and Clifford realizations and identifies the transferred
resolvents and calculi with the established \(S\)-resolvents and
\(S\)-functional calculi. Section~5 develops the transfer of spectral
measures and bounded spectral operators. Section~6 gives the quaternionic
and Clifford spectral realizations, including the right-module
\(\mathbb R_{p,q}\) spectral-operator theory and its relation to
the established normal Hilbert-space theories.

\section{{Decomposition structures on complex Banach spaces}}
We begin this section	by collecting some basic terminology and notations.
	\begin{notation}\label{nota:prelim}
		Let	$\spc$ be the standard  field of complex numbers and denote by $\sqrt{-1}$ the imaginary unit of $\spc$ to   clearly distinguish it from imaginary units in algebras.
		
		Let $X,Y$ be two complex Banach spaces and $T:X\to Y$ be a real linear operator. The norm of
		$T$ is defined as $$\fsh{T}:=\sup_{\|x\|=1}\fsh{Tx}.$$ $T$ is said to be bounded if $\fsh{T}<+\infty$. The set of all bounded \textbf{complex} linear operators from $X$ to $Y$ is denoted by $\mathcal{B}(X,Y)$ and we set $\mathcal{B}(X):=\mathcal{B}(X,X)$. The set of all bounded \textbf{real} linear operators from $X$ to $Y$ is denoted by $\mathcal{B}_{\R}(X,Y)$ and  $\mathcal{B}_{\R}(X):=\mathcal{B}_{\R}(X,X)$.

		An \textbf{unbounded complex linear operator} from $X$ to $Y$ is a pair $(T, \mathcal{D}(T))$, where $\mathcal{D}(T) \subseteq X$ is a complex linear subspace and $T \colon \mathcal{D}(T) \to Y$ is a complex linear map. {The set of all unbounded complex linear operators from $X$ to $Y$ is denoted by $\mathcal{U}(X,Y)$ and denote $\mathcal{U}(X):=\mathcal{U}(X,X)$.}
		An unbounded operator $T \colon \mathcal{D}(T) \to Y$ is called \textbf{densely defined} if its domain is a dense subspace of $X$. It is called \textbf{closed} if its graph, defined by
		\[
		\operatorname{graph}(T) := \{(x, Tx) \mid x \in \mathcal{D}(T)\},
		\]
		is a closed linear subspace of $X \times Y$ with respect to the product topology.
		The set of all closed complex linear operators from $X$ to $Y$ is denoted by $\mathcal{K}(X,Y)$ and denote $\mathcal{K}(X):=\mathcal{K}(X,X)$. The set of all closed \textbf{real} linear operators from $X$ to $Y$ is denoted by $\mathcal{K}_{\R}(X,Y)$ and denote $\mathcal{K}_{\R}(X):=\mathcal{K}_{\R}(X,X)$.

		Denote by $\mathcal {I}_{X}$, or just $\mathcal {I}$ when no confusion arises,  the identity operator on $X$. 	
		Define
		$$(sT)(v):=sTv=T(sv), \qquad s\in \spc, v\in \mathcal{D}(T).$$
		That is,  $s$  can be regarded as the operator $s\mathcal I $ when  operating in the space of operators. In the sequel, we shall  write $s\mathcal I+T $  as $s+T$.
		
		A real linear operator $T:X\to Y$ is called \textbf{anti-linear} if
		\begin{eqnarray}
			T(sx+y)&=&\overline{s}Tx+Ty,\qquad s\in \spc, x,y\in X.
		\end{eqnarray}
		A complex linear operator $T:X\to X$ is said to be a  \textbf{complex structure operator} if
		$$T^2=- \mathcal {I}.$$

	\end{notation}

	\subsection{$\epsilon$-conjugations}
	We first examine the spectral consequences of an anti-linear
	symmetry \(J\) satisfying \(J^2=\pm\mathcal I\).
	For operators commuting with \(J\), this symmetry yields
	conjugation invariance of the complex spectrum and ensures
	that the intrinsic holomorphic functional calculus preserves
	commutation with \(J\).
	General holomorphic functions need not have this property,
	which motivates the transfer constructions developed below.

	Recall the notion of anti-linear operator in Notation \ref{nota:prelim}.
	\begin{mydef}[$\epsilon$-conjugations]\label{def:Q str}
		Let $V$ be a complex Banach space and $\epsilon=\pm 1$. An anti-linear operator $J$
		is said to be  an \textbf{$\epsilon$-conjugation operator} if
		\begin{eqnarray}
			J^2&=&\epsilon \mathcal{I},  \\
			\fsh{Ju}&=&\fsh{u}, \qquad u\in V.
		\end{eqnarray}
{The  number $\epsilon=\pm 1$ is called the type of  $J$.}
	\end{mydef}
	\begin{rem}\label{rem:e conj}
{The terminology should be compared with two standard notions.
For $\epsilon=1$, an anti-linear isometric involution is the usual
\emph{conjugation} on a complex Hilbert space; this is the convention used, for
example, in the theory of complex symmetric operators \cite{Garcia2006TAMS}.
Conjugations on complex Banach spaces were studied explicitly by Ch\={o} and
Tanahashi \cite{Cho2018SMJ}.  The case $\epsilon=-1$ is different: it is the
anti-linear ``quaternionic-structure'' relation $J^2=-\mathcal I$, and such a
$J$ is not a conjugation in the standard involutive sense.  We use the common
term $\epsilon$-conjugation only to treat the two signs in a unified way.}

{Two elementary observations are useful. First, if $J^2=\epsilon
\mathcal I$ with $\epsilon=\pm1$ and $\|Jv\|=C\|v\|$ for a constant $C>0$ and
all $v$, then
\[
 \|v\|=\|J^2v\|=C^2\|v\|,
\]
so $C=1$. Thus a constant norm-scaling compatible with $J^2=\pm \mathcal I$ gives
necessarily an isometry. Second, if an anti-linear operator satisfies
$J^2=\lambda\mathcal I$ for some $\lambda\in\mathbb C$, then anti-linearity
gives
\[
 J^3=J(\lambda \mathcal I)=\bar\lambda J,
 \qquad
 J^3=(\lambda \mathcal I)J=\lambda J.
\]
Since $J$ is invertible whenever $\lambda\ne0$, it follows that
$\lambda=\bar\lambda$.  If $J$ is moreover an isometry, then
$|\lambda|=1$, hence $\lambda=\pm1$.}

Throughout this paper, we use the term
$\epsilon$-conjugation for either type $\epsilon\in\{1,-1\}$.
When a particular type is required, we specify it explicitly.
\end{rem}
	\begin{notation}\label{nota:BJV}
		Let $V$ be a complex Banach space and  $J$ be a \textbf{bounded real linear} operator.
{Recall the notation $\mathcal{B}(V)$ (resp. $\mathcal{U}(V)$) for the set of bounded (resp. unbounded) operators in Notation \ref{nota:prelim}.} 	We denote
		\begin{eqnarray}
			\mathcal{B}_J(V):=\{T\in\mathcal{B}(V):TJ=JT \}\\
			\mathcal{U}_J(V):=\{T\in\mathcal{U}(V):  TJ=JT \}.
		\end{eqnarray}
		
		Note that $\mathcal{B}_J(V)$ is only a real subalgebra of the operator algebra $\mathcal{B}(V)$. That is, $\mathcal{B}_J(V)$ is closed only under real linear combinations and products of operators in $\mathcal{B}_J(V)$. Generally, the complex multiple of an operator  in $\mathcal{B}_J(V)$ may fail to commute with $J$.
		
		We remark that for any $T\in\mathcal{U}_J(V)$, from $TJ=JT$ we deduce that
		$$\mathcal{D}(TJ)=\mathcal{D}(JT).$$
		Since $J$ is defined on the whole space $V$, we have $\mathcal{D}(JT)=\mathcal{D}(T)$ and
		$$\mathcal{D}(TJ)=\{x\in V: Jx\in \mathcal{D}(T)\}.$$
		So comparing the domains, we conclude from $J^2=\pm \mathcal I$  that
			$$J (\mathcal{D}(T))=\mathcal{D}(T).$$

	\end{notation}
	\begin{example}
{	\begin{enumerate}
			\item 	Let $V$ be $\mathbb C^n$ with the Euclidean norm. Define $Jv=\overline{v}$. Then $J$ is an $\epsilon$-conjugation of type $\epsilon=1$.
			\item 	Let \(V=\mathbb H^n\), equipped with the Euclidean norm and regarded as a complex Banach space via the complex structure induced by right multiplication
			\[
			R_i:v\mapsto vi,
			\]
			for some imaginary unit \(i\in\mathbb S:=\{i\in \mathbb H: i^2=-1\}\).  Let \(j\in\mathbb S\) satisfy \(ij=-ji\), and define
$			Jv=vj.$
			Then \(J\) is an \(\epsilon\)-conjugation of type \(\epsilon=-1\).
		\end{enumerate}}

	\end{example}

	\begin{notation}[Spectrum]\label{nota:Sspe}
		Let $V$ be a complex Banach space and $T$ be a closed operator. 		
		We 		 define the  resolvent set and the spectrum of $T$ as
		$$\rho(T):=\{s\in \spc: s-T \text{ is invertible}\},\qquad \sigma(T):=\spc\setminus \rho(T).$$
		We	remark that  since $T$ is closed,  $(s-T)^{-1}$ also  has a closed graph when $s\in \rho(T)$. It follows from the Closed Graph Theorem that $(s-T)^{-1}$ is bounded. Thus $\rho(T)=\{s\in \spc: (s-T)^{-1} \in \mathcal{B}(V)\}.$

		Denote for any $s\in \spc$ that
		$$Q_s(T):=T^2-2\re (s) T+|s|^2\mathcal I:\mathcal{D}(T^2)\to V.$$	
		Here 	$\mathcal{D}(T^2)$ is defined as
		\begin{eqnarray}\label{eqdef:DT2}
			\mathcal{D}(T^2):=\{x\in \mathcal{D}(T):Tx\in \mathcal{D}(T)\}.
		\end{eqnarray}	
		We define the \textbf{complex $S$-resolvent} set of $T$ as
		\[
		\rho_{S,\spc}(T) := \bigl\{s \in \spc : Q_s(T) \text{ is invertible}\bigr\}
		\]
		and the \textbf{complex $S$-spectrum} of $T$ as
		\[
		\sigma_{S,\spc}(T) := \mathbb{C} \setminus \rho_{S,\spc}(T).
		\]

		For a closed operator $T$, the operator $T^2$ need not be closed, so the closedness of $Q_s(T)$ does not follow automatically. Consequently, boundedness of $Q_s(T)^{-1}$ is not immediate from the Closed Graph Theorem. We prove below that $Q_s(T)^{-1}\in\mathcal B(V)$ for every $s\in\rho_{S,\spc}(T)$, so the present definition agrees with \cite{colombo2011noncomfunctcalculus}.
 The subscript $\spc$ is used  to distinguish from  the standard symbol of  $S$-spectrum.
	\end{notation}
	Recall Definition \ref{def:Q str} and Notations \ref{nota:BJV} and \ref{nota:Sspe}. It turns out that the spectrum of a closed operator commuting with $J$ coincides with its $S$-spectrum.
	\begin{theorem}\label{thm:sigT=sigST}
		Let $V$ be a complex Banach space endowed with an {$\epsilon$-conjugation} $J$.  Then for any closed operator $T$ satisfying $TJ=JT$, we have  $\sigma(T)=\sigma_{S,\spc}(T)$.
		
		Moreover, for $s\in \rho(T)$, we have $({s}-T)^{-1},Q_s(T)^{-1}\in \mathcal{B}(V)$ and
		\begin{eqnarray}
			\|({\overline{s}}-T)^{-1}\|&=&\|({s}-T)^{-1}\|;\\
			\|Q_s(T)^{-1}\|&\leqslant& 	\|(s-T)^{-1}\|^2.
		\end{eqnarray}
	\end{theorem}
	To prove this theorem, we need to establish some  lemmas, which are also useful in other places.

	\begin{lemma}\label{lem:spec coincide}
	Let \(V\) be a complex Banach space endowed with an \(\epsilon\)-conjugation \(J\). Suppose that \(T\in\mathcal U_J(V)\). Then, for every \(s\in\spc\),
	\begin{eqnarray}
		(s-T)J&=&J(\overline{s}-T),\label{eq:Rs-T=RJRSbar}\\
		Q_s(T)J&=&JQ_s(T),\label{eq:QsTJ=JQsT}\\
		Q_s(T)
		=(s-T)(\overline{s}-T)\big|_{\mathcal D(T^2)}
		&=&
		(\overline{s}-T)(s-T)\big|_{\mathcal D(T^2)}.
		\label{eq:QsT}
	\end{eqnarray}
	Here the restrictions to \(\mathcal D(T^2)\) are written explicitly in order to make transparent the formal distinction between \eqref{eq:SL inv} and \eqref{eq:SL inv new} below.		
	\end{lemma}
	
	\begin{proof}
			Let $s\in \spc$.	\eqref{eq:Rs-T=RJRSbar} follows from the fact
		$sJ=J{\overline{s}}$  and $JT=TJ$ directly.
			Since $J$ commutes with real scalars and  operators $T$, $T^2$, it follows that 	\eqref{eq:QsTJ=JQsT} as desired. 	Note that $\mathcal{D}(T^2)\subseteq \mathcal{D}(T)$,		\eqref{eq:QsT} follows from the commutativity of $T$ and $s$ directly.
			\end{proof}
	
	\begin{lemma}\label{lem:inv}
		Let $V$ be a complex Banach space with an $\epsilon$-conjugation $J$.   {Suppose $T \in \mathcal{U}_J(V)$}. Then for $s\in \spc$ we have
		$$(s-T) \text{ is invertible}\iff ({\overline{s}}-T) \text{ is invertible}\iff Q_s(T) \text{ is invertible}.$$
		Moreover, if $(s-T) \text{ is invertible}$, then
		\begin{eqnarray}
			(s-T)^{-1}J&=&J(\overline{s}-T)^{-1};\label{eq:RsTJ=JRsbarT}\\
			Q_s(T)^{-1}&=&(s-T)^{-1}|_{\mathcal{D}(T)}({\overline{s}}-T)^{-1}=(\overline{s}-T)^{-1}|_{\mathcal{D}(T)}({s}-T)^{-1};\label{eq:QsT inv}\\
			Q_s(T)^{-1}J&=&JQ_s(T)^{-1}	\label{eq:QsTJ}	.
		\end{eqnarray}
		
	\end{lemma}

	\begin{proof}
		It  follows from identity \eqref{eq:Rs-T=RJRSbar}  and  the  hypothesis that $J$ is invertible (in the space of real linear operators) that
		$$(s-T) \text{ is invertible}\iff ({\overline{s}}-T) \text{ is invertible}$$  since it can be written as a product of invertible operators.
		
		Suppose $s\in \spc$ such that $(s-T) \text{ is invertible}$. Then it follows from above that $({\overline{s}}-T)$ is invertible and hence
		$$({\overline{s}}-T):\mathcal{D}(T^2)\to \mathcal{D}(T) \text{ is invertible}.$$
		In view of  identity \eqref{eq:QsT}, we conclude  that
		$$Q_s(T)=(s-T)({\overline{s}}-T):\mathcal{D}(T^2)\to \mathcal{D}(T)\to V$$ is a product of invertible operators. Hence $Q_s(T)$  is invertible and
		\begin{eqnarray*}
			Q_s(T)^{-1}=(\overline{s}-T)^{-1}|_{\mathcal{D}(T)}({{s}}-T)^{-1}.
		\end{eqnarray*}
{Note that replacing $s$ with $\overline{s}$, one can obtain
		$$	Q_s(T)^{-1}=({s}-T)^{-1}|_{\mathcal{D}(T)}(\overline{s}-T)^{-1}.$$
		This also proves \eqref{eq:QsT inv}.}

		Now suppose  $	Q_s(T)$ is invertible. Put
		$A:=(\overline s-T)\,Q_s(T)^{-1}$, which is defined on all of $V$ because
		$Q_s(T)^{-1}(V)=\mathcal D(T^2)\subseteq\mathcal D(T)$. Then we have
		$(s-T)A=(s-T)(\overline s-T)Q_s(T)^{-1}=Q_s(T)Q_s(T)^{-1}=\mathcal I_V$. This proves  that $(s-T)$ is surjective.
		On the other hand, let $x\in\mathcal D(T)$ with $(s-T)x=0$, i.e.\ $Tx=sx$. Then
		$Tx=sx\in\mathcal D(T)$, so $x\in\mathcal D(T^2)$ and $T^2x=s^2x$; hence
		\[
		Q_s(T)x=(s^2-(s+\overline s)s+|s|^2)x=0 ,
		\]
		and $x=0$ since $Q_s(T)$ is injective.	This proves $(s-T)$ is also injective and hence invertible.

		We prove the ``moreover'' part. Suppose $s\in \spc$ such that $(s-T) \text{ is invertible}$.
		It follows from identity  \eqref{eq:Rs-T=RJRSbar} and the fact   $({\overline{s}}-T)$ is invertible that
		$$	J^{-1}(s-T)^{-1}=({\overline{s}}-T)^{-1}J^{-1}$$
		and hence $$	(s-T)^{-1}J=J(\overline{s}-T)^{-1}.$$
		This proves \eqref{eq:RsTJ=JRsbarT}.
		\eqref{eq:QsTJ} follows by \eqref{eq:QsTJ=JQsT}.
	\end{proof}

	\begin{proof}[Proof of Theorem \ref{thm:sigT=sigST}]
		Recall definitions of $\sigma(T)$ and $\sigma_{S,\spc}(T)$ in Notation \ref{nota:Sspe}.
		In view of Lemma \ref{lem:inv}, we get  $\sigma(T)=\sigma_{S,\spc}(T)$ immediately. For $s\in \rho(T)$, it follows from the hypothesis  $T$ is closed that $(s-T)^{-1}\in \mathcal{B}(V)$ (see Notation \ref{nota:Sspe}).
		
		Let $s\in \rho(T).$
		It follows from Definition \ref{def:Q str} that  $\epsilon JJ=\mathcal{I}$ and hence \begin{eqnarray}
			J^{-1}=\epsilon J.
		\end{eqnarray}
		We conclude from the hypothesis that $J$ is isometric that
		\begin{eqnarray}
			\fsh{J^{-1}x}=\fsh{\epsilon Jx}=\fsh{Jx}=\fsh{x}.
		\end{eqnarray}
		Combining this with identity \eqref{eq:RsTJ=JRsbarT}, we get for $s\in \rho(T)$ that
		\begin{align*}
			\|({\overline{s}}-T)^{-1}\|&=\sup_{\|x\|=1}\|J(s-T)^{-1}J^{-1}x\|\\
			&=\sup_{\|y\|=\|J^{-1}x\|, \fsh{x}=1}\|(s-T)^{-1}y\|\\
			&=\sup_{\|y\|=1}\|(s-T)^{-1}y\|\\
			&=\|({s}-T)^{-1}\|.
		\end{align*}
		Thus using identity \eqref{eq:QsT inv}, we have for $s\in \rho_{S,\spc}(T)=\rho(T)$ that
		$$\|Q_s(T)^{-1}\|\leqslant \|(s-T)^{-1}|_{\mathcal{D}(T)}\| \|({\overline{s}}-T)^{-1}\|\leqslant	\|(s-T)^{-1}\|^2.		$$
	\end{proof}
		\begin{mydef}
		Let $U\subseteq \spc$ be an open subset.	$U$ is called \textbf{real-axis-symmetric} if $U=\{\overline{x}:x\in U\}$.
	\end{mydef}
	\begin{mydef}\label{def:holo}
		Let $U\subseteq \spc$ be a real-axis-symmetric open subset. 	We denote by $\mathcal{H}(U)$ the set of all holomorphic functions on $U$.
		A holomorphic function $f\in \mathcal{H}(U)$ is called \textbf{intrinsic} if
		\begin{eqnarray}
			f(\overline{z})=\overline{f(z)},\qquad z\in U.
		\end{eqnarray}
		Denote by $\mathcal{H}_{\R}(U)$ the set of all holomorphic intrinsic functions on $U$.
		
		We remark that if $U$ is a closed set in $\spc$, we still denote by $\mathcal{H}(U)$ the set of all holomorphic functions on an open neighbourhood of $U$.
	\end{mydef}

	\begin{theorem}\label{thm:intrinsic fT}
		Let $V$ be a complex Banach space endowed with an {$\epsilon$-conjugation operator} $J$ and $T \in \mathcal{B}_J(V)$. For any intrinsic holomorphic $f\in \mathcal{H}_{\R}(\sigma(T))$, we have the holomorphic functional calculus $f(T)\in \mathcal{B}_J(V)$.
	\end{theorem}	
	\begin{proof}
		Let $U \subset \spc$ be a  real-axis-symmetric neighborhood of $\sigma(T)$    such that $f$ is holomorphic on $U$, and $\partial U$ consists of finitely many positive simple  Jordan  curves  carrying the positive orientation with respect to the  set $U$. Note that  $\sigma(T)$ is real-axis-symmetric by Theorem \ref{thm:sigT=sigST}. Suppose that $\gamma(t)\colon [0,1]\to \partial U$ is a parametrization of $\partial U$. Then $\overline{\gamma(t)}\colon [0,1]\to \partial U$ is  a parametrization of $(\partial U)^{-}$, where  $(\partial U)^{-}$ is the reversed path of $\partial U$.
		
		Then by holomorphic functional calculus, we have
		$$f(T)=\frac{1}{2\pi \sqrt{-1}}\int_{\partial U} (s-T)^{-1}f(s)ds.$$
		By the anti-linearity of $J$ and identity \eqref{eq:RsTJ=JRsbarT}, we obtain
		\begin{align*}
			Jf(T)&=J\frac{1}{2\pi \sqrt{-1}}\int_{\partial U} (s-T)^{-1}f(s)ds\\
			&=\frac{1}{2\pi }\int_{\partial U} J(s-T)^{-1}f(s)ds \overline{\sqrt{-1}}\\
			&=\frac{1}{2\pi }\int_{\partial U} (\overline{s}-T)^{-1}Jf(s)ds \overline{\sqrt{-1}}\\
			&=\frac{\sqrt{-1}}{2\pi }\int_{\partial U} (\overline{s}-T)^{-1}(\overline{f(s)ds}) J\\
			&=\frac{\sqrt{-1}}{2\pi }\int_{\partial U} (\overline{s}-T)^{-1}({f(\overline{s})\overline{ds}}) J,
		\end{align*}
		where  the last line  uses the hypothesis that $f$ is intrinsic.
		Making the substitution $t=\overline{s}$, we get
		\begin{align*}
			Jf(T)&=\frac{\sqrt{-1}}{2\pi }\int_{\partial U} (\overline{s}-T)^{-1}({f(\overline{s})\overline{ds}}) J\\
			&=\frac{\sqrt{-1}}{2\pi }\int_{(\partial U)^-} (t-T)^{-1}(f(t)dt) J\\	
			&=-\frac{\sqrt{-1}}{2\pi }\int_{\partial U} (t-T)^{-1}(f(t)dt) J\\
			&=f(T)J.
		\end{align*}
	\end{proof}	
	\subsection{{Decomposition structures}}\label{sec:S strc}
	Let $V$ be a complex Banach space endowed with an $\epsilon$-conjugation $J$. We aim to construct the spectral theory within the space $\mathcal{B}_J(V)$.
	To this end, we need to introduce a compatible projection  as below.

	\begin{mydef}[Decomposition structure]\label{def:Sspecstr}
		Let $V$ be a complex Banach space. A pair $(J,\Pi)$ is called a \textbf{decomposition structure {of type $\epsilon$}} on $V$ if
		\begin{enumerate}
			\item  $J$ is an $\epsilon$-conjugation on $V$;
			\item $\Pi$ is a {bounded} complex linear projection  such that $\ker \Pi=J\Pi(V)$.
		
		\end{enumerate}

	\end{mydef}

	We collect some  properties of $\Pi$ in the following lemma.
	\begin{lemma}\label{lem:pi prop}
		Let $V$ be a complex Banach space with a decomposition structure $(J,\Pi)$ {of type $\epsilon$}. Then
		\begin{eqnarray}
				V&=&\Pi (V)\oplus J\Pi (V);\label{eq:V=piV+JpiV}\\
				\mathcal{I}&=&\Pi +\epsilon J\Pi J;\label{eq:dec}\\
			\Pi J\Pi&=&0 \label{eq:piJpi}.
		\end{eqnarray}
		
	\end{lemma}
	\begin{proof}
	{Formula \eqref{eq:V=piV+JpiV} follows from Definition \ref{def:Sspecstr} immediately. By \eqref{eq:V=piV+JpiV},} for any $x\in V$, $x$ can be written as $$x=x_{1}+Jx_{2}, \qquad x_{1},x_2\in \Pi(V).$$
		The projection $\Pi$ is the map $x\mapsto x_1$.  Note that
		$$\Pi Jx=\Pi J(x_{1}+Jx_{2})=\Pi (Jx_1+\epsilon x_2)=\epsilon x_2.$$
		Thus $$x=x_{1}+Jx_{2}=\Pi x+\epsilon  J \Pi Jx.$$ This proves $\mathcal{I}=\Pi +\epsilon J\Pi J.$

		For any $x\in V$, it follows from $J\Pi(V)=\ker \Pi$ that  $J \Pi x\in \ker \Pi$. Thus $\Pi J\Pi x=0$. This proves $\Pi J\Pi=0$.
	\end{proof}

\begin{rem}[Relation with standard real subspaces]\label{rem:Tomita comparison}
{This paper does not use Tomita--Takesaki theory, but there is a useful formal comparison in the Hilbert-space case.  Put $C_{\Pi}=2\Pi-\mathcal I$.  Lemma~\ref{lem:pi prop} gives
\[
        J\Pi=(\mathcal I-\Pi)J,
        \qquad C_{\Pi}J=-JC_{\Pi}.
\]
If the decomposition structure has type $-1$, then $S_{J,\Pi}:=C_{\Pi}J$ is a bounded anti-linear involution.  Hence its fixed-point space is a standard real subspace,
and \(S_{J,\Pi}\) is its associated Tomita operator;
see \cite[Proposition~2.3]{Brunetti2002RMP}.  If the structure has type $+1$, the anti-linear involution $J$ itself determines the usual real form $\operatorname{Fix}(J)=\{v\in V:Jv=v\}$. We do not pursue the associated modular theory here,
as it is not needed in the sequel.
 We do not introduce modular operators here, because no such object is needed later and a decomposition structure by itself does not supply the von Neumann algebraic structure required by the full Tomita--Takesaki theory \cite{Takesaki1970LNM}.}
\end{rem}

{Recall that we use $\mathcal{U}(V)$ to represent the set of all unbounded operators on $V$ as in Notation \ref{nota:prelim}.}
	\begin{notation}\label{nota:DT}
		Let $V$ be a complex Banach space.  For any projection $\Pi$ and real linear bounded invertible  operator $J$, we denote {\begin{eqnarray}
			\mathcal{U}(V;\Pi)&:=&\{T\in \mathcal{U}(V): \Pi (\mathcal{D}(T))\subseteq\mathcal{D}(T) \};\\
			\mathcal{U}(V;\Pi,J)&:=&\{T\in \mathcal{U}(V): \Pi (\mathcal{D}(T))\subseteq\mathcal{D}(T),J (\mathcal{D}(T))\subseteq\mathcal{D}(T) \};\\
			\mathcal{U}_{J}(V;\Pi)&:=&\{T\in \mathcal{U}_J(V): \Pi (\mathcal{D}(T))\subseteq\mathcal{D}(T) \}.
		\end{eqnarray}}

	\end{notation}
	
	\begin{lemma}
		Let $V$ be a complex Banach space with a decomposition structure $(J,\Pi)$. Then for any $T\in \mathcal{U}(V;\Pi,J)$,
		we have that
		\begin{enumerate}
			\item $\Pi (\mathcal{D}(T))$, $J\Pi (\mathcal{D}(T))$ are complex linear subspaces of $\mathcal{D}(T)$;
			\item the domain $\mathcal{D}(T)$ can be decomposed into a direct sum of its subspaces:
			\begin{eqnarray}\label{eq:dec d}
				\mathcal{D}(T)=\Pi (\mathcal{D}(T))\oplus J\Pi (\mathcal{D}(T)).
			\end{eqnarray}
		\end{enumerate}
		
	\end{lemma}
	\begin{proof}
		We prove (1).
		Note that $\Pi $ is a complex linear projection and $\mathcal{D}(T)$ is a complex subspace. Thus $\Pi (\mathcal{D}(T))$ is a complex subspace of $V$. It follows from the hypothesis  $T\in \mathcal{U}(V;\Pi,J) $ that $$\Pi|_ {(\mathcal{D}(T))}:\mathcal{D}(T)\to \mathcal{D}(T)$$ is a complex linear projection  on $\mathcal{D}(T)$.  Hence $\Pi (\mathcal{D}(T))$ is a  complex linear subspace of $\mathcal{D}(T)$.
		Similarly,
		since $J (\mathcal{D}(T))\subseteq \mathcal{D}(T)$ by the hypothesis $T\in \mathcal{U}(V;\Pi,J) $, we have $$J|_ {(\mathcal{D}(T))}:\mathcal{D}(T)\to \mathcal{D}(T)$$ is an anti-linear operator. It follows that  $J\Pi (\mathcal{D}(T))$ is a  complex linear subspace of $\mathcal{D}(T)$.
		
		We prove (2).
		Suppose ($J,\Pi$) is a decomposition structure {of type $\epsilon$}. Let $x\in \mathcal{D}(T)$. In view of  \eqref{eq:V=piV+JpiV}, we have
		$$x=x_1+Jx_2,\qquad x_1,x_2\in \Pi (V),$$
		where  $x_1=\Pi x$.
		Since $\Pi$ is a projection and $\Pi (\mathcal{D}(T))\subseteq \mathcal{D}(T)$, it follows that $$\mathcal{D}(T)\cap \Pi (V)=\Pi (\mathcal{D}(T)).$$ 	Note that
		$$x_2=\epsilon J^2x_2=\epsilon J(x-x_1)	,$$ where $J^2=\epsilon \mathcal{I}$.
			Thus we conclude from $x_1=\Pi x\in \Pi (\mathcal{D}(T))\subseteq \mathcal{D}(T)$ that $$x_2=\epsilon J(x-x_1)\in J(\mathcal{D}(T))\cap \Pi (V)\subseteq\mathcal{D}(T)\cap \Pi (V)=\Pi (\mathcal{D}(T)),$$ and hence $Jx_2\in J\Pi \mathcal{D}(T)$.
		This means that $\mathcal{D}(T)$ equals the sum $\Pi (\mathcal{D}(T))+ J\Pi (\mathcal{D}(T))$. This sum is direct due to the decomposition \eqref{eq:V=piV+JpiV}.
	\end{proof}
	Recall Notation \ref{nota:DT} and Definition \ref{def:Sspecstr}.
	\begin{lemma}[Uniqueness]\label{lem:uniqueness}
		Let $V$ be a complex Banach space endowed with a decomposition structure $(J,\Pi)$ {of type $\epsilon$}.		Then for any operators $T_1,T_2\in \mathcal{U}_J(V;\Pi)$, we have
		\begin{enumerate}
			\item $T_1\Pi=T_2\Pi \iff T_1=T_2$;
			\item $\Pi T_1=\Pi T_2\iff T_1=T_2$.
		\end{enumerate}
		
	\end{lemma}
	\begin{proof}
		We prove (1). It suffices to prove ``$\implies$''. Suppose $T_1\Pi=T_2\Pi$.  We first show that $\mathcal{D}(T_1)=\mathcal{D}(T_2)$.
			Since  $\Pi (\mathcal{D}(T_1))\subseteq \mathcal{D}(T_1)$ by $T_1\in \mathcal{U}_J(V;\Pi)$, it follows that $$\mathcal{D}(T_1)\cap \Pi (V)=\Pi (\mathcal{D}(T_1)).$$  Thus we get
		\begin{eqnarray}\label{eqpf:DT1pi}
			\mathcal{D}(T_1\Pi)= \{x\in V: \Pi x\in \mathcal{D}(T_1)\}=\{x\in V: \Pi x\in \Pi (\mathcal{D}(T_1))\}.
		\end{eqnarray}
		It follows from the hypothesis that $\mathcal{D}(T_1\Pi)=\mathcal{D}(T_2\Pi)$. Comparing with   \eqref{eqpf:DT1pi} we obtain
		$$\Pi (\mathcal{D}(T_1))=\Pi (\mathcal{D}(T_2)).$$
		In view of \eqref{eq:dec d}, we thus conclude that $\mathcal{D}(T_1)=\mathcal{D}(T_2)$.
		
			Using identity \eqref{eq:dec} and noticing $T_1,T_2\in \mathcal{U}_J(V;\Pi)$, we have
		$$T_1=T_1(\Pi+\epsilon J\Pi J)=T_1\Pi+\epsilon JT_1\Pi J=T_2\Pi+\epsilon JT_2\Pi J=T_2(\Pi+\epsilon J\Pi J)=T_2.$$
		
		We prove (2) for which it suffices to show  ``$\implies$''. Suppose $\Pi T_1=\Pi T_2$. Then it follows that $\mathcal{D}(T_1)=\mathcal{D}(T_2)$.
		Using identity \eqref{eq:dec} again and noticing $T_1,T_2\in \mathcal{U}_J(V;\Pi)$, we have
		$$T_1=(\Pi+\epsilon J\Pi J)T_1=\Pi T_1+\epsilon J\Pi T_1 J=\Pi T_2+\epsilon J\Pi T_2 J=(\Pi+\epsilon J\Pi J)T_2=T_2.$$
		This completes the proof.
	\end{proof}
	This leads to the following fundamental maps. Recall Notation \ref{nota:DT} and Definition \ref{def:Sspecstr}.
	\begin{mydef}[Transfer maps]\label{def:ext and lif}
		Let $V$ be a complex Banach space endowed with a decomposition structure $(J,\Pi)$ {of type $\epsilon$}.
		Define
		\begin{eqnarray}
			\operatorname{ext}_{\Pi}: \mathcal{U}(V;\Pi, J)\to \mathcal{U}_{J}(V;\Pi),\qquad			T\mapsto T\Pi +\epsilon JT\Pi J
		\end{eqnarray}
		and
		\begin{eqnarray}
			\operatorname{lif}_{\Pi}:\mathcal{U}(V;\Pi, J)\to \mathcal{U}_{J}(V;\Pi)		\qquad T\mapsto \Pi T +\epsilon J\Pi T J.
		\end{eqnarray}
		We call $\operatorname{ext}_{\Pi}$ and $\operatorname{lif}_{\Pi}$ the \emph{extension map} and the \emph{lifting map} associated with $(J,\Pi)$, and collectively the \emph{transfer maps}.
	\end{mydef}

{The maps $\operatorname{ext}_{\Pi}$ and $\operatorname{lif}_{\Pi}$ defined in Definition \ref{def:ext and lif} are well-defined by the following lemma.}
	\begin{lemma}\label{lem:ext welldef}
		Let $V$ be a complex Banach space endowed with a decomposition structure $(J,\Pi)$ {of type $\epsilon$}. For any $T\in \mathcal{U}(V;\Pi, J)$,
		we have
		\begin{enumerate}
			\item $\mathcal{D}(\operatorname{ext}_{\Pi}(T))=\mathcal{D}(\operatorname{lif}_{\Pi}(T))=\mathcal{D}(T)$ and $\operatorname{ext}_{\Pi}(T),\operatorname{lif}_{\Pi}(T)\in \mathcal{U}_{J}(V;\Pi)$;
			\item $(\operatorname{ext}_{\Pi}(T)) \Pi=T\Pi $;
			\item $\Pi(\operatorname{lif}_{\Pi}(T)) =\Pi  T$.
		\end{enumerate}
		
	\end{lemma}
	\begin{proof}

		We  prove (1).
		Let $T\in \mathcal{U}(V;\Pi, J)$.
		Note that $$\mathcal{D}(\operatorname{ext}_{\Pi}(T))=\{x\in V:\Pi x\in \mathcal{D}(T), \Pi Jx\in \mathcal{D}(T)\}.$$
		For any $x\in \mathcal{D}(\operatorname{ext}_{\Pi}(T))$, it follows from identity \eqref{eq:dec} that $$x=\Pi x+\epsilon J\Pi Jx\in \mathcal{D}(T).$$ Thus $\mathcal{D}(\operatorname{ext}_{\Pi}(T))\subseteq \mathcal{D}(T)$. Conversely, let $x\in \mathcal{D}(T)$. Since $T\in \mathcal{U}(V;\Pi,J)$, we have $Jx\in\mathcal{D}(T)$ and therefore $\Pi Jx\in\mathcal{D}(T)$; also $\Pi x\in\mathcal{D}(T)$. Hence $x\in \mathcal{D}(\operatorname{ext}_{\Pi}(T))$ and hence $\mathcal{D}(T)\subseteq\mathcal{D}(\operatorname{ext}_{\Pi}(T))$. In sum, we obtain
		$$\mathcal{D}(T)=\mathcal{D}(\operatorname{ext}_{\Pi}(T)).$$
		Note that $$\mathcal{D}(\operatorname{lif}_{\Pi}(T))=\{x\in V: x\in \mathcal{D}(T),  Jx\in \mathcal{D}(T)\}=\mathcal{D}(T).$$
We  prove $\operatorname{ext}_{\Pi}(T),\operatorname{lif}_{\Pi}(T)\in \mathcal{U}_{J}(V;\Pi)$.
		Keeping in mind that $J^2=\epsilon \mathcal{I}=\pm \mathcal{I}$, we have
		\begin{align*}
			J\operatorname{ext}_{\Pi}(T)&=J(T\Pi +\epsilon JT\Pi J)\\
			&=JT\Pi+\epsilon J^2T\Pi J\\
			&=JT\Pi+ T\Pi J,
		\end{align*}
		and
		\begin{align*}
			\operatorname{ext}_{\Pi}(T)J&=(T\Pi +\epsilon JT\Pi J)J\\
			&=T\Pi J +\epsilon JT\Pi J^2\\
			&=T\Pi J + JT\Pi.
		\end{align*}
		Thus $J\operatorname{ext}_{\Pi}(T)=\operatorname{ext}_{\Pi}(T)J$ as desired.
		Similarly, one can also prove $J\operatorname{lif}_{\Pi}(T)=\operatorname{lif}_{\Pi}(T)J$.
		This proves (1).

		We prove (2) and (3). Noting $\Pi^2=\Pi$ and bearing identity \eqref{eq:piJpi} in mind, we obtain by direct calculations that
		\begin{align*}
			\operatorname{ext}_{\Pi}(T)\Pi&=(T\Pi +\epsilon JT\Pi J)\Pi\\
			&=T\Pi +\epsilon JT\Pi J\Pi\\
			&=T\Pi
		\end{align*}
		and
		\begin{align*}
			\Pi	\operatorname{lif}_{\Pi}(T)&=\Pi(\Pi T +\epsilon J\Pi TJ)\\
			&=\Pi T+\epsilon \Pi J\Pi TJ\\
			&=\Pi T.
		\end{align*}
	\end{proof}

\begin{proposition}[Characterization of the transfer maps]\label{prop:transfer universal}
		Let $V$ be a complex Banach space endowed with a decomposition structure $(J,\Pi)$.
{Let $T\in\mathcal U(V;\Pi,J)$. Among all operators $S\in\mathcal U_J(V;\Pi)$, with the same domain as $T$, the operator $\operatorname{ext}_{\Pi}(T)$ is uniquely characterized by
\[
S\Pi=T\Pi,
\]
and $\operatorname{lif}_{\Pi}(T)$ is uniquely characterized by
\[
\Pi S=\Pi T.
\]
Thus $\operatorname{ext}_{\Pi}(T)$ is determined inside the $J$-commuting class of operators by the action of $T$ on $\Pi(\mathcal D(T))$, while $\operatorname{lif}_{\Pi}(T)$ is determined by the $\Pi$-projected output.}
\end{proposition}
\begin{proof}
{Existence is Lemma~\ref{lem:ext welldef}. Uniqueness is exactly Lemma~\ref{lem:uniqueness}.}
\end{proof}
	
	{For bounded operators the extension and lifting maps are bounded real-linear projections onto the real operator algebra $\mathcal B_J(V)$.  Their defining formulas are already meaningful for the unbounded classes introduced above; only the boundedness and Banach-space projection statements are specific to the bounded case.}
	\begin{lemma}\label{lem:ext bd  proj}
		Let $V$ be a complex Banach space endowed with a decomposition structure $(J,\Pi)$. Then we have
		\begin{enumerate}
			
			\item If $T\in \mathcal{U}_J(V;\Pi)$, then $	\operatorname{ext}_{\Pi}(T)=\operatorname{lif}_{\Pi}(T)=T.$
			\item If $T\in \mathcal{B}(V)$, then $\operatorname{ext}_{\Pi}(T),\operatorname{lif}_{\Pi}(T)\in \mathcal{B}_J(V)$.
			{Moreover, when $\mathcal{B}(V)$ and $\mathcal{B}_J(V)$ are regarded as real Banach spaces, $\operatorname{ext}_{\Pi}$ and $\operatorname{lif}_{\Pi}$ are bounded real-linear projections of $\mathcal{B}(V)$ onto $\mathcal{B}_J(V)$. In general they are not complex-linear.}
			 More precisely, we have
			$$\fsh{\operatorname{ext}_{\Pi}(T)}\leqslant 2\fsh{\Pi}\fsh{T}, \fsh{\operatorname{lif}_{\Pi}(T)}\leqslant 2\fsh{\Pi}\fsh{T}.$$
		\end{enumerate}
	\end{lemma}
	\begin{proof}
		We prove (1).	Suppose $T\in \mathcal{U}_J(V;\Pi)$. In view of part (1) in Lemma \ref{lem:ext welldef}, we have
		$$\mathcal{D}(\operatorname{ext}_{\Pi}(T))=\mathcal{D}(\operatorname{lif}_{\Pi}(T))=\mathcal{D}(T).$$ It follows from identity \eqref{eq:dec} and the hypothesis $TJ=JT$ that
		$$	\operatorname{ext}_{\Pi}(T)=T\Pi +\epsilon JT\Pi J=T\Pi +T\epsilon J\Pi J=T$$
		and $$	\operatorname{lif}_{\Pi}(T)=\Pi T +\epsilon J\Pi T J=(\Pi +\epsilon J\Pi J)T=T.$$
		This proves (1).

		We prove (2). Suppose  $T\in \mathcal{B}(V)$. We only prove $\fsh{\operatorname{ext}_{\Pi}(T)}\leqslant 2\fsh{\Pi}\fsh{T}$, the other is similar. Since $J$ is isometric, it follows from Lemma \ref{lem:pi prop} that
		\begin{align*}
			\fsh{\operatorname{ext}_{\Pi}(T)}&=\sup_{\|x\|=1}\fsh{\operatorname{ext}_{\Pi}(T)x}\\
			&=\sup_{\|x_1+Jx_2\|=1,x_1,x_2\in \Pi (V)}\fsh{\operatorname{ext}_{\Pi}(T)(x_1+Jx_2)}\\
			&=\sup_{\|x_1+Jx_2\|=1,x_1,x_2\in \Pi (V)}\fsh{\operatorname{ext}_{\Pi}(T)(x_1)+J\operatorname{ext}_{\Pi}(T)(x_2)}\\
			&=\sup_{\|x_1+Jx_2\|=1,x_1,x_2\in \Pi (V)}\fsh{\operatorname{ext}_{\Pi}(T)(\Pi x_1)+J\operatorname{ext}_{\Pi}(T)(\Pi x_2)}\\
			&=\sup_{\|x_1+Jx_2\|=1,x_1,x_2\in \Pi (V)}\fsh{T(\Pi x_1)+JT(\Pi x_2)}\\
				&{=\sup_{\|x\|=1}\fsh{T(\Pi x)+JT(\Pi (\epsilon Jx))}    }\\
					&\leqslant \fsh{\Pi}\fsh{T}+\fsh{J}\fsh{T}\fsh{\Pi}\fsh{\epsilon J}\\
			&= 2\fsh{\Pi}\fsh{T},
		\end{align*}
		where we use, by Lemma \ref{lem:ext welldef}, $\operatorname{ext}_{\Pi}(T)J=J\operatorname{ext}_{\Pi}(T)$ in the third line and $\operatorname{ext}_{\Pi}(T)\Pi=T\Pi$ in the fifth line, and use identities  $\Pi x_1=x_1=\Pi x, \Pi x_2=x_2=\Pi(\epsilon Jx)$ in the sixth line.
	
		{Real-linearity follows directly from the defining formulas. By part (1), both maps $\operatorname{ext}$ and $\operatorname{lif}$ restrict to the identity on $\mathcal{B}_J(V)$; hence their ranges equal $\mathcal{B}_J(V)$ and applying either map twice gives the same map. Thus they are projections of real Banach spaces. They need not be complex-linear because $\mathcal{B}_J(V)$ itself is in general only a real subalgebra of $\mathcal{B}(V)$.}
	\end{proof}
	
	\begin{rem}
{If $Y$ is a subspace of $X$, a map $R:X\to Y$ is a \emph{retraction onto $Y$} when $R|_Y=\mathcal I_Y$. Equivalently, after viewing $R$ as an operator on $X$ with range in $Y$, one has $R^2=R$ and $\operatorname{Ran}R=Y$. Thus Lemma~\ref{lem:ext bd  proj} says precisely that $\operatorname{ext}_{\Pi}$ and $\operatorname{lif}_{\Pi}$ are bounded real-linear retractions of $\mathcal B(V)$ onto $\mathcal B_J(V)$; they differ in the sense of Proposition~\ref{prop:transfer universal}.}
		
	\end{rem}
	\begin{lemma}[Scalar transfer]\label{lem:spi}
		Let $V$ be a complex Banach space endowed with a decomposition structure ($J,\Pi$). For any $s\in \spc$, we have
		\begin{eqnarray}\label{eq:spi}
			\operatorname{ext}_{\Pi}(s\mathcal{I})=\operatorname{lif}_{\Pi}(s\mathcal{I}).
		\end{eqnarray}
	We denote this common operator by \(s_{\Pi}\).
	\end{lemma}
	\begin{proof}
		Since $\Pi$ is complex linear, it follows for any $s\in \spc$ that
		\begin{align*}
			\operatorname{ext}_{\Pi}(s\mathcal{I})&=s\Pi +\epsilon Js\Pi J\\
			&=\Pi s +\epsilon J\Pi s J\\
			&=\operatorname{lif}_{\Pi}(s\mathcal{I}).
		\end{align*}
	\end{proof}

	\begin{lemma}\label{lem:spi product}
		Let $V$ be a complex Banach space endowed with a decomposition structure
		$(J,\Pi)$. For any $T\in \mathcal{U}(V;\Pi,J)$ and any
		$0\neq s\in\spc$, we have
		\begin{eqnarray}
			\operatorname{ext}_{\Pi}(sT)
			&=&\operatorname{ext}_{\Pi}(T)s_{\Pi};
			\label{eq:extsT}\\
			\operatorname{lif}_{\Pi}(sT)
			&=&s_{\Pi}\operatorname{lif}_{\Pi}(T).
			\label{eq:lifsT}
		\end{eqnarray}
		When $s=0$, the second identity remains valid as stated, whereas
		the first one holds after restricting its right-hand side to
		$\mathcal{D}(T)$, namely
		\[
		\operatorname{ext}_{\Pi}(0T)
		=
		\left.
		\bigl(\operatorname{ext}_{\Pi}(T)0_{\Pi}\bigr)
		\right|_{\mathcal{D}(T)}.
		\]
		In particular,
		\begin{eqnarray}
			{\sqrt{-1}_{\Pi}}^2
			&=&-\mathcal{I};
			\label{eq:ipi2=-1}\\
			{s_{\Pi}}^{-1}
			&=&\frac{\overline{s}_{\Pi}}{|s|^2},
			\qquad 0\neq s\in\spc.
			\label{eq:spi inv}
		\end{eqnarray}
	\end{lemma}
	\begin{proof}
		In view of part (2) in Lemma \ref{lem:ext bd  proj}, we get $\fsh{s_{\Pi}}\leqslant 2\fsh{\Pi}\fsh{s\mathcal{I}}=2\abs{s}\fsh{\Pi}$. Combining this with part (1) in Lemma \ref{lem:ext welldef}, we deduce that  the domains of operators in both sides  of \eqref{eq:extsT} and \eqref{eq:lifsT} are $\mathcal{D}(T)$.
		
		In view of Lemma \ref{lem:uniqueness}, to prove \eqref{eq:extsT}, it suffices to show that
		$$\operatorname{ext}_{\Pi}(sT)\Pi=\operatorname{ext}_{\Pi}(T)s_{\Pi}\Pi.$$
		Using  part (2) in Lemma \ref{lem:ext welldef}, we get
		$$\operatorname{ext}_{\Pi}(sT)\Pi=sT \Pi$$and by $s_{\Pi}=\operatorname{ext}_{\Pi}(s\mathcal{I})$ in \eqref{eq:spi},
		$$\operatorname{ext}_{\Pi}(T)s_{\Pi}\Pi=\operatorname{ext}_{\Pi}(T)\operatorname{ext}_{\Pi}(s\mathcal{I})\Pi=\operatorname{ext}_{\Pi}(T)s\Pi=\operatorname{ext}_{\Pi}(T)\Pi s=T\Pi s=sT\Pi.$$
		This proves $\operatorname{ext}_{\Pi}(sT)\Pi=\operatorname{ext}_{\Pi}(T)s_{\Pi}\Pi$ as desired and hence proves \eqref{eq:extsT}. 	Using $s_{\Pi}=\operatorname{lif}_{\Pi}(s\mathcal{I})$ in \eqref{eq:spi}, we can prove \eqref{eq:lifsT} similarly.
		
		Due to \eqref{eq:spi} and  \eqref{eq:extsT}, we have
		$${\sqrt{-1}_{\Pi}}^2=\operatorname{ext}_{\Pi}(\sqrt{-1}\mathcal{I})\sqrt{-1}_{\Pi}=\operatorname{ext}_{\Pi}(\sqrt{-1}\sqrt{-1}\mathcal{I})=-\mathcal{I}.$$
		For any $s\in \spc$, it follows from \eqref{eq:extsT} that
		$$s_{\Pi}\overline{s}_{\Pi}=\operatorname{ext}_{\Pi}(\overline{s}s\mathcal{I})=\abs{s}^2\mathcal{I}.$$ This leads to \eqref{eq:spi inv}.
	\end{proof}

\begin{proposition}[Naturality of the transfer maps]\label{prop:transfer naturality}
{Let $V$ and $W$ be complex Banach spaces with decomposition structures $(J_V,\Pi_V)$ and $(J_W,\Pi_W)$ of the same type $\epsilon$.  Let $T_V\in\mathcal B(V)$, $T_W\in\mathcal B(W)$, and let $G\in\mathcal B(V,W)$ be complex linear.  Assume that
\begin{eqnarray}\label{eq:intw}
GJ_V=J_WG,\qquad G\Pi_V=\Pi_WG,\qquad GT_V=T_WG.
\end{eqnarray}
 Then
\[
 G\operatorname{ext}_{\Pi_V}(T_V)=\operatorname{ext}_{\Pi_W}(T_W)G,
 \qquad
 G\operatorname{lif}_{\Pi_V}(T_V)=\operatorname{lif}_{\Pi_W}(T_W)G.
\]
In particular, for every $s\in\mathbb C$,
\[
 G s_{\Pi_V}=s_{\Pi_W}G.
\]
Thus the transfer maps commute with bounded intertwiners that preserve the decomposition structures.}
\end{proposition}
\begin{proof}
{Using the defining formula for the extension map and \eqref{eq:intw}, we obtain
\begin{align*}
G\operatorname{ext}_{\Pi_V}(T_V)
&=G\bigl(T_V\Pi_V+\epsilon J_VT_V\Pi_VJ_V\bigr)\\
&=T_W\Pi_WG+\epsilon J_WT_W\Pi_WGJ_V\\
&=\bigl(T_W\Pi_W+\epsilon J_WT_W\Pi_WJ_W\bigr)G\\
&=\operatorname{ext}_{\Pi_W}(T_W)G.
\end{align*}
Similarly,
\begin{align*}
G\operatorname{lif}_{\Pi_V}(T_V)
&=G\bigl(\Pi_VT_V+\epsilon J_V\Pi_VT_VJ_V\bigr)\\
&=\Pi_WT_WG+\epsilon J_W\Pi_WT_WGJ_V\\
&=\bigl(\Pi_WT_W+\epsilon J_W\Pi_WT_WJ_W\bigr)G\\
&=\operatorname{lif}_{\Pi_W}(T_W)G.
\end{align*}
Taking $T_V=s\mathcal I_V$ and $T_W=s\mathcal I_W$ gives $Gs_{\Pi_V}=s_{\Pi_W}G$ by Lemma~\ref{lem:spi}.}
\end{proof}

We next establish the compatibility of the transfer maps
with operator products.
	
	\begin{lemma}\label{lem:product of extlif}
		Let $V$ be a complex Banach space endowed with a decomposition structure $(J,\Pi)$.
		Suppose $T\in \mathcal{B}_J(V)$. Then for any $S\in \mathcal{U}(V;\Pi,J)$
		{satisfying \begin{eqnarray}\label{eq:cond TDS}
		 		Tx\in\mathcal{D}(S)\implies T\Pi x,TJx\in\mathcal{D}(S),
		 	\end{eqnarray}}
		we have
		\begin{eqnarray}
			\operatorname{ext}_{\Pi}(TS)=	T\operatorname{ext}_{\Pi}(S);\label{eq:product of ext}\\
			\operatorname{lif}_{\Pi}(ST)=	\operatorname{lif}_{\Pi}(S)T.\label{eq:product of lif}
		\end{eqnarray}
	\end{lemma}
	\begin{proof}
{We first show that $TS,ST\in  \mathcal{U}(V;\Pi,J)$ so that the left hand sides of \eqref{eq:product of ext} and \eqref{eq:product of lif} make sense. It follows from $T\in \mathcal{B}_J(V)$ that $\mathcal{D}(TS)=\mathcal{D}(S)$. Thus we conclude from the hypothesis $S\in \mathcal{U}(V;\Pi,J)$  that
		$TS\in  \mathcal{U}(V;\Pi,J)$. Note that
		$$\mathcal{D}(ST)=\{x\in \mathcal{D}(T)=V: Tx\in \mathcal{D}(S)\}.$$
		It follows from condition \eqref{eq:cond TDS} that $$\Pi \mathcal{D}(ST), J\mathcal{D}(ST)\subseteq \mathcal{D}(ST).$$
	This proves that  $ST\in  \mathcal{U}(V;\Pi,J)$.}

		 By  Lemma \ref{lem:ext welldef}, we have
		$$\operatorname{ext}_{\Pi}(TS)\Pi =TS\Pi=T\operatorname{ext}_{\Pi}(S)\Pi;\qquad \Pi 	\operatorname{lif}_{\Pi}(ST)=\Pi ST=	\Pi\operatorname{lif}_{\Pi}(S)T.$$
		Since both sides of \eqref{eq:product of ext} and \eqref{eq:product of lif} are in $\mathcal{U}_{J}(V;\Pi)$,  Lemma \ref{lem:uniqueness} guarantees the desired results.
	\end{proof}

	\subsection{{Intrinsic operators}}

	Let $V$ be a complex Banach space endowed with a  {decomposition structure} $(J,\Pi)$ of type $\epsilon$ in this subsection.

	\begin{mydef}
		The complex-linear involution associated with $\Pi$ is defined by
		\begin{eqnarray}
			\overline{v}:=(\Pi-\epsilon J \Pi J)v.
		\end{eqnarray}
	\end{mydef}
	
	The following lemma holds as a direct consequence of the definition.
	\begin{lemma}\label{lem:xbar}
		The following properties hold.
		\begin{enumerate}
			\item $\overline{u+v}=\overline{u}+\overline{v}$, $\overline{\alpha v}=\alpha \overline{v}$, $\overline{\overline{v}}=v$ for any $u,v\in V$ and $\alpha\in \spc$;
			\item $v+\overline{v}=2\Pi v\in \Pi (V)$, $v-\overline{v}=2\epsilon J \Pi J v\in J\Pi (V)$;
			\item $v=\overline{v}\iff v\in \Pi(V)$;
			\item  $v=-\overline{v}\iff v\in J\Pi(V)$.
			
		\end{enumerate}
	\end{lemma}

	\begin{mydef}
	{An unbounded operator $T$ is called \textbf{intrinsic} with respect to the decomposition structure $(J,\Pi)$ if
		\[
		T\overline v=\overline{Tv},\qquad v\in\mathcal D(T).
		\]
		Here the identity includes the domain requirement that $\overline v\in\mathcal D(T)$ whenever $v\in\mathcal D(T)$.}
	\end{mydef}
	\begin{rem}\label{rem:intrsic dom}
		{Let  $T$ be {intrinsic}. Since $\overline v=(2\Pi-\mathcal I)v$, intrinsicity implies $\Pi(\mathcal D(T))\subseteq\mathcal D(T)$; hence $T\in\mathcal U(V;\Pi)$ automatically.}
	\end{rem}

	\begin{lemma}\label{lem:intrs TPi=PiT}
		{Let $T$ be an unbounded operator. Then $T$ is intrinsic if and only if $\Pi(\mathcal D(T))\subseteq\mathcal D(T)$ and $T\Pi=\Pi T$ on $\mathcal D(T)$.}
	\end{lemma}
	\begin{proof}
		{By Lemma~\ref{lem:xbar}, $\overline v=(2\Pi-\mathcal I)v$.  Thus the requirement $\overline v\in\mathcal D(T)$ for every $v\in\mathcal D(T)$ is equivalent to $\Pi(\mathcal D(T))\subseteq\mathcal D(T)$.  On this domain,
		\[
		T\overline v=\overline{Tv}
		\iff T(2\Pi-\mathcal I)v=(2\Pi-\mathcal I)Tv
		\iff T\Pi v=\Pi Tv.
		\]
		This proves the equivalence without any additional $J$-invariance assumption on the domain.}
	\end{proof}
	
	For any $s\in \spc$,  $s_{\Pi}$ is intrinsic. Actually, $s_{\Pi}\Pi=\operatorname{ext}(s\mathcal{I})\Pi=s\Pi=\Pi s=\Pi \operatorname{lif}(s\mathcal{I})=\Pi s_{\Pi}$. Now we extend $s_{\Pi}$ in Lemma \ref{lem:spi product} to arbitrary intrinsic operators.
	\begin{lemma}\label{lem:SPi}
		Let $V$ be a complex Banach space endowed with a decomposition structure $(J,\Pi)$ of type $\epsilon$.
	Let $S\in \mathcal{B}(V)$ be  an intrinsic operator with respect to the decomposition structure. Then
		we have
		\begin{eqnarray}\label{eq:Spi}
			\operatorname{ext}_{\Pi}(S)=	\operatorname{lif}_{\Pi}(S).
		\end{eqnarray}
		Denote this operator by $S_{\Pi}$.	For any  $T\in \mathcal{U}(V;\Pi,J)$ {satisfying \begin{eqnarray}\label{eq:cond SDT}
				Sx\in\mathcal{D}(T)\implies S\Pi x,SJx\in\mathcal{D}(T),
		\end{eqnarray}}
	 we have
		\begin{eqnarray}
			\operatorname{ext}_{\Pi}(TS)&=&\operatorname{ext}_{\Pi}(T)S_{\Pi};\label{eq:extST}\\
			\operatorname{lif}_{\Pi}(ST)&=&S_{\Pi}\operatorname{lif}_{\Pi}(T).\label{eq:lifST}
		\end{eqnarray}
	\end{lemma}
	\begin{proof}
		In view of Lemma \ref{lem:intrs TPi=PiT}, it follows that $\operatorname{ext}_{\Pi}(S)=S\Pi+\epsilon JS\Pi J=\Pi S+\epsilon J\Pi S J=\operatorname{lif}_{\Pi}(S)$.
		
	{Noting that $\mathcal{D}(ST)=\mathcal{D}(T)$  is $\Pi$-invariant and $J$-invariant and so is $\mathcal{D}(TS)$ by condition \eqref{eq:cond SDT}, we  have $TS,ST\in \mathcal{U}(V;\Pi,J)$.} Hence the left hand sides of \eqref{eq:extST} and \eqref{eq:lifST} make sense.
	By Lemmas \ref{lem:ext welldef} and  \ref{lem:intrs TPi=PiT}, we have for the intrinsic operator $S$ that
		$$\operatorname{ext}_{\Pi}(T)S_{\Pi}\Pi=\operatorname{ext}_{\Pi}(T)S{\Pi}=\operatorname{ext}_{\Pi}(T)\Pi S=T\Pi S=(TS)\Pi=\operatorname{ext}_{\Pi}(TS)\Pi$$
		and $$\Pi S_{\Pi}\operatorname{lif}_{\Pi}(T)=\Pi S\operatorname{lif}_{\Pi}(T)=S\Pi \operatorname{lif}_{\Pi}(T)=S\Pi T=\Pi (ST)=\Pi \operatorname{lif}_{\Pi}(ST).$$
		Since both sides of \eqref{eq:extST} and \eqref{eq:lifST} are in $\mathcal{U}_{J}(V;\Pi)$,  Lemma \ref{lem:uniqueness} guarantees the desired conclusion.
	\end{proof}
\subsection{Compatible complex structures}\label{sec:compatible}

{
	For a fixed \(J\), decomposition structures can equivalently
	be described by compatible complex structures.
	The correspondence provides an alternative way to construct
	the projections required for the transfer maps.
}

\begin{mydef}\label{def:cptble}
	Let \(V\) be a complex Banach space and \(J\) an
	\(\epsilon\)-conjugation on \(V\).
	A bounded complex structure operator \(L\in\mathcal B(V)\),
	that is, \(L^2=-\mathcal I\), is said to be
	\textbf{compatible} with \(J\) if \(JL=LJ\).
\end{mydef}

Assume that \(J\) admits a compatible complex structure
operator \(L\).
Since \(L^2=-\mathcal I\), we have
\begin{equation}\label{eq:V=V++V-}
	V=V_+\oplus V_-,
\end{equation}
where
\begin{equation}\label{eqdef:V+-}
	V_\pm:=\{v\in V:Lv=\pm\sqrt{-1}v\}.
\end{equation}
{
	The projection onto \(V_+\) along \(V_-\) is
}
\begin{equation}\label{eqdef:pi}
	\Pi_L=\frac{\mathcal I-\sqrt{-1}L}{2}.
\end{equation}
Clearly, \(\Pi_L\) is bounded and complex linear, and
\(\Pi_L^2=\Pi_L\).

\begin{lemma}\label{lem:V+=JV-}
	Let \(V,J,L,V_\pm\) be as above.
	Then \(V_\pm=JV_\mp\).
\end{lemma}

\begin{proof}
	{
		For \(v\in V_\pm\), compatibility and anti-linearity give
		\[
		L(Jv)=JLv=J(\pm\sqrt{-1}v)
		=\mp\sqrt{-1}Jv.
		\]
		Hence \(JV_\pm\subseteq V_\mp\).
		Since \(J^2=\epsilon\mathcal I\), both inclusions are
		equalities.
	}
\end{proof}

\begin{theorem}[Correspondence with compatible complex structures]
	\label{thm:cpt Sss}
	Let \(V\) be a complex Banach space endowed with an
	\(\epsilon\)-conjugation \(J\).
	\begin{enumerate}
		\item
		If \(L\) is a compatible complex structure operator,
		then \((J,\Pi_L)\) is a decomposition structure.
		
		\item
		If \((J,\Pi)\) is a decomposition structure, then
		\(L:=\sqrt{-1}_{\Pi}\) is a compatible complex structure
		operator and \(\Pi_L=\Pi\).
	\end{enumerate}
	{
		More precisely, the assignments
		\[
		\Pi\longmapsto L_\Pi:=\sqrt{-1}(2\Pi-\mathcal I)
		=\sqrt{-1}_{\Pi},
		\qquad
		L\longmapsto\Pi_L:=\frac{\mathcal I-\sqrt{-1}L}{2}
		\]
		are mutually inverse bijections between the bounded
		projections defining decomposition structures with \(J\)
		and the compatible complex structure operators with $J$.
	}
\end{theorem}

\begin{proof}
	For (1), let
	\(V_\pm=\ker(L\mp\sqrt{-1}\mathcal I)\).
	Since \(L^2=-\mathcal I\),
	\[
	V=V_+\oplus V_-,
	\]
	and \(\Pi_L\) is the bounded projection onto \(V_+\)
	along \(V_-\).
	By Lemma~\ref{lem:V+=JV-}, \(V_-=JV_+\), so
	\[
	\ker\Pi_L=J\Pi_L(V).
	\]
	Thus \((J,\Pi_L)\) is a decomposition structure.
	
	For (2), set
	\[
	L=\sqrt{-1}_{\Pi}
	=\operatorname{ext}_{\Pi}(\sqrt{-1}\mathcal I).
	\]
	Lemmas~\ref{lem:spi} and~\ref{lem:spi product} give
	\(L^2=-\mathcal I\), while
	Lemma~\ref{lem:ext bd  proj} gives
	\(L\in\mathcal B_J(V)\).
	Hence \(L\) is a compatible complex structure.
		{
		Using \(\epsilon J\Pi J=\mathcal I-\Pi\) and
		the anti-linearity of \(J\), we obtain
		\[
		\begin{aligned}
			L
			&=\sqrt{-1}\Pi
			+\epsilon J(\sqrt{-1}\Pi)J=\sqrt{-1}\Pi
			-\sqrt{-1}(\mathcal I-\Pi)
			=\sqrt{-1}(2\Pi-\mathcal I).
		\end{aligned}
		\]
		Consequently,
		\[
		\Pi_L
		=\frac{\mathcal I-\sqrt{-1}L}{2}
		=\Pi.
		\]
			}Conversely, starting with a compatible \(L\), we have
			\[
			L_{\Pi_L}
			=\sqrt{-1}(2\Pi_L-\mathcal I)
			=L.
			\]
			Thus the two assignments are mutually inverse.
\end{proof}

\subsection{Identities involving the resolvent}

	We now derive explicit formulas and Cauchy--Riemann
	equations for the transferred resolvents.

Recall Notations~\ref{nota:Sspe} and~\ref{nota:DT},
Definition~\ref{def:Sspecstr}, and the notation \(s_{\Pi}\)
introduced in Lemma~\ref{lem:spi}.

\begin{lemma}\label{lem:s-T ext lif}
	Let \(V\) be a complex Banach space endowed with a
	decomposition structure
	\((J,\Pi)\).
	Let \(T\in\mathcal U_J(V;\Pi)\) be closed.
	For every \(s\in\rho(T)\), we have
	\begin{align}
		\operatorname{ext}_{\Pi}
		\bigl((s-T)^{-1}|_{\mathcal D(T)}\bigr)
		&=Q_s(T)^{-1}(\overline{s}_{\Pi}-T),
		\label{eq:SL inv}\\
		\operatorname{lif}_{\Pi}\bigl((s-T)^{-1}\bigr)
		&=(\overline{s}_{\Pi}-T)Q_s(T)^{-1},
		\label{eq:SR inv}\\
		\operatorname{ext}_{\Pi}\bigl((s-T)^{-1}\bigr)
		&=Q_s(T)^{-1}\overline{s}_{\Pi}-TQ_s(T)^{-1}.
		\label{eq:SL inv new}
	\end{align}
\end{lemma}

\begin{proof}
	Let \(s\in\rho(T)\).
	By Theorem~\ref{thm:sigT=sigST},
	\(s\in%
	\rho_{S,\spc}(T)\)
	and \(Q_s(T)^{-1}\in\mathcal B(V)\).
	Thus all the operators in
	\eqref{eq:SL inv}--\eqref{eq:SL inv new} are well defined.
	
	In fact,
	\(Q_s(T)^{-1}\in\mathcal B_J(V)\) by \eqref{eq:QsTJ}.
	Each operator on the right-hand sides of
	\eqref{eq:SL inv}--\eqref{eq:SL inv new}
	commutes with \(J\) on its natural domain.
	Moreover,
	\[
	\mathcal D\bigl(Q_s(T)^{-1}
	(\overline{s}_{\Pi}-T)\bigr)=\mathcal D(T).
	\]
	Since
	\[
	Q_s(T)^{-1}V\subseteq\mathcal D(T^2)
	\subseteq\mathcal D(T),
	\]
	we also have
	\[
	\begin{aligned}
		\mathcal D\bigl(
		(\overline{s}_{\Pi}-T)Q_s(T)^{-1}
		\bigr)&=V,\\
		\mathcal D\bigl(
		Q_s(T)^{-1}\overline{s}_{\Pi}
		-TQ_s(T)^{-1}
		\bigr)&=V.
	\end{aligned}
	\]
	Hence all three right-hand sides belong to
	\(\mathcal U_J(V;\Pi)\).
	For the last two expressions, boundedness follows
	a posteriori from the identities proved below;
	\(TQ_s(T)^{-1}\) is also bounded directly by the
	closed graph theorem.
	
	Since both sides of each identity belong to
	\(\mathcal U_J(V;\Pi)\), the uniqueness property in
	Lemma~\ref{lem:uniqueness} reduces the proof to
	\begin{align}
		\operatorname{ext}_{\Pi}
		\bigl((s-T)^{-1}|_{\mathcal D(T)}\bigr)\Pi
		&=Q_s(T)^{-1}(\overline{s}_{\Pi}-T)\Pi,
		\label{eq:SL inv pi}\\
		\Pi\operatorname{lif}_{\Pi}\bigl((s-T)^{-1}\bigr)
		&=\Pi(\overline{s}_{\Pi}-T)Q_s(T)^{-1},
		\label{eq:SR inv pi}\\
		\operatorname{ext}_{\Pi}\bigl((s-T)^{-1}\bigr)\Pi
		&=\bigl(
		Q_s(T)^{-1}\overline{s}_{\Pi}
		-TQ_s(T)^{-1}
		\bigr)\Pi.
		\label{eq:SL inv new pi}
	\end{align}
	
	For \eqref{eq:SL inv pi},
	Lemma~\ref{lem:ext welldef} gives
	\[
	\operatorname{ext}_{\Pi}
	\bigl((s-T)^{-1}|_{\mathcal D(T)}\bigr)\Pi
	=(s-T)^{-1}|_{\mathcal D(T)}\Pi.
	\]
	On the other hand, by \eqref{eq:QsT inv} and
	Lemma~\ref{lem:spi},
	\begin{align*}
		Q_s(T)^{-1}(\overline{s}_{\Pi}-T)\Pi
		&=(s-T)^{-1}|_{\mathcal D(T)}
		(\overline{s}-T)^{-1}
		\bigl(
		\operatorname{ext}_{\Pi}
		(\overline{s}\mathcal I)\Pi-T\Pi
		\bigr)\\
		&=(s-T)^{-1}|_{\mathcal D(T)}
		(\overline{s}-T)^{-1}(\overline{s}-T)\Pi\\
		&=(s-T)^{-1}|_{\mathcal D(T)}\Pi.
	\end{align*}
	This proves \eqref{eq:SL inv pi} and hence
	\eqref{eq:SL inv}.
	
	For \eqref{eq:SR inv pi},
	Lemma~\ref{lem:ext welldef} gives
	\[
	\Pi\operatorname{lif}_{\Pi}\bigl((s-T)^{-1}\bigr)
	=\Pi(s-T)^{-1}.
	\]
	Similarly,
	\begin{align*}
		\Pi(\overline{s}_{\Pi}-T)Q_s(T)^{-1}
		&=\Pi\bigl(
		\operatorname{lif}_{\Pi}(\overline{s}\mathcal I)-T
		\bigr)
		(\overline{s}-T)^{-1}|_{\mathcal D(T)}
		(s-T)^{-1}\\
		&=\Pi(\overline{s}-T)
		(\overline{s}-T)^{-1}|_{\mathcal D(T)}
		(s-T)^{-1}\\
		&=\Pi\mathcal I|_{\mathcal D(T)}(s-T)^{-1}\\
		&=\Pi(s-T)^{-1}.
	\end{align*}
	This proves \eqref{eq:SR inv pi} and hence
	\eqref{eq:SR inv}.
	
	Finally, by \eqref{eq:QsT inv} and
	Lemma~\ref{lem:spi},
	\begin{align*}
		\bigl(
		Q_s(T)^{-1}\overline{s}_{\Pi}
		-TQ_s(T)^{-1}
		\bigr)\Pi
		&=Q_s(T)^{-1}\overline{s}\Pi
		-TQ_s(T)^{-1}\Pi\\
		&=(\overline{s}-T)Q_s(T)^{-1}\Pi\\
		&=(\overline{s}-T)
		(\overline{s}-T)^{-1}|_{\mathcal D(T)}
		(s-T)^{-1}\Pi\\
		&=(s-T)^{-1}\Pi\\
		&=\operatorname{ext}_{\Pi}\bigl((s-T)^{-1}\bigr)\Pi.
	\end{align*}
	This proves \eqref{eq:SL inv new pi} and hence
	\eqref{eq:SL inv new}.
\end{proof}

{
	Let $U\subseteq\spc$ be open and
	$F:U\to\mathcal B(V)$ be of class $C^1$
	in the operator norm.
	For a decomposition structure $(J,\Pi)$,
	we use the conventions
	\[
	\begin{aligned}
		F\left(
		\frac{\partial}{\partial s_0}
		+\sqrt{-1}_{\Pi}\frac{\partial}{\partial s_1}
		\right)
		&:=
		\frac{\partial F}{\partial s_0}
		+\frac{\partial F}{\partial s_1}\sqrt{-1}_{\Pi},\\
		\left(
		\frac{\partial}{\partial s_0}
		+\sqrt{-1}_{\Pi}\frac{\partial}{\partial s_1}
		\right)F
		&:=
		\frac{\partial F}{\partial s_0}
		+\sqrt{-1}_{\Pi}\frac{\partial F}{\partial s_1}.
	\end{aligned}
	\]
}
\begin{theorem}[Two operator-valued Cauchy--Riemann equations]
	\label{thm:twoCR}
	Let \(V\) be a complex Banach space endowed with a
	decomposition structure \((J,\Pi)\), and let
	\(T\in\mathcal U_J(V;\Pi)\) be closed with
	\(\rho(T)\neq\varnothing\).
	Writing \(s=s_0+\sqrt{-1}s_1\), we have, on \(\rho(T)\),
	\begin{align}
		\Bigl(\operatorname{ext}_{\Pi}(s-T)^{-1}\Bigr)
		\left(
		\frac{\partial}{\partial s_0}
		+\sqrt{-1}_{\Pi}\frac{\partial}{\partial s_1}
		\right)
		&=0,\label{eq:CRext}\\
		\left(
		\frac{\partial}{\partial s_0}
		+\sqrt{-1}_{\Pi}\frac{\partial}{\partial s_1}
		\right)
		\Bigl(\operatorname{lif}_{\Pi}(s-T)^{-1}\Bigr)
		&=0.\label{eq:CRlif}
	\end{align}
\end{theorem}

\begin{proof}
	Put \(R(s)=(s-T)^{-1}\).
Since $T$ is closed, its resolvent
$R(s)=(s-T)^{-1}$ is a
$\mathcal B(V)$-valued holomorphic function
on $\rho(T)$ and therefore
	\[
	\frac{\partial R}{\partial s_0}
	+\sqrt{-1}\frac{\partial R}{\partial s_1}=0.
	\]
	The extension and lifting maps are bounded and real-linear
	on \(\mathcal B(V)\), hence commute with the two real
	partial derivatives.
	Applying \(\operatorname{ext}_{\Pi}\) and using
	\eqref{eq:extsT} gives \eqref{eq:CRext}.
	Similarly, applying \(\operatorname{lif}_{\Pi}\) and using
	\eqref{eq:lifsT} gives \eqref{eq:CRlif}.
\end{proof}

	\section{Transfer of the holomorphic functional calculus}
	From now on, let $V$ be a Banach space endowed with a decomposition structure $(J,\Pi)$.
{The purpose of this section is to transfer the classical
	holomorphic functional calculus to the $J$-commuting
	operator class through extension and lifting maps.  The  complex scalar multiplication does not preserve $\mathcal B_J(V)$ in general, so some care is needed with scalar factors and operator order.  Proposition~\ref{prop:transfer universal} and Lemma~\ref{lem:spi product} give the extension and lifting maps needed to replace the complex scalar multiplication by the induced operators $s_{\Pi}$.  The study below begins with bounded Riesz--Dunford calculus because the norm-topological argument is transparent there, and then uses the classical bounded-transform construction for closed unbounded operators.}

	Recall Notations \ref{nota:Sspe} and  \ref{nota:DT},  Definition \ref{def:Sspecstr} and  Definition \ref{def:holo}.
	\begin{mydef}[Transfer calculi for bounded operators]\label{def:fextflif}
		Let $V$ be a Banach space endowed with a decomposition structure $(J,\Pi)$.
		Let $T\in \mathcal{B}_{J}(V)$. For any $f\in \mathcal{H}(\sigma(T))$, we associate to the Riesz--Dunford operator $f(T)$ the two resulting operators
		\begin{eqnarray}
			f_{\operatorname{ext}_{\Pi}}(T):=\operatorname{ext}_{\Pi}(f(T));\\
			f_{\operatorname{lif}_{\Pi}}(T):=\operatorname{lif}_{\Pi}(f(T)).
		\end{eqnarray}
		Here $f(T)$ represents the holomorphic functional calculus of $T$ in $\mathcal{B}(V)$.
	\end{mydef}

	\begin{theorem}\label{thm:dunf bd}
		Let $V$ be a complex  Banach space endowed with a decomposition structure $(J,\Pi)$.
		Let $T\in \mathcal{B}_{J}(V)$.  For any $f\in \mathcal{H}(\sigma(T))$, let $U \subset \spc$ be a  real-axis-symmetric neighborhood of $\sigma(T)$    such that $f$ is holomorphic on $U\cup \partial U$, and $\partial U$ consists of finitely many  $C^1$  Jordan  curves  carrying the positive orientation with respect to the  set $U$. Then   we have
		\begin{eqnarray}
			f_{\operatorname{ext}_{\Pi}}(T)=\frac{1}{2{\pi}}\int_{\partial U} Q_s(T)^{-1}(\overline{s}_{\Pi}-T)(f(s)\overline{\sqrt{-1}}ds)_{\Pi};\label{eq:fextpi}\\
			f_{\operatorname{lif}_{\Pi}}(T)=\frac{1}{2{\pi}}\int_{\partial U} (f(s)\overline{\sqrt{-1}}ds)_{\Pi}(\overline{s}_{\Pi}-T)Q_s(T)^{-1}.\label{eq:flifpi}
		\end{eqnarray}
		Here the integrals are operator-valued in the space  $\mathcal{B}_{J}(V)$ under the operator norm topology. The integrals are independent of the choice of $U$.
		
		Moreover, the following hold.\begin{enumerate}
			\item If $g\in \mathcal{H}_{\R}(\sigma(T))$ is intrinsic, then $g_{\operatorname{ext}_{\Pi}}(T)=	g_{\operatorname{lif}_{\Pi}}(T)=g(T)$.
			\item If $g\in \mathcal{H}_{\R}(\sigma(T))$, $f\in \mathcal{H}(\sigma(T))$, then
			\begin{eqnarray}
				(g	f)_{\operatorname{ext}_{\Pi}}(T)=g(T)f_{\operatorname{ext}_{\Pi}}(T);\\
				(gf)_{\operatorname{lif}_{\Pi}}(T)=f_{\operatorname{lif}_{\Pi}}(T)g(T).
			\end{eqnarray}
			\item If $g\in \mathcal{H}_{\R}(\sigma(T))$, $f\in \mathcal{H}(\sigma(g(T)))$, then
			\begin{eqnarray}
				(f\circ g	)_{\operatorname{ext}_{\Pi}}(T)=f_{\operatorname{ext}_{\Pi}}(g(T));\\
				(f\circ g	)_{\operatorname{lif}_{\Pi}}(T)=f_{\operatorname{lif}_{\Pi}}(g(T)).
			\end{eqnarray}
			\item If $g\in \mathcal{H}(\sigma(T))$ satisfies that $g(T)$ is intrinsic,
			then $g_{\operatorname{ext}_{\Pi}}(T)=g_{\operatorname{lif}_{\Pi}}(T)
			$.  Moreover, for any $f\in \mathcal{H}(\sigma(T))$, we have
			\begin{eqnarray}
				(g	f)_{\operatorname{ext}_{\Pi}}(T)=f_{\operatorname{ext}_{\Pi}}(T)g_{\operatorname{ext}_{\Pi}}(T);\\
				(gf)_{\operatorname{lif}_{\Pi}}(T)=g_{\operatorname{lif}_{\Pi}}(T)f_{\operatorname{lif}_{\Pi}}(T).
			\end{eqnarray}
			\item If $g\in \mathcal{H}_{\R}(\sigma(T))$,  then
			$\sigma (g_{\operatorname{ext}_{\Pi}}(T))=\sigma (g_{\operatorname{lif}_{\Pi}}(T))=g(\sigma(T))$.
		\end{enumerate}
	\end{theorem}
	\begin{proof}
		By the classical  holomorphic functional calculus theory, for $T,U,f$ as above, we have
		\begin{eqnarray}
			f(T)=\frac{1}{2\pi \sqrt{-1}}\int_{\partial U} (s-T)^{-1}f(s)ds,
		\end{eqnarray}
		where the integral is in the space $\mathcal{B}(V)$ under operator norm topology.
		Applying $\operatorname{ext}_{\Pi}$ to both sides, we conclude  that
		\begin{align*}
			f_{\operatorname{ext}_{\Pi}}(T)&=\operatorname{ext}_{\Pi}(\frac{1}{2\pi \sqrt{-1}}\int_{\partial U} (s-T)^{-1}f(s)ds)\\
			&=\frac{1}{2\pi }\int_{\partial U}\operatorname{ext}_{\Pi}\Big( (s-T)^{-1}f(s)\overline{\sqrt{-1}}ds\Big)\\
			&=	\frac{1}{2\pi }\int_{\partial U}\operatorname{ext}_{\Pi}\big( (s-T)^{-1}\big)\big(f(s)\overline{\sqrt{-1}}ds\big)_{\Pi}\\
			&=	\frac{1}{2\pi }\int_{\partial U}Q_s(T)^{-1}(\overline{s}_{\Pi}-T)(f(s)\overline{\sqrt{-1}}ds)_{\Pi}.
		\end{align*}
		Here we use identity \eqref{eq:extsT} in the third line and Lemma \ref{lem:s-T ext lif}  in the last line ($\mathcal{D}(T)=V$). Similarly, using identity \eqref{eq:lifsT}  and Lemma \ref{lem:s-T ext lif}, we can also prove \eqref{eq:flifpi}.
		
		\begin{enumerate}
			\item Let $g\in \mathcal{H}_{\R}(\sigma(T))$ be intrinsic. It follows from Theorem \ref{thm:intrinsic fT} that $g(T)\in \mathcal{B}_{J}(V)$. Thus by part (1) of Lemma \ref{lem:ext bd  proj}, we get  $g_{\operatorname{ext}_{\Pi}}(T)=	g_{\operatorname{lif}_{\Pi}}(T)=g(T)$ as desired.
			\item Let  $g\in \mathcal{H}_{\R}(\sigma(T))$, $f\in \mathcal{H}(\sigma(T))$.
			We conclude  from  $g(T)\in \mathcal{B}_{J}(V)$ that
			$$	(g	f)_{\operatorname{ext}_{\Pi}}(T)=\operatorname{ext}_{\Pi}\Big((gf)(T)\Big)=\operatorname{ext}_{\Pi}\Big((g(T))(f(T))\Big)=g(T)f_{\operatorname{ext}_{\Pi}}(T),$$
			where  we use the complex theory $(fg)(T)=f(T)g(T)$ in the second equality, and  Lemma \ref{lem:product of extlif} in the third equality.
			The other equality holds similarly.
			\item Let $g\in \mathcal{H}_{\R}(\sigma(T))$, $f\in \mathcal{H}(\sigma(g(T)))$.
			Note that $g(T)\in \mathcal{B}_{J}(V)$. Hence $f_{\operatorname{ext}_{\Pi}}(g(T))$ makes sense. In view of part (2) of Lemma \ref{lem:ext welldef}, we have
			\begin{align*}
				f_{\operatorname{ext}_{\Pi}}(g(T))\Pi&={\operatorname{ext}_{\Pi}}f(g(T))\Pi\\
				&=f(g(T))\Pi\\
				&=(f\circ g)(T)\Pi\\
				&=(f\circ g	)_{\operatorname{ext}_{\Pi}}(T)\Pi.
			\end{align*}
			Thus using Uniqueness Lemma \ref{lem:uniqueness}, we get $f_{\operatorname{ext}_{\Pi}}(g(T))=(f\circ g	)_{\operatorname{ext}_{\Pi}}(T)$ from the obvious fact that  both sides are in $\mathcal{B}_{J}(V)$. The other identity holds similarly.
			\item Let $g\in \mathcal{H}(\sigma(T))$ be such that $g(T)$ is intrinsic. The result then  follows from Lemma \ref{lem:SPi}.
			\item This follows from the classical Spectral Mapping Theorem and the result in (1) that $g(T)=	g_{\operatorname{ext}_{\Pi}}(T)=g_{\operatorname{lif}_{\Pi}}(T)$.
			
		\end{enumerate}
	\end{proof}
	
	\begin{mydef}[Transfer calculi for closed operators]\label{def:fct cal unbd}
		Let $V$ be a Banach space endowed with a decomposition structure $(J,\Pi)$.
		Let {$T\in \mathcal{U}_{J}(V;\Pi)$ be closed}  such that $\rho(T)\neq \varnothing$. For any $f\in \mathcal{H}(\sigma(T)\cup \{\infty\})$, we associate to the Riesz--Dunford operator $f(T)$ the two resulting operators
		\begin{eqnarray}
			f_{\operatorname{ext}_{\Pi}}(T):=\operatorname{ext}_{\Pi}(f(T));\\
			f_{\operatorname{lif}_{\Pi}}(T):=\operatorname{lif}_{\Pi}(f(T)).
		\end{eqnarray}
	\end{mydef}
	\begin{rem}
		Note that for any $f\in \mathcal{H}(\sigma(T)\cup \{\infty\})$, we always have the holomorphic functional calculus $f(T)\in \mathcal{B}(V)$. Hence there are no domain issues when applying ${\operatorname{ext}_{\Pi}}$ or ${\operatorname{lif}_{\Pi}}$ to $f(T)$.
	\end{rem}	
	\begin{rem}\label{rem:classical unbd dunford}

{Recall the classical holomorphic calculus for closed operators; see, for example, Dunford--Schwartz \cite{Dunford1958}.}
		Let $T$ be a closed operator such that $\rho(T)\neq \varnothing$.	By $\mathcal{H}(\sigma(T)\cup \{\infty\})$ we denote the family of all functions $f$ which are holomorphic on some neighborhood of $\sigma(T)$ and at infinity.
		As in the case of a bounded operator, the neighborhood need not be connected, and can depend on $f\in\mathcal{H}(\sigma(T)\cup \{\infty\})$.
		
{	Let $\alpha$ be a fixed point of $\rho(T)$, and define
		$	A = (\alpha -T)^{-1} .$
		Then $A\in \mathcal{B}(V)$.
		Let $\mathbb{K}$ denote the complex sphere, equipped with its usual topology. We let $\Phi\colon \mathbb{K}\to\mathbb{K}$ be the homeomorphism defined by
		\[
		\mu = \Phi(\lambda)=(\alpha-\lambda)^{-1},\qquad \Phi(\infty)=0,\qquad \Phi(\alpha)=\infty.
		\] It can be shown that, if $\alpha\in\rho(T)$, then $\Phi\bigl(\sigma(T)\cup\{\infty\}\bigr)=\sigma(A)$, and the relation
		\[
		\varphi(\mu)=f\bigl(\Phi^{-1}(\mu)\bigr)
		\]
		determines a one-to-one correspondence between $f\in\mathcal{H}(\sigma(T)\cup \{\infty\})$ and $\varphi\in \mathcal{H}(\sigma(A))$.}
		
		Now one can define
		\begin{eqnarray}
		f(T): = (f\circ \Phi^{-1})(A)	.
		\end{eqnarray}
		Then the following classical result holds: if $f\in \mathcal{H}(\sigma(T)\cup \{\infty\})$, then $f(T)$ is independent of the choice of $\alpha\in\rho(T)$. Moreover,
		\begin{eqnarray}\label{eq:unbd dunford c}
			f(T) = f(\infty)\mathcal{I}+\frac{1}{2\pi \sqrt{-1}}\int_{\partial U} (s-T)^{-1}f(s)ds,
		\end{eqnarray}
		Here  $U$ is an open set containing $\sigma(T)$ whose boundary  consists of finitely many Jordan curves, and satisfies that $f$ is holomorphic on $U\cup \partial U$. Let $\partial U$ carry the positive orientation with respect to the (possibly unbounded) set $U$.

		We collect the properties of the functional calculus for unbounded closed operators.
		If $f$ and $g$ are in $\mathcal{H}(\sigma(T)\cup \{\infty\})$, then we have
		\begin{enumerate}
			\item $(f+g)(T) = f(T)+g(T)$;
			\item $(fg)(T) = f(T)g(T)$;
			\item $\sigma(f(T)) = f\bigl(\sigma(T)\cup \{\infty\}\bigr)$;
			\item if $g\in\mathcal{H}(\sigma(T)\cup \{\infty\})$, $f\in\mathcal{H}(\sigma(g(T))\cup \{\infty\})$, and $F(s)=f\bigl(g(s)\bigr)$, then $F\in\mathcal{H}(\sigma(T)\cup \{\infty\})$ and $F(T)=f\bigl(g(T)\bigr)$.
		\end{enumerate}
	\end{rem}
	\begin{theorem}\label{thm:holo unbd}
		Let $V$ be a Banach space endowed with a decomposition structure $(J,\Pi)$.
		Let {$T\in \mathcal{U}_{J}(V;\Pi)$ be closed}  such that $\rho(T)\neq \varnothing$.  For any $f\in \mathcal{H}(\sigma(T)\cup \{\infty\})$, let $U$ be an open real-axis-symmetric set containing $\sigma(T)$ whose boundary  consists of finitely many Jordan curves, and satisfies that $f$ is holomorphic on $U\cup \partial U$. Let $\partial U$ carry the positive orientation with respect to the (possibly unbounded) set $U$. Then  we have
		\begin{eqnarray}
			f_{\operatorname{ext}_{\Pi}}(T)=f(\infty)_{\Pi}+\frac{1}{2{\pi}}\int_{\partial U} (Q_s(T)^{-1}\overline{s}_{\Pi}-TQ_s(T)^{-1})(f(s)\overline{\sqrt{-1}}ds)_{\Pi};\label{eq:fextpi unbd}\\
			f_{\operatorname{lif}_{\Pi}}(T)=f(\infty)_{\Pi}+\frac{1}{2{\pi}}\int_{\partial U} (f(s)\overline{\sqrt{-1}}ds)_{\Pi}(\overline{s}_{\Pi}-T)Q_s(T)^{-1}.\label{eq:flifpi unbd}
		\end{eqnarray}
		Here the integrals are valued in the space  $\mathcal{B}_{J}(V)$ under the operator norm topology. The integrals are independent of the choice of $U$.
		
		Moreover, the following hold.\begin{enumerate}
			\item If $g\in \mathcal{H}_{\R}(\sigma(T)\cup \{\infty\})$ is intrinsic, then $g_{\operatorname{ext}_{\Pi}}(T)=	g_{\operatorname{lif}_{\Pi}}(T)=g(T)$.
			\item If $g\in \mathcal{H}_{\R}(\sigma(T)\cup \{\infty\})$, $f\in \mathcal{H}(\sigma(T)\cup \{\infty\})$, then
			\begin{eqnarray}
				(g	f)_{\operatorname{ext}_{\Pi}}(T)=g(T)f_{\operatorname{ext}_{\Pi}}(T);\label{eq:unbd fg(T)}\\
				(gf)_{\operatorname{lif}_{\Pi}}(T)=f_{\operatorname{lif}_{\Pi}}(T)g(T).
			\end{eqnarray}
			\item If $g\in \mathcal{H}_{\R}(\sigma(T)\cup \{\infty\})$, $f\in \mathcal{H}(\sigma(g(T))\cup \{\infty\})$, then
			\begin{eqnarray}
				(f\circ g	)_{\operatorname{ext}_{\Pi}}(T)=f_{\operatorname{ext}_{\Pi}}(g(T));\\
				(f\circ g	)_{\operatorname{lif}_{\Pi}}(T)=f_{\operatorname{lif}_{\Pi}}(g(T))
			\end{eqnarray}
			\item If $g\in \mathcal{H}_{\R}(\sigma(T)\cup \{\infty\})$,  then
			$\sigma (g_{\operatorname{ext}_{\Pi}}(T))=\sigma (g_{\operatorname{lif}_{\Pi}}(T))=g(\sigma(T)\cup \{\infty\})$.
		\end{enumerate}
	\end{theorem}
	\begin{proof}
{Start from the classical formula \eqref{eq:unbd dunford c}. Since the extension and lifting maps are bounded real-linear on $\mathcal B(V)$, they commute with the operator-norm contour integral. Lemma~\ref{lem:s-T ext lif}, together with the scalar-ordering identities \eqref{eq:extsT}--\eqref{eq:lifsT}, yields \eqref{eq:fextpi unbd} and \eqref{eq:flifpi unbd}. The term at infinity becomes $f(\infty)_{\Pi}$.

For (1), let $g$ be intrinsic. Then $g(\infty)\in\mathbb R$. The proof of Theorem~\ref{thm:intrinsic fT} applies verbatim to the contour part because it uses only the resolvent covariance
\[
(s-T)^{-1}J=J(\bar s-T)^{-1}
\]
and conjugation symmetry of the contour; both remain valid for closed $T$. Hence $g(T)\in\mathcal B_J(V)$, and Lemma~\ref{lem:ext bd  proj} gives
\[
g_{\operatorname{ext}_{\Pi}}(T)=g_{\operatorname{lif}_{\Pi}}(T)=g(T).
\]

For (2), the classical product rule gives $(gf)(T)=g(T)f(T)=f(T)g(T)$. Since $g(T)\in\mathcal B_J(V)$, Lemma~\ref{lem:product of extlif} (whose domain condition is automatic for bounded operators) gives
\[
(gf)_{\operatorname{ext}_{\Pi}}(T)=g(T)f_{\operatorname{ext}_{\Pi}}(T),\qquad
(gf)_{\operatorname{lif}_{\Pi}}(T)=f_{\operatorname{lif}_{\Pi}}(T)g(T).
\]

For (3), part (1) gives $g(T)\in\mathcal B_J(V)$.
By the classical composition rule recalled in
Remark~\ref{rem:classical unbd dunford}(4), we have
\[
f(g(T))=(f\circ g)(T).
\]
Applying the extension and lifting maps to this identity,
and using Definitions~\ref{def:fct cal unbd}
and~\ref{def:fextflif}, we obtain
\[
\begin{aligned}
	(f\circ g)_{\operatorname{ext}_{\Pi}}(T)
	&=\operatorname{ext}_{\Pi}\bigl((f\circ g)(T)\bigr)\\
	&=\operatorname{ext}_{\Pi}\bigl(f(g(T))\bigr)\\
	&=f_{\operatorname{ext}_{\Pi}}(g(T)),
\end{aligned}
\]
and similarly,
\[
\begin{aligned}
	(f\circ g)_{\operatorname{lif}_{\Pi}}(T)
	&=\operatorname{lif}_{\Pi}\bigl((f\circ g)(T)\bigr)\\
	&=\operatorname{lif}_{\Pi}\bigl(f(g(T))\bigr)\\
	&=f_{\operatorname{lif}_{\Pi}}(g(T)).
\end{aligned}
\]

Finally, (4) follows from (1) and the classical extended spectral mapping theorem from Remark~\ref{rem:classical unbd dunford}.}
\end{proof}

\section{{Quaternionic and Clifford $S$-functional calculus}}
	{In this section we specialize the extension and lifting maps to quaternionic and Clifford modules.  The aim is not to redefine the established $S$-functional calculi, but to show how their operator formulas arise from complex component calculi together with the scalar-ordering structure developed in Section~2.}
	We remark that we do not rely on the Cauchy integral formula for slice hyperholomorphic functions.
	\subsection{{Slice hyperholomorphic functions}}
	Let $\mathbb H$ be the skew field of quaternions and denote $$\mathbb S:=\{i\in \mathbb H: i^2=-1\}.$$
	The real part of a quaternion $x = \xi_0+\sum_{l=1}^{3}\xi_l e_l$ is defined as $\operatorname{Re}(x) := \xi_0$, its imaginary part as $\underline x := \sum_{l=1}^{3}\xi_l e_l$, and its conjugate as $\overline{x} := \operatorname{Re}(x) -\underline x$. Furthermore, the modulus of $x$ is given by $|x|^2 = x\overline{x} = \overline{x}x = \sum_{l=0}^{3}\xi_l^2$, and hence its inverse is $x^{-1} = \overline{x}|x|^{-2}$.
	Any quaternion $x$ belongs to a complex plane $\mathbb{C}_i$: if we set
	\[
	i_x :=
	\begin{cases}
		\dfrac{1}{|\underline x|}\underline x, & \text{if } \underline x \neq 0,\\[4pt]
		\text{any } i\in \mathbb S, & \text{if } \underline x = 0,
	\end{cases}
	\]
	then $x = x_0 + i_x x_1$ with $x_0 = \operatorname{Re}(x)$ and $x_1=|\underline x|$. (In several situations we shall also set $i_x=0$ if $x\in\mathbb{R}$, which is sometimes more convenient.)
	
	Recall the notion of slice hyperholomorphic functions.
	\begin{mydef}\label{Def41}
		Let $U \subset \mathbb{H}$ be an  axially symmetric open set. A function $f \colon U \to \mathbb{H}$ is called a \emph{left slice function}, if it is of the form
		\begin{equation}\label{eq:left_slice_form}
			f(x) = \alpha(x_0, x_1) + i_x \beta(x_0, x_1) \qquad \forall x \in U,
		\end{equation}
		where $\alpha$ and $\beta$ are $\mathbb{H}$-valued functions satisfying the compatibility condition
		\begin{equation}\label{eq:compatibility}
			\alpha(x_0, x_1) = \alpha(x_0, -x_1) \quad \text{and} \quad \beta(x_0, x_1) = -\beta(x_0, -x_1).
		\end{equation}
		If, in addition, $\alpha$, $\beta$ satisfy the Cauchy--Riemann  equations
		\begin{equation}\label{eq:CR_equations}
			\frac{\partial}{\partial x_0}\alpha(x_0, x_1) = \frac{\partial}{\partial x_1}\beta(x_0, x_1)
			\quad \text{and} \quad
			\frac{\partial}{\partial x_1}\alpha(x_0, x_1) = -\frac{\partial}{\partial x_0}\beta(x_0, x_1),
		\end{equation}
		then $f$ is called \emph{left slice hyperholomorphic}.
		
		A function $f \colon U \to \mathbb{H}$ is called a \emph{right slice function}, if it takes the form
		\begin{equation}\label{eq:right_slice_form}
			f(x) = \alpha(x_0, x_1) + \beta(x_0, x_1) i_x \qquad \forall x \in U,
		\end{equation}
		where $\alpha$ and $\beta$ satisfy \eqref{eq:compatibility}. If, in addition, $\alpha$, $\beta$ satisfy \eqref{eq:CR_equations}, then $f$ is called \emph{right slice hyperholomorphic}.
		
		Finally, a left slice function $f = \alpha + i_x\beta$ is called an \emph{intrinsic slice function} if $\alpha$ and $\beta$ are $\mathbb{R}$-valued.
	Let $\mathcal{SH}_L(U)$ (resp.\ $\mathcal{SH}_R(U)$, resp.\ $\mathcal{SH}(U)$) denote the set of functions that are left slice hyperholomorphic (resp.\ right slice hyperholomorphic, resp.\ intrinsic slice hyperholomorphic) on some open axially symmetric set $U'$ with $U \subseteq U'$.
	\end{mydef}
	\begin{lemma}\label{lem:int slice funct}
		Let $U \subset \mathbb{H}$ be axially symmetric.	For any $f\in \mathcal{SH}_L(U)$, there exists $h_m\in \mathcal{SH}(U) $ and $e_m\in \mathbb H$  for $m=1,\dots,4$, such that
		$$f=\sum_{m=1}^4h_me_m.$$
	\end{lemma}
\begin{proof}
Choose an open axially symmetric set $U'\supseteq U$ on which $f$ is left slice hyperholomorphic. By Definition~\ref{Def41}, we can write
\[
f(x_0+Ix_1)=\alpha(x_0,x_1)+I\beta(x_0,x_1),
\qquad x_0+Ix_1\in U',\quad I\in\mathbb S,
\]
where $\alpha$ and $\beta$ satisfy \eqref{eq:compatibility} and \eqref{eq:CR_equations}.
Fix a real basis $e_1,\ldots,e_4$ of $\mathbb H$ and write
\[
\alpha=\sum_{m=1}^4\alpha_m e_m,
\qquad
\beta=\sum_{m=1}^4\beta_m e_m,
\]
with real-valued functions $\alpha_m$ and $\beta_m$.
Comparing coefficients shows that each pair $(\alpha_m,\beta_m)$ satisfies the same compatibility and Cauchy--Riemann equations. Hence
\[
h_m(x_0+Ix_1):=\alpha_m(x_0,x_1)+I\beta_m(x_0,x_1)
\]
defines an intrinsic slice hyperholomorphic function on $U'$, so $h_m\in\mathcal{SH}(U)$.
Substituting the two component expansions into the formula for $f$ gives
\[
f=\sum_{m=1}^4 h_m e_m.
\]
\end{proof}
	
	\subsection{Quaternionic $S$-functional calculus}
	
	In this subsection, we realize the quaternionic
	$S$-functional calculus through the decomposition structures
	and transfer maps developed above.

	\subsubsection{{Right quaternionic Banach modules}}
	
	Let $V$ be a Banach right $\mathbb H$-module. Let $R_p:V\to V, v\mapsto vp$ be the right multiplication operator for some $p\in \mathbb H$.
	We now equip $V$ with a decomposition structure. For any $i\in\mathbb S$, the right multiplication $R_i$ induces a complex structure on $V$; we denote the resulting complex Banach space by $V_{\mathbb C_i}$, where
	\begin{eqnarray}\label{eqdef:Vci}
		\spc\times V_{\mathbb{C}_i}\to V_{\mathbb{C}_i},\qquad \sqrt{-1}v:=vi.
	\end{eqnarray}
		We can choose  $j\in \mathbb S$ such that $ij=-ji$. Then we  define $J=R_j$. One can verify that $J$ satisfies:
	$$J^2=-\mathcal{I},\ J \text{ is  anti-linear on }V_{\mathbb{C}_i},\ \fsh{Jv}=\fsh{v}.$$ That is, $J$ is an $\epsilon$-conjugation of type $-1$ on $V_{\mathbb{C}_i}$ (see Definition \ref{def:Q str}).
	
	We emphasize that, in our description, for a quaternionic slice hyperholomorphic function $f:U\subset \mathbb H\to \mathbb H$, we still have no definition of $f(T)$ for any right quaternionic linear operator $T$. What we have is the classical holomorphic functional calculus $h(T)$, where $h$ is a holomorphic function $h:U'\subset \mathbb C\to \mathbb C$ {and $T: V_{\mathbb{C}_i}\to V_{\mathbb{C}_i}$}.

	\subsubsection{{Quaternionic Banach bimodules and decomposition structures}}
	
	Let $V_{\mathbb{C}_i}$ and $J=R_j$ be above, where $i,j\in \mathbb S$ with $i^2=j^2=-1, ij=-ji$.
	We further assume that $V$ is a Banach associative $\mathbb{H}$-bimodule, meaning the left and right scalar multiplications satisfy the compatibility condition:
	$$p(vq)=(pv)q,\qquad p,q\in \mathbb H, v\in V.$$
	Denote such bimodule by $\leftindex_{\mathbb H} V_{\mathbb H}$.
	Denote the left quaternionic multiplication on $V$ by
	\begin{eqnarray}\label{eq:Lp}
		L_p:V\to V, v\mapsto pv , \qquad p\in \mathbb H.
	\end{eqnarray}
	Then $L_i$ is a compatible complex structure operator of the $\epsilon$-conjugation $J$ on $V_{\mathbb{C}_i}$ (see Definition \ref{def:cptble}):
	$$L_iJ=L_iR_j=R_jL_i=JL_i.$$
	The compatible complex structure operator $L_i$  induces a  decomposition structure on $V_{\mathbb{C}_i}$ as discussed in subsection \ref{sec:compatible} and recalled below.
	
	Denote  the eigenspace of $L_i$ by $$V_{\mathbb{C}_i,\pm}:=\{v\in V\mid iv=\pm \sqrt{-1}v\}=\{v\in V\mid iv=\pm vi\}.$$ Then Lemma \ref{lem:V+=JV-} gives that $V_{\mathbb{C}_i,-}=JV_{\mathbb{C}_i,+}$ and $V=V_{\mathbb{C}_i,+}\oplus JV_{\mathbb{C}_i,+}$.
	Define
\begin{eqnarray}
		\Pi_i:={\Pi}_{L_i}:V\to V_{\mathbb{C}_i,+}
\end{eqnarray}
to be the projection onto $V_{\mathbb{C}_i,+}$ along $JV_{\mathbb{C}_i,+}=V_{\mathbb{C}_i,-}$ (see \eqref{eqdef:pi}). In view of Theorem \ref{thm:cpt Sss}, $(J,\Pi_i)$ is a decomposition structure on $V_{\mathbb{C}_i}$.
{The definition also gives the useful explicit formula
\begin{equation}\label{eq:Pi quaternionic explicit}
\Pi_i=\frac12\bigl(\mathcal I-L_iR_i\bigr),
\end{equation}
because $L_iR_i$ acts as $-\mathcal I$ on $V_{\mathbb C_i,+}$ and as $+\mathcal I$ on $V_{\mathbb C_i,-}$. The formula is used only as a consequence of the projection definition, in particular to make the independence of $\Pi_i$ from the auxiliary choice of $j$.}
	
	\begin{notation}
		Denote by $\mathcal{B}_{\mathbb H}(V)$ the class of all bounded right quaternionic linear operators and
{denote by $\mathcal{U}_{\mathbb H}(V)$ the class of all right quaternionic linear operators $T:\mathcal D(T)\to V$ whose domain is an $\mathbb H$-sub-bimodule. Closedness is not part of this notation; it will be imposed separately when a resolvent or a holomorphic functional calculus is used.}
\end{notation}
	Recall the notation $\mathcal{U}_J(V_{\spc_i};\Pi_i)$ in Notation \ref{nota:BJV}.
	\begin{lemma}\label{lem:KHV in KJV}
		Let $V$ be a Banach $\mathbb H$-bimodule. Then regarding $V$ as the  complex Banach space $V_{\mathbb{C}_i}$ with  decomposition structure $(J,\Pi_i)$, we have $\mathcal{U}_{\mathbb H}(V)\subseteq \mathcal{U}_J(V_{\spc_i};\Pi_i)$.
	\end{lemma}
	
	\begin{proof}
		For any $T\in \mathcal{U}_{\mathbb H}(V)$, clearly we have $TJ=JT$. It remains to show that $\Pi_i (\mathcal{D}(T))\subseteq \mathcal{D}(T)$.
		It follows from the condition that $\mathcal{D}(T)$ is a $\mathbb H$-sub-bimodule, that
		$$ivi\in \mathcal{D}(T), \qquad v\in \mathcal{D}(T).$$
		Note that $V=V_{\mathbb{C}_i,+}\oplus JV_{\mathbb{C}_i,+}$. We can decompose $v$ as $v=v_1+Jv_2=v_1+v_2j$ with
		$v_1,v_2\in V_{\mathbb{C}_i,+}$. Thus
		$$ivi=iv_1i+iv_2ji=-v_1+v_2j\in \mathcal{D}(T), \qquad v\in \mathcal{D}(T).$$
		This implies that $$\Pi_i v=v_1=\frac{v-ivi}{2}\in \mathcal{D}(T), \qquad v\in \mathcal{D}(T)$$ as desired.
	\end{proof}

	We shall clearly distinguish $\spc_i\subset \mathbb H$ from the standard complex plane $\spc$, and also to prove that our method is independent of the choice of $i$.	Let $$\tau_i:\spc\to \spc_i, \qquad a+b\sqrt{-1}\mapsto a+bi$$ be the canonical isomorphism, where $a,b\in \R$. Denote $s_i:=\tau_i(s)$.
	Recall the notation $s_{\Pi_i}$ (see Lemma \ref{lem:spi}). Then we have
	\begin{eqnarray}\label{eq:quater spi=Ls}
		{s}_{\Pi_i}=L_{s_i}, \qquad s\in  \mathbb C.
	\end{eqnarray}  Indeed, both ${s}_{\Pi_i}$ and $L_{s_i}$ are clearly bounded and right quaternionic linear.  Thus ${s}_{\Pi_i}, L_{s_i}\in \mathcal{B}_J(V_{\mathbb C_i})$. By direct calculations, for any $v\in {\Pi_i}(V)=V_{\mathbb{C}_i,+}$,  for $s=a+b\sqrt{-1}\in \spc$, $a,b\in \R$,  we have
	\begin{align*}
		{{s}}_{\Pi_i} v&=  {{s}}v\\
		&=av+b\sqrt{-1}v\\
		&=av+bvi\\
		&=av+biv\\
		&=L_{s_i} v.
	\end{align*}
	This shows that $ {s}_{\Pi_i}\Pi_i=L_{s_i}\Pi_i$. Hence it follows from  Uniqueness Lemma \ref{lem:uniqueness} that ${s}_{\Pi_i}=L_{s_i}$ as desired.

	To summarize, the procedure is then as follows.
	\begin{enumerate}
		\item Let $V$ be a Banach $\mathbb{H}$-bimodule. For any $i\in \mathbb S$,  $V$ can be regarded as the complex Banach space $V_{\spc_i}$.
		\item Choose $j\in \mathbb S$ such that $ij=-ji$.  Then  $J:=R_j:V\to V, v\mapsto vj$ is an $\epsilon$-conjugation of type $-1$.
		\item Define $$V_{\mathbb{C}_i,\pm}:=\{v\in V\mid iv=\pm vi\}.$$ Then we have $V=V_{\mathbb{C}_i,+}\oplus JV_{\mathbb{C}_i,+}$. We denote by $\Pi_i$ the projection
		$\Pi_i:V\to V_{\mathbb{C}_i,+}=\{v\in V\mid iv= vi\}$. Then $(J,\Pi_i)$ is a decomposition structure of $V_{\spc_i}$.
		\item The set $\mathcal{U}_{\mathbb H}(V)$ consisting of all (unbounded) quaternionic right linear operators whose domains are bi-submodules is contained in $\mathcal{U}_J(V;\Pi_i)$ (see Notation \ref{nota:BJV}).
		\item Let $\tau_i:\spc\to \spc_i, s\mapsto s_i$ be the canonical isomorphism.
				Then 	
		$$s_{\Pi_i}:=L_{s_i}, \qquad s\in \spc.$$
	\end{enumerate}

	\begin{lemma}\label{lem:intrinsic slice reduction}
{Let $V$ be a Banach $\mathbb H$-bimodule and let $T$ be a closed right quaternionic linear operator whose domain is an $\mathbb H$-sub-bimodule. If $T$ is unbounded, assume in addition that
\[
\rho_S(T)\cap\mathbb R\neq\varnothing.
\]
Let $h$ be intrinsic slice hyperholomorphic on a neighborhood of $\sigma_S(T)$ (and at $\infty$ in the unbounded case). For $i\in\mathbb S$ let $T_i$ denote the same operator regarded on the complex Banach space $V_{\mathbb C_i}$, and set
\[
\widetilde h(z):=\tau_i^{-1}\bigl(h(\tau_i(z))\bigr).
\]
Then $\widetilde h$ is independent of $i$, and the complex Riesz--Dunford operators $\widetilde h(T_i)$ are independent of $i$. Their common value is right quaternionic linear. Moreover, for every auxiliary $j\perp i$ and the associated decomposition structure $(R_j,\Pi_i)$,
\begin{equation}\label{eq:f(T) intrinsic coincides}
\widetilde h(T_i)
 =\widetilde h_{\operatorname{ext}_{\Pi_i}}(T_i)
 =\widetilde h_{\operatorname{lif}_{\Pi_i}}(T_i).
\end{equation}}
\end{lemma}
\begin{proof}
	Since $h$ is intrinsic, its complex representative $\widetilde h$
	is independent of the chosen imaginary unit.
	Fix $i\in\mathbb S$ and choose $j\perp i$.
	By Theorem \ref{thm:intrinsic fT},
	\[
	\widetilde h(T_i)R_j=R_j\widetilde h(T_i).
	\]
	Since $\widetilde h(T_i)$ is also complex linear on
	$V_{\mathbb C_i}$, it commutes with $R_i$.
	Hence it is right quaternionic linear.
	
	By part~(1) of Theorems~\ref{thm:dunf bd} and
	\ref{thm:holo unbd}, together with the retraction property in
	Lemma~\ref{lem:ext bd  proj}, we obtain
	\[
	\widetilde h_{\operatorname{ext}_{\Pi_i}}(T_i)
	=\operatorname{ext}_{\Pi_i}\bigl(\widetilde h(T_i)\bigr)
	=\widetilde h(T_i)
	=\operatorname{lif}_{\Pi_i}\bigl(\widetilde h(T_i)\bigr)
	=\widetilde h_{\operatorname{lif}_{\Pi_i}}(T_i).
	\]
	
	Let $i'\in\mathbb S$ and choose a unit quaternion $k$ such that
	$ik=ki'$.
	Then
	\[
	G:=R_k:V_{\mathbb C_i}\longrightarrow V_{\mathbb C_{i'}}
	\]
	is a bounded complex-linear isomorphism satisfying
	\[
	G\mathcal D(T)=\mathcal D(T),
	\qquad
	GT_i=T_{i'}G.
	\]
	The intertwining property of the complex holomorphic functional
	calculus therefore gives
	\[
	G\widetilde h(T_i)=\widetilde h(T_{i'})G.
	\]
	Since $\widetilde h(T_i)$ is right quaternionic linear, it
	commutes with $G=R_k$. Cancelling $G$ yields
	\[
	\widetilde h(T_i)=\widetilde h(T_{i'}),
	\]
	which proves slice independence.
\end{proof}
\begin{notation}\label{nota:extended S spectrum}
{For a closed right quaternionic linear operator $T$ on $V$, we write
\[
\widehat\sigma_S(T):=
\begin{cases}
\sigma_S(T),&T\in\mathcal B_{\mathbb H}(V),\\
\sigma_S(T)\cup\{\infty\},&\text{otherwise},
\end{cases}
\]
for the $S$-spectrum relevant to the bounded and unbounded functional calculus. This convention prevents the point at infinity from being inserted artificially in the bounded case.}
\end{notation}

Next let $T$ be a closed right quaternionic linear operator on $V$ whose domain is an $\mathbb H$-sub-bimodule. If $T$ is unbounded, we assume
\[
\rho_S(T)\cap\mathbb R\neq\varnothing.
\]
Let $f\in\mathcal{SH}_L(\widehat\sigma_S(T))$. Choose an axially symmetric open neighborhood $U$ of the relevant (extended) $S$-spectrum on which $f$ is slice hyperholomorphic.

For a fixed slice we first introduce a candidate operator, without yet identifying it with the established $S$-functional calculus.

\begin{enumerate}
\item The left multiplication by $i$ makes $\mathbb H$ a two-dimensional complex vector space, denoted $\leftindex_{\mathbb C_i}{\mathbb H}$. Choose a complex basis $p_1,p_2$. Then
\begin{eqnarray}\label{eqpf:f=f1f2}
f|_{U\cap\mathbb C_i}(x)=f_1(x)p_1+f_2(x)p_2,
\end{eqnarray}
with $\mathbb C_i$-valued holomorphic functions $f_1,f_2$. Put
\begin{equation}\label{eq:quater tilde fm}
\widetilde f_m:=\tau_i^{-1}f_m\tau_i,\qquad m=1,2.
\end{equation}
\item Define
\begin{equation}\label{eqdef:fT}
\Phi_{i,j}(f,T)
:=\sum_{m=1}^2(\widetilde f_m)_{\operatorname{ext}_{\Pi_i}}(T_i)L_{p_m},
\end{equation}
where the bounded or unbounded holomorphic calculus defined by the extension and lifting maps in Section~3 is used according as $T$ is bounded or unbounded.
\end{enumerate}
\begin{notation}\label{nota:H operator scalar multiplication}
	{For a  right quaternionic linear operator $T$ and $p\in\mathbb H$, we distinguish the two quaternionic scalar multiplications on operators by
		\[
		(p\mathbin{\cdot_{\mathbb H}}T)(v):=p\,T(v)=L_pT(v),
		\qquad
		(T\mathbin{\cdot_{\mathbb H}}p)(v):=T(pv)=TL_p(v).
		\]
		The symbol $\cdot_{\mathbb H}$ is used only when confusion with the  complex scalar multiplication of $\mathcal B(V_{\mathbb C_i})$ is possible.}
	Let $T$,  $f$ and $U$ satisfy the preceding hypotheses.	Define the left $S$-functional calculus $f(T)$ as:
		\begin{equation}\label{eq:quaternionic transferred S calculus}
			f(T):=	f(\infty)\mathbin{\cdot_{\mathbb H}}\mathcal I+
			\frac{1}{2\pi}\int_{\partial(U\cap\mathbb C_i)}
			\Bigl(\bigl(Q_p(T)^{-1}\mathbin{\cdot_{\mathbb H}}\bar p-TQ_p(T)^{-1}\bigr)
			\mathbin{\cdot_{\mathbb H}}dp(-i)\Bigr)\mathbin{\cdot_{\mathbb H}}f(p).
		\end{equation}
		The term involving $f(\infty)$ is omitted when $T$ is bounded.
\end{notation}

\begin{theorem}[Quaternionic $S$-functional calculus]\label{thm:quaternionic transfer realization}
	{Let $V$ be the associative quaternionic Banach bimodule fixed above, let $T$,  $f$ and $U$ satisfy the preceding hypotheses, and denote the given left multiplication by $L_pv=pv$ for $p\in \mathbb H$ and $v\in V$.  Then the candidate $\Phi_{i,j}(f,T)$ in \eqref{eqdef:fT} is independent of the choice of
		\begin{enumerate}
			\item  the admissible Cauchy
			domain $U$;
			\item the complex basis $p_1,p_2$ of $\leftindex_{\mathbb C_i}{\mathbb H}$;
			\item the auxiliary choice of $j\in\mathbb S$ with $ij=-ji$;
			\item the imaginary unit $i\in\mathbb S$.
		\end{enumerate}
	Its common value, denoted by $ \Phi(f,T)$, is right quaternionic linear.
	
	In particular, 	if $g\in \mathcal{SH}(\widehat\sigma_S(T))$ is intrinsic, then $g|_{\spc_i}(T)=\Phi(g,T)$ for any $i\in \mathbb S$. Hence $\Phi(g,T)$ only depends on the  quaternionic right module structure of $V$, independent of the left multiplication of $V$.
	
The operator $\Phi(f,T)$ is exactly the established left $S$-functional calculus $f(T)$.  The right-slice version is obtained analogously from $\operatorname{lif}_{\Pi_i}$.
		}
\end{theorem}
\begin{proof}
	{We give the unbounded computation; in the bounded case the same calculation uses Theorem~\ref{thm:dunf bd} and the terms involving $f(\infty)$ are omitted.

We first prove  the independence of four choices stated above.	The independence of $U$ follows from classical results.	  Fix $i$ and an auxiliary $j\perp i$, and let
		\[
		\gamma=\partial\bigl(\tau_i^{-1}(U\cap\mathbb C_i)\bigr).
		\]
		Write on the slice
		\[
		f(s_i)=f_1(s_i)p_1+f_2(s_i)p_2,
		\qquad
		\widetilde f_m=\tau_i^{-1}\circ f_m\circ\tau_i.
		\]
		By definition,
		\[
		\Phi_{i,j}(f,T)=\sum_{m=1}^2(\widetilde f_m)_{\operatorname{ext}_{\Pi_i}}(T_i)L_{p_m}.
		\]
		Apply Theorem~\ref{thm:holo unbd} to each component.  Since
		\[
		s_{\Pi_i}=L_{\tau_i(s)}=L_{s_i},\qquad s\in\mathbb C,
		\]
		we obtain
		\begin{align*}
			\Phi_{i,j}(f,T)
			&=\sum_{m=1}^2 L_{f_m(\infty)}L_{p_m}\\
			&\quad+\frac1{2\pi}\int_\gamma
			\bigl(Q_s(T)^{-1}L_{\overline{s_i}}-TQ_s(T)^{-1}\bigr)
			\sum_{m=1}^2
			\bigl(\overline{\sqrt{-1}}\,ds\bigr)_{\Pi_i}
			L_{f_m(s_i)}L_{p_m}.
		\end{align*}
		Here the first sum is absent in the bounded case.  Because the given left multiplication is an algebra representation and
		\[
		\sum_{m=1}^2 f_m(s_i)p_m=f(s_i),
		\qquad
		\sum_{m=1}^2 f_m(\infty)p_m=f(\infty),
		\]
		the component sums recombine to give
		\begin{align}
			\Phi_{i,j}(f,T)
			&=L_{f(\infty)}
			+\frac1{2\pi}\int_\gamma
			\bigl(Q_s(T)^{-1}L_{\overline{s_i}}-TQ_s(T)^{-1}\bigr)
			\bigl(\overline{\sqrt{-1}}\,ds\bigr)_{\Pi_i}L_{f(s_i)}.
			\label{eqpf:fT}
		\end{align}
		Again the term at infinity is omitted when $T$ is bounded.  This calculation explicitly shows how the two complex components and the basis elements $p_1,p_2$ recombine into the original quaternionic function $f$.
		
		The projection
		\[
		\Pi_i=\frac12(\mathcal I-L_iR_i)
		\]
		depends only on the slice $i$ and not on the auxiliary $j$.  Moreover $s_{\Pi_i}=L_{s_i}$, so the induced scalar operator also depends only on $i$.  Hence \eqref{eqpf:fT} contains neither the chosen basis nor the auxiliary $j$, proving the second and third independence statements.}

	We next prove the independent of $i$.	
 In view of Lemma \ref{lem:int slice funct}, we can  decompose $f$ into a sum of intrinsic functions:
$f=\sum_{m=1}^4h_me_m$, $h_m\in \mathcal{SH}(U), e_m\in \mathbb H, m=1,\dots,4$.
Then  we get from \eqref{eqpf:fT} that
\begin{eqnarray*}
	\Phi_{i,j}(f,T)&=&L_{f(\infty)}+\frac{1}{2{\pi}}\int_{\gamma} (Q_s(T)^{-1}L_{\overline{s_i}}-TQ_s(T)^{-1}){(\overline{\sqrt{-1}}ds)}_{\Pi_i}L_{f(s_i)}\\
	&=&\sum_{m=1}^4L_{h_m(\infty)}L_{e_m}+\sum_{m=1}^4\frac{1}{2{\pi}}\int_{\gamma} (Q_s(T)^{-1}L_{\overline{s_i}}-TQ_s(T)^{-1}){(\overline{\sqrt{-1}}ds)}_{\Pi_i}L_{h_m(s_i)}L_{e_m}\\
	&=&\sum_{m=1}^4\Big(L_{h_m(\infty)}+\frac{1}{2{\pi}}\int_{\gamma} (Q_s(T)^{-1}{\overline{s}}_{\Pi_i}-TQ_s(T)^{-1}){(\overline{\sqrt{-1}}ds)}_{\Pi_i}L_{h_m(s_i)}\Big)L_{e_m}\\
	&=&\sum_{m=1}^4\widetilde{(h_m)}_{\operatorname{ext}_{\Pi_i}}(T)L_{e_m}.
\end{eqnarray*}
It follows from Lemma \ref{lem:intrinsic slice reduction} that this is independent of the choice of $i$ and  $\Phi_{i,j}(f,T)$ is right quaternionic linear.

	Let $g\in \mathcal{SH}(\widehat\sigma_S(T))$ be intrinsic. We can take the complex basis $p_1=1,p_2=j$ in  $\leftindex_{\mathbb C_i}{\mathbb H}$. Then   \eqref{eqpf:f=f1f2} becomes
	$$g(x)=g(x)\cdot 1+0\cdot j, \qquad x\in U\cap \spc_i.$$
	Hence by formula \eqref{eqdef:fT}, we have
	$$\Phi(g,T)={(g|_{\spc_i})}_{\operatorname{ext}_{\Pi_i}}(T).$$
	In view of    Theorem \ref{thm:intrinsic fT} and  part (1) of Lemma \ref{lem:ext bd  proj}, we have
	$$g|_{\spc_i}(T)=\operatorname{ext}_{\Pi_i}(g|_{\spc_i}(T))=\Phi(g,T).$$
	Note that $g|_{\spc_i}(T)$ is defined on $V_{\spc_i}$ for some $i\in \mathbb S$, which only depends on the right multiplication of $V$.

	It remains only to compare the resulting operator with the standard integral.  Set $p=s_i=\tau_i(s)$ on the contour.  Since
	\[
	\bigl(\overline{\sqrt{-1}}\,ds\bigr)_{\Pi_i}=L_{dp(-i)},
	\]
	formula \eqref{eqpf:fT} becomes
	\[
	\Phi(f,T)=L_{f(\infty)}+\frac1{2\pi}
	\int_{\partial(U\cap\mathbb C_i)}
	\bigl(Q_p(T)^{-1}L_{\bar p}-TQ_p(T)^{-1}\bigr)
	L_{dp(-i)}L_{f(p)},
	\]
	again without the term at infinity in the bounded case. Recall the left $S$-functional calculus $f(T)$  defined  by \eqref{eq:quaternionic transferred S calculus}.
	 This completes the proof.
\end{proof}

	\begin{theorem}[Properties of the quaternionic $S$-functional calculus]\label{thm:quater holo unbd}
		Let $V$ be a   Banach quaternionic bimodule and $T$ be a closed right quaternionic linear operator.  If $T$ is unbounded, we assume that $\rho_S(T)\cap\mathbb R\neq\varnothing$.  The following hold.\begin{enumerate}
\item If  $f,h\in \mathcal{SH}_L(\widehat\sigma_S(T))$, then $(f+h)(T)=f(T)+h(T)$.
			\item If $f\in \mathcal{SH}_L(\widehat\sigma_S(T))$, then $(fp)(T)=f(T)p$ for any $p\in \mathbb H$.
			\item If $g\in \mathcal{SH}(\widehat\sigma_S(T))$ , $f\in \mathcal{SH}_L(\widehat\sigma_S(T))$, then
			\begin{eqnarray}
				(g	f)(T)=g(T)f(T)	\end{eqnarray}
			\item
			If $g\in  \mathcal{SH}(\widehat\sigma_S(T))$, $f\in \mathcal{SH}_L(\sigma_S(g(T)))$, then
			\begin{eqnarray}
				(f\circ g	)(T)=f(g(T)).
			\end{eqnarray}
			\item If $g\in  \mathcal{SH}(\widehat\sigma_S(T))$,  then
			$\sigma_S (g(T))=g(\widehat\sigma_S(T))$.
		\end{enumerate}
	\end{theorem}
	\begin{proof}
		Fix $i,j\in \mathbb S$ such that  $ij=-ji$. Then $V$ can be regarded as the complex Banach space $V_{\spc_i}$ endowed with the decomposition structure $(J, \Pi_i)$ as described in the previous subsection.
		
	(1) is trivial.
		We prove (2). Suppose $f\in \mathcal{SH}(U)$, here $U$ is a suitable neighborhood of $\sigma_S(T)$.
		 Recall \eqref{eqdef:fT} and Theorem~\ref{thm:quaternionic transfer realization}. Suppose  $$f|_{U\cap \spc_i}(x)=f_1(x)p_1+f_2(x)p_2, \qquad x\in U\cap \spc_i,$$ where  $p_1,p_2\in\leftindex_{\mathbb C_i} {\mathbb H}$ is a complex  basis of the complex vector space $\leftindex_{\mathbb C_i} {\mathbb H}$, just $\mathbb H$ as a set,  whose complex structure is induced by $L_i$. For $p=0$ the assertion is immediate. For any $p\neq 0$ in $\mathbb H$, we have $$fp=f_1p_1p+f_2p_2p,$$
		where $p_1p,p_2p$ is still a  	complex  basis of the complex vector space $\leftindex_{\mathbb C_i} {\mathbb H}$ since $p\neq 0$. Thus, using \eqref{eqdef:fT} and $f(T)=\Phi(f,T)$, we have
		$$(fp)(T)=\sum_{m=1}^2(f_m)_{\operatorname{ext}_{\Pi_i}}(T)L_{p_mp}=\sum_{m=1}^2(f_m)_{\operatorname{ext}_{\Pi_i}}(T)L_{p_m}L_p=f(T)p.$$
		
		We prove  (3).	Since $g$ is intrinsic, it follows that $g(x)\in \spc_i$ for $x\in U\cap \spc_i$ and hence the decomposition of $gf$ is  $$(gf)|_{U\cap \spc_i}(x)=g(x)f_1(x)p_1+g(x)f_2(x)p_2, \qquad x\in U\cap \spc_i.$$
		Here $U$ is a suitable neighborhood of $\sigma_S(T)$ such that $f,g\in \mathcal{SH}(U)$.
		Using the product rule in Theorem~\ref{thm:dunf bd} when $T$ is bounded and \eqref{eq:unbd fg(T)} when $T$ is unbounded, we have
		\begin{align*}
			(gf)(T)&=\sum_{m=1}^2(gf_m)_{\operatorname{ext}_{\Pi_i}}(T)L_{p_m}\\
			&=\sum_{m=1}^2g_{\operatorname{ext}_{\Pi_i}}(T){(f_m)}_{\operatorname{ext}_{\Pi_i}}(T)L_{p_m}\\
			&=g(T)f(T).
		\end{align*}
		{For (4), fix $i$ and write $f|_{\mathbb C_i}=\sum_{m=1}^2f_mp_m$. Since $g$ is intrinsic, $g(\mathbb C_i)\subseteq\mathbb C_i$. The complex composition rule from Theorem~\ref{thm:holo unbd} (or Theorem~\ref{thm:dunf bd} in the bounded case), applied to each component, gives
\[
(f\circ g)(T)=\sum_{m=1}^2(f_m\circ g)_{\operatorname{ext}_{\Pi_i}}(T)L_{p_m}
=\sum_{m=1}^2(f_m)_{\operatorname{ext}_{\Pi_i}}(g(T))L_{p_m}=f(g(T)).
\]
For (5), 	we shall identify $\spc_i$ with the standard $\spc$. By the classical spectral mapping theorem, we have
\[
\sigma_S(g(T))\cap\mathbb C_i
=\sigma(g|_{\mathbb C_i}(T))
=g\Bigl(\widehat\sigma_S(T)\Bigr){\cap\mathbb{C}_i}.
\]
 Both $S$-spectra are axially symmetric and the intrinsic $g$ maps conjugacy spheres to conjugacy spheres. Taking all slices gives $\sigma_S(g(T))=g(\widehat\sigma_S(T))$.}
	\end{proof}

\begin{rem}
{The first assertion deserves a structural interpretation.  In Gantner's one-sided theory \cite{Gantner2020MAMSintr}, the intrinsic $S$-functional calculus is singled out because it is independent of an arbitrary left quaternionic multiplication.  In the present language one can say more sharply what is happening at the operator-theoretic level: once a slice $\mathbb C_i$ is chosen, the intrinsic operator $h(T)$ is exactly the  complex Riesz--Dunford operator $\widetilde h(T_i)$.  The formulas involving $Q_s(T)$, $\operatorname{ext}_{\Pi_i}$ or $\operatorname{lif}_{\Pi_i}$ do not define additional intrinsic operators; they are different realizations of that same complex operator inside the quaternionic-linear operator class.
	   What becomes genuinely noncommutative on the operator side is the passage to nonintrinsic functions, where scalar ordering and additional left multiplication structure matter.}
\end{rem}

\begin{rem}\label{prop:left C right H}
	{Let $V$ be a Banach right $\mathbb H$-module with a bounded unital left $\mathbb C_i$-action commuting with the right multiplication, and choose imaginary unit $j\perp i$.  With the complex structure defined by $R_i$, set
		\[
		J=R_j,
		\qquad
		\Pi_i=\frac12(\mathcal I-L_iR_i).
		\]
		Then $(J,\Pi_i)$ is a decomposition structure and
		\[
		\mathcal B_J(V_{\mathbb C_i})=\mathcal B_{\mathbb H}(V).
		\]
		Consequently $\operatorname{ext}_{\Pi_i}$ and $\operatorname{lif}_{\Pi_i}$ are bounded real-linear retractions from $\mathcal B(V_{\mathbb C_i})$ onto the right quaternionic-linear operators.  Thus a compatible left $\mathbb C_i$-action already
		provides the scalar structure needed for the
		$\mathbb C_i$-valued functional calculus
		via the transfer maps.  A full left $\mathbb H$-multiplication is an additional datum: extending the given $\mathbb C_i$-action requires a right quaternionic-linear operator $K$ satisfying $K^2=-\mathcal I$ and $KL_z=L_{\bar z}K$ for $z\in\mathbb C_i$.  Such an extension is not determined by $(J,\Pi_i)$; see Proposition~\ref{prop:not full H left mult}.}
\end{rem}
\subsection{{Banach modules over Clifford algebras $\mathbb R_{p,q}$}}
\label{sec:Clifford Banach modules}

{
	Throughout the Clifford parts of this paper we assume
	\[
		q\geqslant1,\qquad n:=p+q\geqslant2.
	\]
	The algebraic definitions below make sense more generally, but the transfer
	constructions considered here require a negative unit $1$-vector and an
	orthogonal nonisotropic direction. We write
	$\mathbb R_{p,q}$ for the real Clifford algebra generated by
	$e_1,\ldots,e_n$ with
	\[
	e_re_\ell=-e_\ell e_r\qquad(r\neq\ell),
	\]
	and
	\[
	e_r^2=
	\begin{cases}
		+1,&1\leqslant r\leqslant p,\\[1mm]
		-1,&p<r\leqslant n.
	\end{cases}
	\]
	For a subset
	$
	A=\{i_1<\cdots<i_m\}\subseteq\{1,\ldots,n\},
$
	put
	\[
	e_A:=e_{i_1}\cdots e_{i_m},
	\qquad
	e_\varnothing:=1.
	\]
	Every $a\in\mathbb R_{p,q}$ has a unique expansion
	\[
	a=\sum_Aa_Ae_A,
	\qquad
	a_A\in\mathbb R.
	\]
	The Clifford conjugation is the anti-involution determined by
	$\bar e_r=-e_r$; hence
	\[
	\overline{e_A}=(-1)^{m(m+1)/2}e_A.
	\]
	
On $\mathbb R_{p,q}$ we use the  norm
\begin{equation}\label{eq:Clpq coefficient norm}
	|a|_2:=\left(\sum_A a_A^2\right)^{1/2},
\end{equation}
where $a=\sum_A a_A e_A$ is expressed in the standard monomial
basis. This is a norm on the underlying real vector space and
is distinct from the quadratic form defining the Clifford signature.
Multiplication satisfies
\[
|ab|_2\leqslant 2^{(p+q)/2}|a|_2|b|_2,
\qquad a,b\in\mathbb R_{p,q},
\]
since left multiplication by each basis monomial $e_A$ is a
signed permutation of the coefficient basis.
}

\begin{mydef}[Clifford Banach modules]
	\label{def:Clifford Banach module}
{
		A \emph{right Banach $\mathbb R_{p,q}$-module} is a right
		$\mathbb R_{p,q}$-module $V$ equipped with a complete  norm $\|\cdot\|$
		for which there exists $C_R\geqslant 1$ such that
		\[
		\|va\|
		\leqslant
		C_R\|v\|\,|a|_2,
		\qquad
		v\in V,\quad a\in\mathbb R_{p,q}.
		\]
		A left Banach $\mathbb R_{p,q}$-module is defined analogously:
		there exists $C_L\geqslant 1$ such that
		\[
		\|av\|
		\leqslant
		C_L|a|_2\|v\|.
		\]
		A \emph{two-sided Banach $\mathbb R_{p,q}$-module} has both
		multiplications, the real scalar multiplications agree, and
		\[
		a(vb)=(av)b,
		\qquad
		a,b\in\mathbb R_{p,q},\quad v\in V.
		\]
	}
\end{mydef}

\begin{example}
	\label{ex:standard Clifford module}
	{
		Let $X$ be a real Banach space and set
		\[
		X_{p,q}
		:=
		X\otimes_{\mathbb R}\mathbb R_{p,q}
		=
		\left\{
		\sum_Ax_Ae_A:x_A\in X
		\right\}.
		\]
		With the natural left and right Clifford multiplications and the norm
		\[
		\left\|
		\sum_Ax_Ae_A
		\right\|_{X_{p,q}}
		:=
		\left(
		\sum_A\|x_A\|_X^2
		\right)^{1/2},
		\]
		$X_{p,q}$ is a two-sided Banach
		$\mathbb R_{p,q}$-module.
		
		For every fixed generator $e_r$, left and right multiplication by
		$e_r$ act on the coefficient family by signs and permutations and are
		therefore bounded.  For a general $1$-vector, however, it is convenient
		not to impose an isometry property on the original Banach norm.
		The following equivalent renorming provides exactly the complex-norm
		and anti-linear-isometry properties required by the decomposition
		structure.
	}
\end{example}

\begin{lemma}[Slice-compatible equivalent norm]
	\label{lem:Clifford slice renorm}
	{
		Let $V$ be a right Banach $\mathbb R_{p,q}$-module,  and let
		$i,j$ be orthogonal unit $1$-vectors satisfying
		\begin{equation}\label{eq:ij signature}
			i^2=-1,
			\qquad
			j^2=\epsilon,
			\qquad
			ij=-ji,
			\qquad
			\epsilon\in\{1,-1\}.
		\end{equation}
		Put
		$
		\mathbb C_i
		:=
		\operatorname{span}_{\mathbb R}\{1,i\}
		$
		and define
		\[
		A_i(v)
		:=
		\sup_{\theta\in\mathbb R}
		\|v(\cos\theta+i\sin\theta)\|,
		\]
		\[
		B_{i,j}(v)
		:=
		\sup_{\theta\in\mathbb R}
		\|vj(\cos\theta+i\sin\theta)\|.
		\]
		Set
		\begin{equation}\label{eq:Clifford equivalent complex norm}
			\|v\|_{i,j}
			:=
			\max\{A_i(v),B_{i,j}(v)\}.
		\end{equation}
		Then $\|\cdot\|_{i,j}$ is an equivalent complete norm on $V$ such that
		\[
		\|vz\|_{i,j}
		=
		|z|\|v\|_{i,j},
		\qquad
		z\in\mathbb C_i,
		\]
		and
		\[
		\|vj\|_{i,j}
		=
		\|v\|_{i,j}.
		\]
		Consequently the right $\mathbb C_i$-action makes
		$(V,\|\cdot\|_{i,j})$ a complex Banach space
		$V_{\mathbb C_i}$, and
		\[
		J:=R_j,\qquad R_j(v)=vj,
		\]
		is an anti-linear isometry satisfying
		\begin{equation}\label{eq:J type from signature}
			J^2=\epsilon\mathcal I.
		\end{equation}
		If $V$ is two-sided, the left Clifford multiplication remains bounded for the
		equivalent norm $	\|\cdot\|_{i,j}$. Passing to this norm does not change boundedness,
		invertibility, spectra, or strong convergence.
	}
\end{lemma}

\begin{proof}
	{
		The sets
		\[
		\{\cos\theta+i\sin\theta:\theta\in\mathbb R\}
		\]
		and
		\[
		\{j(\cos\theta+i\sin\theta):\theta\in\mathbb R\}
		\]
		are compact subsets of the finite-dimensional algebra
		$\mathbb R_{p,q}$. Hence the norm estimate gives constants
		$c_1,c_2>0$ such that
		\[
		\|v\|
		\leqslant
		A_i(v)
		\leqslant
		c_1\|v\|,
		\qquad
		B_{i,j}(v)
		\leqslant
		c_2\|v\|.
		\]
		Thus \eqref{eq:Clifford equivalent complex norm} is equivalent to the
		original norm and is complete.
		
		Let		$
		z=re^{i\varphi}\in\mathbb C_i.
		$
		Then
		$
		A_i(vz)=rA_i(v).
		$
		Since $ij=-ji$, we get
		$
		e^{i\varphi}j
		=
		je^{-i\varphi},
		$
		and therefore
		$
		B_{i,j}(vz)=rB_{i,j}(v).
		$
		Hence
		\[
		\|vz\|_{i,j}
		=
		|z|\|v\|_{i,j}.
		\]
		
		Moreover, due to  $j^2=\epsilon=\pm1$, we have
		$
		A_i(vj)=B_{i,j}(v),
		$
		and
		$
		B_{i,j}(vj)
		=
		A_i(v).
		$
		 Thus
		\[
		\|vj\|_{i,j}
		=
		\|v\|_{i,j}.
		\]
		Finally, for $z\in\mathbb C_i$,
		\[
		zj=j\bar z,
		\]
		and hence
		\[
		J(vz)=(vz)j=(vj)\bar z=J(v)\bar z.
		\]
		Thus $J=R_j$ is an anti-linear isometry and
	$
		J^2=\epsilon\mathcal I.
	$
		
		If the left Clifford multiplication is bounded, associativity gives
		\[
		A_i(av)\leqslant C_L|a|_2A_i(v),
		\qquad
		B_{i,j}(av)\leqslant C_L|a|_2B_{i,j}(v),
		\]
		so it remains bounded for the equivalent norm $	\|\cdot\|_{i,j}$.
	}
\end{proof}

{	We denote by $\mathcal B_{\mathbb R_{p,q}}(V)$ the real Banach algebra of
	bounded right $\mathbb R_{p,q}$-linear operators on $V$.
		If $V$ is a two-sided Banach $\mathbb R_{p,q}$-module, then
	$\mathcal B_{\mathbb R_{p,q}}(V)$ is a closed real subalgebra of
	$\mathcal B_{\mathbb R}(V)$ and hence a real Banach algebra under the
	operator norm. For
	$a\in\mathbb R_{p,q}$ and
	$T\in\mathcal B_{\mathbb R_{p,q}}(V)$ define
	\[
(a\mathbin{\cdot_{\mathbb R_{p,q}}}T)(v):=a\,T(v)=L_aT(v),
\qquad
(T\mathbin{\cdot_{\mathbb R_{p,q}}}a)(v):=T(av)=TL_a(v).
\]
	Associativity and right $\mathbb R_{p,q}$-linearity show that both $a\cdot_{\mathbb R_{p,q}}T$ and
	$T\cdot_{\mathbb R_{p,q}} a$ belong to $\mathcal B_{\mathbb R_{p,q}}(V)$. Moreover,
	\[
	\|a\cdot_{\mathbb R_{p,q}}T\|
	\leqslant
	C_L|a|_2\|T\|,
	\qquad
	\|T\cdot_{\mathbb R_{p,q}}a\|
	\leqslant
	{C_L}|a|_2\|T\|.
	\]
	Thus $\mathcal B_{\mathbb R_{p,q}}(V)$, equipped with the operator
	norm, is itself a two-sided Banach
	$\mathbb R_{p,q}$-module.
}

\begin{example}
	\label{def:full Clifford operator}
	{
		Let
	$
		X_{p,q}
		=
		X\otimes_{\mathbb R}\mathbb R_{p,q}.
	$
		Given
		$T_A\in\mathcal B_{\mathbb R}(X)$, define
	$
		\widehat T
		=
		\sum_AT_Ae_A
	$
		by
		\[
		\widehat T
		\left(
		\sum_Bx_Be_B
		\right)
		=
		\sum_{A,B}T_A(x_B)e_Ae_B.
		\]
		Then $\widehat T$ is right
		$\mathbb R_{p,q}$-linear. The norm
		\[
		\|\widehat T\|_{\mathrm{full}}
		:=
		\sum_A
		\|T_A\|_{\mathcal B(X)}
		\]
		gives the corresponding concrete full-operator Banach space.
	}
\end{example}

\begin{rem}
	\label{rem:Clpq Banach norm}
	{
		The positive coefficient norm
		\eqref{eq:Clpq coefficient norm} is used only to control the Banach
		module multiplications. No compatibility with the indefinite quadratic form of
		$\mathbb R_{p,q}$ is required. The transfer construction below
		depends on the bounded two-sided Clifford multiplication together with the
		relations
		\[
		i^2=-1,\qquad
		j^2=\epsilon,\qquad
		ij=-ji,
		\]
		and therefore accommodates both values of the type
		$\epsilon=\pm1$.
	}
\end{rem}

\subsection{Clifford $S$-functional calculus}
\label{sec:Clpq transfer calculus}
{In this section, $V$ is a two-sided Banach module over the Clifford algebra.}
We assume   $q\geqslant1$
and $n=p+q\geqslant2$ as before.

{
	Let
	\[
	E_-
	:=
	\operatorname{span}_{\mathbb R}
	\{e_{p+1},\ldots,e_{n}\}
	\]
	and denote by
	\begin{equation}\label{eq:Clpq imaginary units}
		\mathbb S
		:=
		\{i\in E_-:i^2=-1\}
	\end{equation}
	the sphere of negative unit $1$-vectors. Since $q\geqslant 1$, we have $\mathbb{ S}\neq \varnothing$.
	For every
	$i\in\mathbb S$,
	\[
	\mathbb C_i
	=
	\{x+yi:x,y\in\mathbb R\}
	\]
	is a copy of the complex plane.
	
	Fix $i\in\mathbb S$ and choose an orthogonal unit $1$-vector $j${$\in\operatorname{span}_{\mathbb R}
	\{e_{1},\ldots,e_{n}\}
$}
	satisfying
	\[
	j^2=\epsilon,\qquad ij=-ji
	\qquad
	\epsilon\in\{1,-1\}.
	\]
 By Lemma~\ref{lem:Clifford slice renorm}, the right
	$\mathbb C_i$-multiplication makes $V$ a complex Banach space
	$V_{\mathbb C_i}$ and
	\[
	J:=R_j
	\]
	is an anti-linear isometry satisfying
	$
	J^2=\epsilon\mathcal I.
	$
}

{
	Consider the two eigenspaces
	\[
	V_{\mathbb C_i,\pm}
	:=
	\{v\in V:iv=\pm vi\}.
	\]
	If $x\in V_{\mathbb C_i,+}$, then
	\[
	i(xj)=-(xj)i,
	\]
	so $xj\in V_{\mathbb C_i,-}$. Conversely, if
	$y\in V_{\mathbb C_i,-}$, then
	\[
	x:=yj^{-1}=\epsilon yj
	\]
	belongs to $V_{\mathbb C_i,+}$ and $xj=y$. Hence
	\[
	V_{\mathbb C_i,-}
	=
	JV_{\mathbb C_i,+},
	\qquad
	V
	=
	V_{\mathbb C_i,+}
	\oplus
	JV_{\mathbb C_i,+}.
	\]
	
	Let
	\begin{equation}\label{eq:Clifford Pi projection}
		\Pi_i:
		V\longrightarrow V_{\mathbb C_i,+}
	\end{equation}
	be the projection onto $V_{\mathbb C_i,+}$ along
	$JV_{\mathbb C_i,+}$. Then
	$
	(J,\Pi_i)
$	is a decomposition structure of type $\epsilon$. Explicitly,
	\begin{equation}\label{eq:Clifford Pi}
		\Pi_i
		=
		\frac12
		\bigl(
		\mathcal I-L_iR_i
		\bigr).
	\end{equation}
	In particular, $\Pi_i$ depends only on  $i$ and not on the
	auxiliary choice of $j$.
	
Define
	\[
	\tau_i:
	\mathbb C\longrightarrow\mathbb C_i,
	\qquad
	\tau_i(a+b\sqrt{-1})=a+bi.
	\]
	Then $L_{\tau_i(z)}$ commutes with $J$ and agrees with the complex
	scalar operator on $\Pi_i(V)$. By the uniqueness property of the
	extension map, we get
	\begin{equation}\label{eq:Clifford zPi}
		z_{\Pi_i}
		=
		L_{\tau_i(z)},
		\qquad
		z\in\mathbb C.
	\end{equation}
}

\begin{rem}
	\label{rem:Clpq two types}
	{
		The sign of the second Clifford direction determines the type of the
		decomposition structure:
		\[
		j^2=-1
		\quad\Longrightarrow\quad
		J^2=-\mathcal I,
		\]
		whereas
		\[
		j^2=+1
		\quad\Longrightarrow\quad
		J^2=\mathcal I.
		\]
		Thus Clifford algebras of mixed signature provide concrete
		realizations of both types occurring in the abstract transfer theory.
	}
\end{rem}

{We present the bounded case; the unbounded case is analogous.
		For $T\in\mathcal B_{\mathbb R_{p,q}}(V)$, let $T_i$ denote the same
	operator regarded as a bounded complex-linear operator on
	$V_{\mathbb C_i}$. Since $T$ is right $\mathbb R_{p,q}$-linear, we have
	$
	T_iJ=JT_i.
	$
	We define
	\[
	\sigma_S(T)
	:=
	\left\{
	x+yi:
	i\in\mathbb S,\;
	Q_{x+yi}(T)\text{ is not invertible}
	\right\}.
	\]
}
{Applying Theorem~\ref{thm:sigT=sigST} to $T_i$ with the
	$\epsilon$-conjugation $J=R_j$ gives
	\begin{equation}\label{eq:Clifford slice spectrum preliminary}
		\tau_i\sigma(T_i)
		=
		\sigma_S(T)\cap\mathbb C_i.
	\end{equation}
For any
	\[
	z\in\rho(T_i)\subseteq \spc,
	\qquad
	s=\tau_i(z),
	\]
	define
	\begin{equation}\label{eq:Clifford transferred resolvent preliminary}
		S_L^{-1}(s,T)
		:=
		Q_s(T)^{-1}L_{\bar s}
		-
		TQ_s(T)^{-1}.
	\end{equation}
	Since
$
	\bar z_{\Pi_i}
	=
	L_{\bar s},
$
	Lemma~\ref{lem:s-T ext lif} yields
	\begin{equation}\label{eq:Clifford SL equals ext}
		S_L^{-1}(s,T)
		=
		\operatorname{ext}_{\Pi_i}
		(z-T_i)^{-1}.
	\end{equation}
	Thus $S_L^{-1}(s,T)$ is the extension of the  complex
	resolvent on the slice. Its explicit expression also shows that
	\[
	S_L^{-1}(s,T)
	\in
	\mathcal B_{\mathbb R_{p,q}}(V).
	\]
	In particular, this operator is independent of the auxiliary choice
	of $j$.
}

{We now recall the definition of left slice hyperholomorphic function with values in a Clifford algebra. Following the $\mathcal W$-notation for slice cones used by Dou--Ren--Sabadini \cite{Dou2023JEMS,DouRenSabadini2023Annali},  let $\mathcal{W}:=\cup_{i\in\mathbb{S}} \mathbb{C}_i$ and $U \subset \mathcal{W}$ be an  axially symmetric open set. A function $f \colon U \to \mathbb{R}_{p,q}$ is called a \emph{left slice function}, if it is of the form
		\begin{equation}\label{eq:left_slice_form1}
			f(x) = \alpha(x_0, x_1) + i_x \beta(x_0, x_1) \qquad \forall x \in U,
		\end{equation}
		where $\alpha$ and $\beta$ are $\mathbb{R}_{p,q}$-valued functions satisfying the compatibility condition
		\begin{equation}\label{eq:compatibility1}
			\alpha(x_0, x_1) = \alpha(x_0, -x_1) \quad \text{and} \quad \beta(x_0, x_1) = -\beta(x_0, -x_1).
		\end{equation}
		If, in addition, $\alpha$, $\beta$ satisfy the Cauchy--Riemann  equations
		then $f$ is called \emph{left slice hyperholomorphic}. An analogous definition can be given in the case of right slice hyperholomorphic functions (see Definition \ref{Def41}).}
{
Let $f$ be a left slice hyperholomorphic
	$\mathbb R_{p,q}$-valued function on an axially symmetric
	neighborhood ${\Omega}$ of $\sigma_S(T)$. Fix $i\in\mathbb S$ and regard $\mathbb R_{p,q}$ as a left $\spc_i$-vector space.
	 Choose an arbitrary
	basis $\{u_A\}_{A\in \Lambda}$ of the $\spc_i$-vector space $\mathbb R_{p,q}$.
	Therefore the restriction of
	$f$ to $\mathbb C_i$ has the unique splitting
	\begin{equation}\label{eq:Clifford splitting}
		f(s)
		=
		\sum_{A\in \Lambda}
		F_A(s)u_A,\qquad s\in 	{\Omega}\cap\mathbb C_i
	\end{equation}
	where
$
	F_A:
	{\Omega}\cap\mathbb C_i
	\longrightarrow
	\mathbb C_i
$
	is holomorphic. Put
	\[
	\widetilde F_A
	:=
	\tau_i^{-1}\circ F_A\circ\tau_i.
	\]
}

\begin{mydef}
	\label{def:Clifford component construction}
	{
		Define
		\begin{equation}\label{eq:Clifford transfer calculus}
			\Phi_{i,j}(f,T)
			:=
			\sum_{A\in \Lambda}
			(\widetilde F_A)_{\operatorname{ext}_{\Pi_i}}(T_i)
			L_{u_A}.
		\end{equation}
	}
\end{mydef}

\begin{theorem}[Clifford $S$-functional calculus]
	\label{thm:clifford transfer realization}
	{
		Let $V$ be a two-sided Banach $\mathbb R_{p,q}$-module
		with $q\geqslant1$ and $n:=p+q\geqslant2$, let
		$T\in\mathcal B_{\mathbb R_{p,q}}(V)$, and let $f$ be
		a left slice hyperholomorphic $\mathbb R_{p,q}$-valued
		function on an axially symmetric neighborhood $\Omega$
		of $\sigma_S(T)$. Let $U$ be any admissible axially
		symmetric Cauchy domain satisfying
		$\sigma_S(T)\subset U$ and $\overline U\subset\Omega$.
		
		The operator $\Phi_{i,j}(f,T)$ is independent of the
		auxiliary $1$-vector $j$, of the basis
		$\{u_A\}_{A\in\Lambda}$ of the $\spc_i$-vector space
		$\mathbb R_{p,q}$, of the imaginary unit $i$, and of
		the admissible Cauchy domain $U$.
		Its common value, denoted by $\Phi(f,T)$, belongs to
		$\mathcal B_{\mathbb R_{p,q}}(V)$ and satisfies
		\begin{equation}\label{eq:Clifford component integral}
			\Phi(f,T)
			=
			\frac1{2\pi}
			\int_{\partial(U\cap\mathbb C_i)}
			S_L^{-1}(s,T)\cdot_{\mathbb R_{p,q}}(ds_i\,f(s)),
			\qquad ds_i:=ds(-i).
		\end{equation}
		
		In particular, if $g$ is intrinsic on an axially
		symmetric neighborhood of $\sigma_S(T)$ and
		\[
		\widetilde g(z)
		:=\tau_i^{-1}\bigl(g(\tau_i(z))\bigr),
		\]
		then $\widetilde g$ is independent of $i$ and
		\begin{equation}
			\label{eq:Clifford intrinsic reduction preliminary}
			\Phi(g,T)=\widetilde g(T_i),
		\end{equation}
		where the right-hand side is independent of $i$
		and belongs to $\mathcal B_{\mathbb R_{p,q}}(V)$.
		
		The analogous right-slice construction is obtained
		from $\operatorname{lif}_{\Pi_i}$ and the corresponding
		right splitting.
	}
\end{theorem}

\begin{proof}
	Let symbols be as used above.
	For the splitting \eqref{eq:Clifford splitting},
	Theorem~\ref{thm:dunf bd} together with
	\eqref{eq:Clifford zPi} and
	\eqref{eq:Clifford SL equals ext} gives
	\[
	(\widetilde F_A)_{\operatorname{ext}_{\Pi_i}}(T_i)
	=
	\frac1{2\pi}
	\int_{\partial(U\cap\mathbb C_i)}
	S_L^{-1}(s,T)\,L_{ds_i}\,L_{F_A(s)}.
	\]
	Multiplying by $L_{u_A}$ and summing over $A$ yields
	\[
	\begin{aligned}
		\Phi_{i,j}(f,T)
		&=
		\frac1{2\pi}
		\int_{\partial(U\cap\mathbb C_i)}
		S_L^{-1}(s,T)\,L_{ds_i}\,
		L_{\sum_A F_A(s)u_A}
		\\
		&=
		\frac1{2\pi}
		\int_{\partial(U\cap\mathbb C_i)}
		S_L^{-1}(s,T)\cdot_{\mathbb R_{p,q}}
		(ds_i\,f(s)).
	\end{aligned}
	\]
	This proves \eqref{eq:Clifford component integral}
	and shows independence of $j$ and the splitting basis.
	Independence of $U$ follows from the ordinary
	Riesz--Dunford calculus of the component functions.

	We next consider the intrinsic case. Let $h$ be intrinsic.
	As in the quaternionic case, the intrinsic complex
	functional calculus preserves commutation with
	anti-linear operators commuting with $T_i$.
	Applying this to the right multiplications by
	Clifford generators orthogonal to $i$, and using
	complex linearity for $R_i$, shows that
	\[
	\widetilde h(T_i)\in\mathcal B_{\mathbb R_{p,q}}(V).
	\]
	
	For $i,i'\in\mathbb S$, choose an invertible
	$u\in\mathbb R_{p,q}$ satisfying $iu=ui'$:
	take $u=i+i'$ if $i'\neq-i$, and an orthogonal
	unit $1$-vector if $i'=-i$.
	The intertwining property of the ordinary complex
	holomorphic functional calculus gives
	\[
	R_u\widetilde h(T_i)
	=
	\widetilde h(T_{i'})R_u.
	\]
	Since $\widetilde h(T_i)$ is right
	$\mathbb R_{p,q}$-linear, it commutes with $R_u$.
	Hence
	\[
	\widetilde h(T_i)=\widetilde h(T_{i'}).
	\]
	Thus $\widetilde h(T_i)$ is independent of $i$.
Since $\widetilde h(T_i)$ commutes with $J$,
Lemma~\ref{lem:ext bd  proj} gives
\[
\widetilde h_{\operatorname{ext}_{\Pi_i}}(T_i)
=
\widetilde h(T_i).
\]
Consequently,
\[
\Phi(h,T)=\widetilde h(T_i).
\]

For general $f$, we can
write
\[
f=\sum_{\nu=1}^N h_\nu b_\nu,
\]
where each $h_\nu$ is intrinsic.
Since $\widetilde h_\nu(T_i)$ is independent of $i$,
we simply write it as $\widetilde h_\nu(T)$.
Thus
\[
\begin{aligned}
	\Phi_{i,j}(f,T)
	&=
	\sum_{\nu=1}^N
	\frac1{2\pi}
	\int_{\partial(U\cap\mathbb C_i)}
	S_L^{-1}(s,T)\cdot_{\mathbb R_{p,q}}
	(ds_i\,h_\nu(s)b_\nu)
	\\
	&=
	\sum_{\nu=1}^N
	\widetilde h_\nu(T)L_{b_\nu}.
\end{aligned}
\]
The last expression is independent of $i$ and $j$.
Since each $\widetilde h_\nu(T)$ and $L_{b_\nu}$
is right $\mathbb R_{p,q}$-linear,
\[
\Phi(f,T)\in\mathcal B_{\mathbb R_{p,q}}(V).
\]This completes the proof.
\end{proof}

\begin{rem}
	\label{rem:Clifford calculus comparison}
	{
		The preceding construction is obtained entirely from  complex
		functional calculus on the slice $\mathbb C_i$ and the transfer maps
		associated with the decomposition structures $(R_j,\Pi_i)$.  In
		particular, no positive-definiteness assumption on the quadratic form
		of $\mathbb R_{p,q}$ enters the construction.
		
		The intrinsic case requires only a right Banach
		$\mathbb R_{p,q}$-module structure, since the
		right $\mathbb R_{p,q}$-linearity and slice independence
		of $\widetilde g(T_i)$ follow from the ordinary
		complex functional calculus without using
		left Clifford multiplication.
			}
\end{rem}

\begin{rem}
	\label{rem:general Clifford module}
	{
		The proof of
		Theorem~\ref{thm:clifford transfer realization}
		does not require a tensor-product structure
		\[
		V
		=
		X\otimes_{\mathbb R}\mathbb R_{p,q}.
		\]
		It uses only the associative two-sided Clifford multiplication, boundedness of
		the module multiplications, and the slice-compatible norm supplied by
		Lemma~\ref{lem:Clifford slice renorm}. A general two-sided
		$\mathbb R_{p,q}$-module need not possess a preferred
		coefficient decomposition of its vectors, nor need every right
		$\mathbb R_{p,q}$-linear operator have a representation
		$\sum_AT_Ae_A$.
	}
\end{rem}
\section{{Spectral measures and bounded spectral operators}}\label{sec:abstract spectral theory}

{This section gives the second abstract application of the transfer method.  Starting from a bounded complex  spectral operator commuting with $J$, we first establish the conjugation covariance of its resolution of the identity and then transfer the resulting spectral measure and the spectral decomposition.  Quaternionic and Clifford cases are postponed to Section~6.}

\subsection{{Classical spectral operators and conjugation covariance}}
	
	Denote by $\mathscr{B}(\Sigma)$ the $\sigma$-algebra of  Borel sets on $\Sigma\subseteq\spc$.
	
We use the countably additive form of a spectral measure
and the Borel resolution of the identity as in
Dunford--Schwartz; compare
\cite[Definition~5, p.~1931 and Corollary~8, p.~1935]{Dunford1971}.
\begin{mydef}\label{def:spec measure}
		Let $V$ be a Banach space. A \textbf{spectral measure on $\mathscr{B}(\Sigma)$}  is a function $E:\mathscr{B}(\Sigma)\to \mathcal{B}(V)$ that satisfies
		\begin{enumerate}
			\item $E(\Delta)$ is a continuous projection satisfying $\|E(\Delta)\| \leqslant K$ for all {$\Delta \in \mathscr{B}(\Sigma)$}, where $K>0$ is a constant independent of $\Delta$;
			\item $E(\varnothing) = 0$ and $E(\Sigma
			) = I$;
			\item   $E(\Delta_1 \cap \Delta_2) = E(\Delta_1)E(\Delta_2)$ for all $\Delta_1, \Delta_2 \in \mathscr{B}(\Sigma)$;
			\item  for every sequence $(\Delta_n)_{n\in\mathbb{N}}$ consisting of pairwise disjoint sets in $\mathscr{B}(\Sigma)$, the equality
			\[
			E\left(\bigcup_{n\in\mathbb{N}} \Delta_n\right) v = \sum_{n=1}^{+\infty} E(\Delta_n)v
			\]
			holds for all $v \in V$.
		\end{enumerate}
	\end{mydef}

	\begin{mydef}\label{def:spectral op}
{	Let $\Sigma\subseteq \spc$ be a subset.	A spectral measure $E$ on $\mathscr{B}(\Sigma)$ is called a \textbf{resolution of the identity (or a spectral resolution)} for the operator $T$ if
		\begin{eqnarray}
			E(\Delta)T=TE(\Delta),  \sigma (T_{\Delta})\subseteq \operatorname{cl}(\Delta),\qquad \Delta \in\mathscr{B}(\Sigma).
		\end{eqnarray}
		Here $T_{\Delta}:=T|_{\operatorname{Ran}(E(\Delta))}$ and $\operatorname{cl}(\Delta)$ is the closure of $\Delta$.
		A bounded operator $T$ is called a \textbf{spectral operator}, if it has a spectral resolution on the Borel sets of the plane $\mathscr{B}(\spc)$.
}	\end{mydef}
	\begin{rem}
Note that we require a spectral measure $E$ always to be
countably additive. In this sense, we conclude from
\cite[Corollary~8, p.~1935]{Dunford1971} that every spectral
operator possesses a unique resolution of the identity
defined on the $\sigma$-field of Borel sets
$\mathscr B(\spc)$.
	\end{rem}

We recall the following definition from
\cite[Definition~6, pp.~1931--1932]{Dunford1971}.	

	\begin{mydef}
		Let $T$ be a spectral operator with  spectral resolution $E$. For any $v\in V$,  the domain of the maximal analytic extension  of the function $z\mapsto (z-T)^{-1}(v)$ (must exist) is called the  \textbf{resolvent set of $v$} and is denoted by $\rho(v)$. The spectrum of $v$ is $\sigma(v):=\spc\setminus \rho(v)$.
	\end{mydef}

The next range characterization is a classical result
for spectral operators; compare
\cite[Theorem~4, pp.~1934--1935]{Dunford1971}.
	\begin{theorem}\label{thm:ref thm4}
		Let $T$ be a spectral operator with  spectral resolution $E$.  Let $\Delta$ be a closed subset of $\spc$. Then
		\begin{eqnarray}
			\operatorname{Ran}(E(\Delta))=\{v\in V\mid \sigma (v)\subseteq \Delta\}.
		\end{eqnarray}
	\end{theorem}

	Now we are able to prove a useful lemma.
	\begin{lemma}\label{lem:JranEd=ranEbard}
		Let $V$ be a complex Banach space with an $\epsilon$-conjugation $J$. 	Let $T$ be a spectral operator with  spectral resolution $E$. If $T\in \mathcal{B}_J(V)$, then {for any closed set $\Delta$},
		\begin{eqnarray}
			J\operatorname{Ran}(E(\Delta))=\operatorname{Ran}(E(\overline{\Delta})).
		\end{eqnarray}
		Here $\overline{\Delta}$ denotes the conjugation of $\Delta$:
		$$\overline{\Delta}:=\{\overline{z}:z\in \Delta\}.$$
	\end{lemma}
	\begin{proof}
		For any $v\in V$, let $f(z)$ be the unique maximal analytic extension of $(z-T)^{-1}(v)$ defined on $\rho(v)$. Define $$g(z):=Jf(\overline{z}).$$ We show that $g(z)$ is holomorphic on $\overline{\rho(v)}$.
		For any $z\in \overline{\rho(v)}$, i.e., $\overline{z}\in \rho(v)$, we have
		\begin{align*}
			\lim\limits_{h\to 0}h^{-1}(g(z+h)-g(z))&=	\lim\limits_{h\to 0}h^{-1}(Jf(\overline{z+h})-Jf(\overline{z}))\\
			&=	J\lim\limits_{h\to 0}\overline{h^{-1}}(f(\overline{z+h})-f(\overline{z}))\\
			&=Jf'(\overline{z}).
		\end{align*}
		Since $T\in \mathcal{B}_J(V)$, due to identity \eqref{eq:RsTJ=JRsbarT}, it follows  that for  $z\in \overline{\rho(v)}$,
		$$(z-T)g(z)=(z-T)J(\overline{z}-T)^{-1}v=Jv.$$
		Thus $g(z)$ is an analytic extension of $(z-T)^{-1}(Jv)$ that is defined on $\overline{\rho(v)}$. By definition, this implies that
		$\overline{\rho(v)}\subseteq\rho(Jv)$. Hence we have
		$\sigma(Jv)\subseteq \overline{\sigma(v)}$.
		
		Replacing $v$ with $Jv$, we obtain 	$\sigma(JJv)\subseteq \overline{\sigma(Jv)}$.
		Suppose $J^2=\epsilon \mathcal{I}=\pm \mathcal{I}$. Then we get from  $\sigma(JJv)=\sigma(\epsilon v)=\sigma(v)$ that $\sigma(v)\subseteq \overline{\sigma(Jv)}$.
		In sum, we obtain $\sigma(v)=\overline{\sigma(Jv)}$.
		
		In view of Theorem \ref{thm:ref thm4}, we then have for any closed set $\Delta$,
		\begin{align*}
			\operatorname{Ran}(E(\overline{\Delta}))&=\{v\in V: \sigma(v)\subseteq\overline{\Delta}\}\\
			&=\{Jv\in V: \sigma(Jv)\subseteq\overline{\Delta}\}\\
			&=\{Jv\in V: \overline{\sigma(v)}\subseteq\overline{\Delta}\}\\
			&=\{Jv\in V: {\sigma(v)}\subseteq{\Delta}\}\\
			&=J\operatorname{Ran}(E(\Delta)).
		\end{align*}
	\end{proof}

	\begin{lemma}\label{lem:EdJ=JEdbar}
		Let $V$ be a complex Banach space with an $\epsilon$-conjugation $J$. 	Let $T$ be a spectral operator with  spectral resolution $E$. If $T\in \mathcal{B}_J(V)$, then for any  set $\Delta\in \mathscr{B}{(\spc)}$, we have
		\begin{eqnarray}\label{eq:EDJ=JEDc}
			E(\Delta)J=JE(\overline{\Delta}).
		\end{eqnarray}
	\end{lemma}
	
	\begin{proof}
		We first prove the assertion when $\Delta$ is closed. Since $\spc\setminus\Delta$ is open, there exists an increasing sequence of closed subsets $\Delta_n$ of $\spc$ such that
		\[
		\spc\setminus\Delta=\bigcup_{n=1}^{\infty}\Delta_n.
		\]
		By the strong countable additivity of the spectral resolution, $E(\Delta_n)\xrightarrow{s}E(\spc\setminus\Delta)$, and hence
		\[
		\operatorname{Ran}E(\spc\setminus\Delta)
		=\overline{\bigcup_{n=1}^{\infty}\operatorname{Ran}E(\Delta_n)}.
		\]
		Using Lemma~\ref{lem:JranEd=ranEbard}, we obtain
		\begin{align*}
			J\ker E(\Delta)
			&=J\operatorname{Ran}E(\spc\setminus\Delta)\\&
			=J\overline{\bigcup_{n=1}^{\infty}\operatorname{Ran}E(\Delta_n)}\\
			&=\overline{\bigcup_{n=1}^{\infty}J\operatorname{Ran}E(\Delta_n)}\\&
			=\overline{\bigcup_{n=1}^{\infty}\operatorname{Ran}E(\overline{\Delta_n})}\\
			&=\operatorname{Ran}E(\spc\setminus\overline{\Delta})\\&
			=\ker E(\overline{\Delta}).
		\end{align*}
		On the other hand, Lemma~\ref{lem:JranEd=ranEbard} also gives
		$J\operatorname{Ran}E(\Delta)=\operatorname{Ran}E(\overline{\Delta})$.
		For any $v=v_1+v_2$, where $v_1\in\operatorname{Ran}E(\Delta)$ and $v_2\in\ker E(\Delta)$, we therefore have
		\[
		E(\overline{\Delta})Jv
		=E(\overline{\Delta})(Jv_1+Jv_2)
		=Jv_1
		=JE(\Delta)v.
		\]
		Thus $JE(\Delta)=E(\overline{\Delta})J$ for every closed $\Delta$.
		
		We now extend the identity to arbitrary Borel sets by Dynkin's $\pi$--$\lambda$ lemma  \cite[Theorem 3.2]{Billingsley1995Wiley}. Define
		\[
		\mathscr P:=\{\Delta\subseteq\spc:\Delta\text{ is closed}\},\qquad
		\mathscr L:=\{\Delta\in\mathscr B(\spc):JE(\Delta)=E(\overline{\Delta})J\}.
		\]
		The family $\mathscr P$ is a $\pi$-system and, by the preceding argument, $\mathscr P\subseteq\mathscr L$. We claim that $\mathscr L$ is a $\lambda$-system. Clearly, $\spc\in\mathscr L$. If $\Delta\in\mathscr L$, then
		\[
		JE(\spc\setminus\Delta)
		=J(\mathcal I-E(\Delta))
		=(\mathcal I-E(\overline{\Delta}))J
		=E(\overline{\spc\setminus\Delta})J,
		\]
		so $\spc\setminus\Delta\in\mathscr L$.
		
		If $\Delta_1,\Delta_2,\ldots$ are pairwise disjoint members of $\mathscr L$, then, using strong countable additivity,
		\[
		JE\left(\bigcup_{n=1}^{\infty}\Delta_n\right)
		=J\sum_{n=1}^{\infty}E(\Delta_n)
		=\sum_{n=1}^{\infty}E(\overline{\Delta_n})J
		=E\left(\overline{\bigcup_{n=1}^{\infty}\Delta_n}\right)J.
		\]
		Hence $\bigcup_n\Delta_n\in\mathscr L$, and therefore $\mathscr L$ is a $\lambda$-system. Since the closed subsets of $\spc$ generate $\mathscr B(\spc)$, Dynkin's $\pi$--$\lambda$ lemma yields $\mathscr B(\spc)\subseteq\mathscr L$. Therefore
		\[
		JE(\Delta)=E(\overline{\Delta})J
		\]
		for every $\Delta\in\mathscr B(\spc)$. Replacing $\Delta$ by $\overline{\Delta}$ gives $E(\Delta)J=JE(\overline{\Delta})$, as claimed.
	\end{proof}
	
	\begin{mydef}
	Let $U$ be a real-axis-symmetric open subset of $\spc$.	A	 function $f:U\to \spc$ is called intrinsic if $f(\overline{s})=\overline{f(s)}$ for all $s\in U$.
	\end{mydef}
	\begin{theorem}\label{thm:intrinsic measure}
		Let $V$ be a complex Banach space with an $\epsilon$-conjugation $J$. 	Let $T$ be a spectral operator with  spectral resolution $E$. If $T\in \mathcal{B}_J(V)$, then for any bounded intrinsic $E$-measurable function $f:\sigma(T)\to \spc$, we have $$\int_{\sigma(T)}f(s)dE(s)\in \mathcal{B}_J(V).$$
	\end{theorem}

	\begin{proof}
		Set
		\[
		\Phi(f):=\int_{\sigma(T)}f(s)\,dE(s).
		\]
		First let $f=\sum_{k=1}^n a_k\chi_{\Delta_k}$ be an intrinsic simple
		function, where the partition $\{\Delta_k\}$ is invariant under complex
		conjugation. By intrinsicity, the coefficient corresponding to
		$\overline{\Delta_k}$ is $\overline{a_k}$. Hence, by
		Lemma~\ref{lem:EdJ=JEdbar} and the anti-linearity of $J$,
		\[
		J\Phi(f)
		=\sum_{k=1}^n\overline{a_k}\,JE(\Delta_k)
		=\sum_{k=1}^n\overline{a_k}\,E(\overline{\Delta_k})J
		=\Phi(f)J.
		\]
		
		{For a general bounded intrinsic $E$-measurable $f$, choose intrinsic
		simple functions $f_n$ converging uniformly to $f$. Since
		$\Phi(f_n)\to\Phi(f)$ in operator norm and each $\Phi(f_n)$ commutes
		with $J$, we obtain $J\Phi(f)=\Phi(f)J$. Thus
		$\Phi(f)\in\mathcal B_J(V)$.}
	\end{proof}

	\subsection{{Decomposition structures induced by spectral resolutions}}
	
	Throughout Subsections~5.2--5.4, let $V$ be a complex Banach
	space with an $\epsilon$-conjugation $J$, and let $T\in\mathcal B_J(V)$
	be a spectral operator with spectral resolution $E$.

	\begin{mydef}\label{def:op oplus}
	{Let $X_1,X_2,Y_1,Y_2$ be real (respectively, complex) linear spaces and let
$S_m:X_m\to Y_m$ be linear operators, $m=1,2$. Define
\[
S_1\oplus S_2:X_1\oplus X_2\longrightarrow Y_1\oplus Y_2,
\qquad (x_1,x_2)\longmapsto (S_1x_1,S_2x_2).
\]}
	\end{mydef}
	\begin{notation}
	We denote by $\spc^{\pm}$ the \textbf{open} sets corresponding to the upper and lower half-planes of the complex plane $\mathbb{C}$.

\end{notation}
\begin{notation}\label{nota:V0V1}
	Let $V$ be a complex Banach space with an $\epsilon$-conjugation $J$ and $T\in\mathcal B_J(V)$ be a spectral operator with  spectral resolution $E$.

	Denote $$V_{0,E}:=\operatorname{Ran}E(\R)$$ and $$V_{1,E}:=\ker E(\R)=\operatorname{Ran }E(\spc\setminus \R).$$
	Unless otherwise specified, we write $V_0 = V_{0,E}$ and $V_1 = V_{1,E}$ for simplicity. Then we have
	\begin{eqnarray}
		V=V_0\oplus V_1.
	\end{eqnarray}
	
	Thanks to Lemma \ref{lem:EdJ=JEdbar}, we also have that both $V_0$ and $V_1$ are invariant subspaces of $J$. Similarly denote by $J_0, J_1$ the restrictions of $J$ to $V_0$ and $V_1$ respectively.
	
	Define \begin{eqnarray}\label{eq:E01}
		E_0:\mathscr{B}(\R)\to \mathcal{B}(V_0),\qquad \Delta\mapsto E(\Delta)|_{V_0};\\
			E_1:\mathscr{B}(\spc\setminus\R)\to \mathcal{B}(V_1),\qquad \Delta\mapsto E(\Delta)|_{V_1}.
	\end{eqnarray}
	Then for any $\Delta\in \mathscr{B}(\spc)$, similarly we have
	\begin{eqnarray}\label{eq:Ed=oplus}
		E(\Delta)=E(\Delta\cap \R)+ E(\Delta\cap (\spc\setminus \R))=E_0(\Delta\cap \R)\oplus E_1(\Delta\cap (\spc\setminus \R)).
	\end{eqnarray}
	Define $\Pi_E:=E_1( \spc^+)$, i.e.,
	\begin{eqnarray}\label{eqdef:Pi spec op}
		\Pi_E:V_1\to V_1, \qquad v\mapsto E(\spc^{+})v.
	\end{eqnarray}

	Note that   $T$ is a spectral operator with
 spectral resolution $E$. It follows from Definition \ref{def:spectral op} that both $V_0$ and $V_1$ are invariant subspaces of $T$.
	Denote by $T_0, T_1$ the restrictions of $T$ to $V_0$ and $V_1$ respectively, i.e.,
	\begin{eqnarray}
		T_m:V_m\to V_m, \quad v\mapsto Tv, \qquad m=0,1.
	\end{eqnarray}
	In view of Definition \ref{def:op oplus}, we have
	\begin{eqnarray}
		T=T_0\oplus T_1.
	\end{eqnarray}
\end{notation}

It is easy to check the following lemma.
	\begin{lemma}\label{lem:JmVm}
		Let the notations be  as in Notation \ref{nota:V0V1}. Then {for $m=0,1$} we have
		\begin{enumerate}
			\item $V_m$ is a  Banach space;
			\item $J_m$ is an $\epsilon$-conjugation on $V_m$;
			\item  $T_m$ is a spectral operator on $V_m$ with a spectral resolution $E_m$.
\end{enumerate}
		
	\end{lemma}

		Recall the symbols $V_1,J_1$ in Notation \ref{nota:V0V1}.
		\begin{theorem}\label{thm:spectral J1Pi thm}
		Let $V$ be a complex Banach space with an $\epsilon$-conjugation $J$ and $T$ be a spectral operator with  spectral resolution $E$. If $T\in \mathcal{B}_J(V)$, then  $(J_1,\Pi_E)$ is a
		decomposition structure  on $V_1$, where $\Pi_E$ is defined by \eqref{eqdef:Pi spec op}.

	\end{theorem}
	\begin{proof}
	In view of Lemma \ref{lem:EdJ=JEdbar}	we have
	\begin{eqnarray*}
		V_1&=&\operatorname{Ran }E(\spc^{+})\oplus \operatorname{Ran }E(\spc^{-})\\
	&=&\operatorname{Ran }E(\spc^{+})\oplus J \operatorname{Ran }E(\spc^{+})\\
		&=&\operatorname{Ran }E(\spc^{+})\oplus J_1 \operatorname{Ran }E(\spc^{+})\\
		&=&\Pi_E(V_1)\oplus J_1 \Pi_E(V_1).
	\end{eqnarray*}
{Since $\Pi_E=E_1(\mathbb C^+)$ is a bounded projection,
\[
\ker\Pi_E=\operatorname{Ran}E_1(\mathbb C^-)
          =J_1\operatorname{Ran}E_1(\mathbb C^+)
          =J_1\Pi_E(V_1).
\]
This verifies every condition in Definition
\ref{def:Sspecstr}; hence $(J_1,\Pi_E)$ is a decomposition structure on
$V_1$.}
	\end{proof}
	
	\subsection{{Spectral extension and lifting maps}}
	We reformulate the properties of $	\operatorname{ext}_E$ and $	\operatorname{lif}_E$ as in subsection \ref{sec:S strc}.
		
			\begin{lemma}\label{lem:oplus time}
{Let $X_m,Y_m,Z_m$ be real (respectively, complex) linear spaces, let
$T_m:X_m\to Y_m$ and $S_m:Y_m\to Z_m$ be linear operators for $m=1,2$. Then}
			\begin{eqnarray}
				(S_1\oplus S_2)	(T_1\oplus T_2)=S_1T_1\oplus S_2T_2.
			\end{eqnarray}
		\end{lemma}
		\begin{proof}
			This can be checked by definition.
		\end{proof}
		
		\begin{notation}\label{nota:S0S1}
	Recall $V_0,V_1$ in Notation \ref{nota:V0V1}.	We denote
		\begin{eqnarray}
			\mathcal{B}_{E}(V):=\{S\in \mathcal{B}(V): V_0,V_1 \text{ are both invariant subspaces of } S\}.
		\end{eqnarray}	
	Similarly, let $S_0$ and $S_1$ denote the restricted operators to $V_0$ and $V_1$, respectively.	Thus for any $S\in \mathcal{B}_{E}(V)$, we have
	$$S=S_0\oplus S_1.$$
	 For example, for any $\Delta\in \mathscr{B}(\spc)$, it is clear that $E(\Delta )\in \mathcal{B}_{E}(V)$ since $$E(\Delta )V_0=E(\Delta )E(\R)V=E(\Delta \cap \R)V\subseteq V_0,\quad E(\Delta )V_1=E(\Delta \cap(\spc\setminus \R))V\subseteq V_1 .$$
	 Recall the symbol $E_0,E_1$ introduced in Notation  \ref{nota:V0V1} and \eqref{eq:Ed=oplus}. We have
	 \begin{eqnarray}\label{eq:Ed=oplu}
	 (E(\Delta ))_0=E_0(\Delta\cap \R ),\qquad (E(\Delta ))_1= E_1(\Delta \cap (\spc\setminus \R)) .
	 \end{eqnarray}
		\end{notation}
\begin{lemma}\label{lem:BEVcap BJV}
		Let $V$ be a complex Banach space with an $\epsilon$-conjugation $J$ and $T\in\mathcal B_J(V)$ be a spectral operator with  spectral resolution $E$. For any  $S\in \mathcal{B}_{E}(V)$, we have
		$$S\in \mathcal{B}_{J}(V)\iff S_0\in \mathcal{B}_{J_0}(V_0), S_1\in \mathcal{B}_{J_1}(V_1).$$
		Here we use Notation \ref{nota:S0S1}.
\end{lemma}		
	\begin{proof}
		Since $V_0$ and $V_1$ are invariant under $J$, we have
		$J=J_0\oplus J_1$ as a bounded real-linear operator.
In view of Lemma \ref{lem:oplus time}, we have
\begin{eqnarray*}
	S\in \mathcal{B}_{J}(V)&\iff&SJ=JS\\
	&\iff&S_0J_0\oplus S_1J_1=J_0S_0\oplus J_1S_1\\
	&\iff&S_0J_0=J_0S_0,  S_1J_1 =J_1S_1\\
&\iff&	S_0\in \mathcal{B}_{J_0}(V_0), S_1\in \mathcal{B}_{J_1}(V_1).
\end{eqnarray*}		
This completes the proof.
	\end{proof}	
		
	\begin{mydef}
			Let $V$ be a complex Banach space with an $\epsilon$-conjugation $J$ and $T$ be a spectral operator with  spectral resolution $E$. Let $\mathcal{I}_{V_0}$ denote the identity operator on ${V_0}$.
			Define
			\begin{eqnarray}
				\widetilde{\Pi_E}:=\mathcal{I}_{V_0}\oplus \Pi_E,
			\end{eqnarray}
			where $\Pi_E$ is defined by \eqref{eqdef:Pi spec op}.
	\end{mydef}
Recall  Notation \ref{nota:S0S1}.
\begin{lemma}[Uniqueness]\label{lem:uniquen extE}
		Let $V$ be a complex Banach space with an $\epsilon$-conjugation $J$ and $T\in\mathcal B_J(V)$ be a spectral operator with  spectral resolution $E$. Suppose $S,N\in \mathcal{B}_{E}(V)\cap \mathcal{B}_{J}(V)$. Then we have
		$$S=N\iff S	\widetilde{\Pi_E}=N	\widetilde{\Pi_E}\iff	\widetilde{\Pi_E}S=	\widetilde{\Pi_E}N .$$
\end{lemma}
\begin{proof}
	Note that $S=S_0\oplus S_1$  and $N=N_0\oplus N_1$.
	Due to Lemma \ref{lem:oplus time}, we have
	\begin{eqnarray}
S	\widetilde{\Pi_E}=N	\widetilde{\Pi_E}&\iff&		S_0\oplus S_1 \Pi_E=N_0\oplus N_1 \Pi_E\notag\\
&\iff&		S_0=N_0, S_1 \Pi_E= N_1 \Pi_E.\label{eqpf:uniq lem SPiE}
	\end{eqnarray}
	By Theorem \ref{thm:spectral J1Pi thm}, $(J_1,\Pi_E)$ is a
	decomposition structure  on $V_1$.
		Since  $S,N\in \mathcal{B}_{E}(V)\cap \mathcal{B}_{J}(V)$, it follows from Lemma \ref{lem:BEVcap BJV} that $S_1,N_1\in \mathcal{B}_{J_1}(V_1)$.
		 Thus applying  Uniqueness Lemma \ref{lem:uniqueness} on $V_1$,
	we get from \eqref{eqpf:uniq lem SPiE} that
	\begin{eqnarray*}
		S	\widetilde{\Pi_E}=N	\widetilde{\Pi_E}
		&\iff&		S_0=N_0, S_1 = N_1 \\
			&\iff& S=N.
	\end{eqnarray*}
Similar arguments also apply to the other equivalence.
\end{proof}

	\begin{mydef}\label{def:extT}
	Let $V$ be a complex Banach space with an $\epsilon$-conjugation $J$ and $T\in\mathcal B_J(V)$ be a spectral operator  with  spectral resolution $E$. For any operator $S\in \mathcal{B}_E(V)$ define
	\begin{eqnarray}
		\operatorname{ext}_E(S)&:=&S_0\oplus \operatorname{ext}_{\Pi_E}(S_1);\\
		\operatorname{lif}_E(S)&:=&S_0\oplus \operatorname{lif}_{\Pi_E}(S_1).
	\end{eqnarray}
	Here $\operatorname{ext}_{\Pi_E}$ and $\operatorname{lif}_{\Pi_E}$ are defined via the decomposition structure $(J_1,\Pi_E)$ on $V_1$.
\end{mydef}
	
		\begin{notation}\label{nota:sE}
		Let $V$ be a complex Banach space with an $\epsilon$-conjugation $J$ and $T\in\mathcal B_J(V)$ be a spectral operator with  spectral resolution $E$. 	Recall Notation \ref{nota:V0V1}. By Theorem \ref{thm:spectral J1Pi thm},  $(J_1,\Pi_E)$ is a
		decomposition structure  on $V_1$, where $\Pi_E$ is defined by \eqref{eqdef:Pi spec op}.
		
		Recall Definition \ref{def:extT}.	Denote by 	$\mathcal{I}, \mathcal{I}_{V_0}, \mathcal{I}_{V_1}$  the identity operator on $V,V_0,V_1$, respectively. For any $s\in \spc$, it follows from
		$s\mathcal{I}=s\mathcal{I}_{V_0}\oplus s\mathcal{I}_{V_1}$ that
		\begin{eqnarray}
			\operatorname{ext}_E(s\mathcal{I})=s\mathcal{I}_{V_0}\oplus s_{\Pi_E}=	\operatorname{lif}_E(s\mathcal{I}).
		\end{eqnarray}
		Here we use Lemma \ref{lem:spi} in the last equality.
		Denote \begin{eqnarray}
			s_E:=	\operatorname{ext}_E(s\mathcal{I})=	\operatorname{lif}_E(s\mathcal{I})
		\end{eqnarray}
		Note that for any $s\in \R$, $s_{\Pi_E}=s\mathcal{I}_{V_1}$.
		Hence
		\begin{eqnarray}\label{eq:sE=sR}
			s_E=s\mathcal{I}_{V_0}\oplus s\mathcal{I}_{V_1}=s\mathcal{I}, \qquad s\in \R.
		\end{eqnarray}
	\end{notation}
		Recall Definition \ref{def:extT}. We collect the properties of $	\operatorname{ext}_E$ and $	\operatorname{lif}_E$ in the following Lemma.
	\begin{lemma}\label{lem:extE prop}
		Let $V$ be a complex Banach space with an $\epsilon$-conjugation $J$ and $T\in\mathcal B_J(V)$ be a spectral operator with  spectral resolution $E$. Suppose $S\in \mathcal{B}_{E}(V)$. The following hold:
		\begin{enumerate}
			\item If $S_0\in \mathcal{B}_{J_0}(V_0)$, then $\operatorname{ext}_E(S),\operatorname{lif}_E(S) \in \mathcal{B}_{J}(V)$.
			\item $\operatorname{ext}_E(S)	\widetilde{\Pi_E}=S	\widetilde{\Pi_E}, \widetilde{\Pi_E}\operatorname{lif}_E(S)	=	\widetilde{\Pi_E}S$.
			\item If $S\in  \mathcal{B}_{J}(V)$, then $\operatorname{ext}_E(S)=\operatorname{lif}_E(S)=S$.
			\item For any $\lambda\in \spc$,
			\begin{eqnarray}
				\operatorname{ext}_E(\lambda S)&=&\operatorname{ext}_E(S)\lambda_E;\\
				\operatorname{lif}_E(\lambda S)&=&\lambda_E\operatorname{lif}_E(S).
			\end{eqnarray}
			\item
			For any $N\in \mathcal{B}_{E}(V)\cap \mathcal{B}_{J}(V)$, we have
			\begin{eqnarray}
				\operatorname{ext}_{E}(NS)=	N\operatorname{ext}_{E}(S);\label{eq:product of extE}\\
				\operatorname{lif}_{E}(SN)=	\operatorname{lif}_{E}(S)N.\label{eq:product of lifE}
			\end{eqnarray}
		\end{enumerate}	
	\end{lemma}
	\begin{proof}
	By Theorem \ref{thm:spectral J1Pi thm}, $(J_1,\Pi_E)$ is a
	decomposition structure  on $V_1$. We only prove  this lemma for $\operatorname{ext}_E$,  the proof for $\operatorname{lif}_E$ is analogous and is omitted.
	
	We prove (1). By Definition, $\operatorname{ext}_E (S)=S_0\oplus \operatorname{ext}_{\Pi_E} (S_1)$. We conclude from Lemma \ref{lem:ext welldef} that $\operatorname{ext}_{\Pi_E} (S_1)\in \mathcal{B}_{J_1}(V_1)$. Combining with the hypothesis that $S_0\in \mathcal{B}_{J_0}(V_0)$,
	  Lemma \ref{lem:BEVcap BJV} ensures that $\operatorname{ext}_E (S)\in \mathcal{B}_{J}(V)$.
	
	  We prove (2). 	Due to Lemma \ref{lem:oplus time}, we have
	  \begin{eqnarray*}
	  	\operatorname{ext}_E(S)	\widetilde{\Pi_E}&=&(S_0\oplus \operatorname{ext}_{\Pi_E}(S_1))(\mathcal{I}_{V_0}\oplus \Pi_E)\\
	  	&=&S_0\oplus \operatorname{ext}_{\Pi_E}(S_1)\Pi_E\\
	  	&=&S_0\oplus S_1\Pi_E\\
	  	&=&(S_0\oplus S_1)(\mathcal{I}_{V_0}\oplus \Pi_E)\\
	  	&=&	S	\widetilde{\Pi_E}	,
	  \end{eqnarray*}
	  where we use Lemma \ref{lem:ext welldef} in the third line.
	
	  We prove (3). Let $S\in \mathcal{B}_{J}(V)\cap \mathcal{B}_{E}(V)$. Lemma \ref{lem:BEVcap BJV}  implies that $S_1\in \mathcal{B}_{J_1}(V_1)$.
	  Hence Lemma \ref{lem:ext bd  proj} implies
	  $$\operatorname{ext}_E(S)=S_0\oplus \operatorname{ext}_{\Pi_E}(S_1)=S_0\oplus S_1=S.$$
	
	  We prove (4). Note that $\lambda S=\lambda S_0\oplus \lambda S_1$.
	  Thus by Lemma \ref{lem:spi product}, we have
	  \begin{eqnarray*}
	\operatorname{ext}_E(\lambda S)&=&  \lambda S_0\oplus 		\operatorname{ext}_{\Pi_E}(\lambda S_1)\\
	&=&  \lambda S_0\oplus 		\operatorname{ext}_{\Pi_E}( S_1)\lambda_{\Pi_E}\\
		&=&  S_0 (\lambda \mathcal{I}_{V_0})\oplus 		\operatorname{ext}_{\Pi_E}( S_1)\lambda_{\Pi_E}\\
	&=&\operatorname{ext}_E(S)\lambda_E.
	  \end{eqnarray*}
	
	  We prove (5). Since $N\in \mathcal{B}_{E}(V)\cap \mathcal{B}_{J}(V)$, it follows that $N=N_0\oplus N_1$ and $N_1\in \mathcal{B}_{J_1}(V_1)$.  In view of Lemma \ref{lem:product of extlif}, we have
	    \begin{eqnarray*}
	  	\operatorname{ext}_E(N S)&=&  N_0 S_0\oplus 		\operatorname{ext}_{\Pi_E}(N_1 S_1)\\
	  	&=&  N_0 S_0\oplus 	N_1	\operatorname{ext}_{\Pi_E}( S_1)\\
	  	&=&N\operatorname{ext}_E(S).
	  \end{eqnarray*}
	  This completes the proof.
	\end{proof}
	
		\begin{notation}
		We denote by  $\spc^{\geqslant }:=\spc^{+}\cup \R$. For any $\Delta\in \mathscr{B}(\spc^{\geqslant })$, denote $[\Delta]:=\Delta\cup \overline{\Delta}$.

	\end{notation}
			Recall Notation \ref{nota:V0V1}. 	Recall that we denote by $\mathscr{B}(\Sigma)$ the $\sigma$-algebra of  Borel sets on $\Sigma\subseteq\spc$.
\begin{theorem}\label{thm:spectral op thm}
{Let $V$ be a complex Banach space with an $\epsilon$-conjugation $J$, and let
	$T\in\mathcal B_J(V)$ be a spectral operator with spectral resolution
	$E$. For $\Delta\in\mathscr B(\spc)$, set
	\[
	\Delta^\sharp:=[\Delta\cap\spc^{\geqslant}].
	\]
	Then}
	\begin{equation}\label{eq:extE EDelta}
		\operatorname{ext}_E(E(\Delta))
		=
		\operatorname{lif}_E(E(\Delta))
		=
		E(\Delta^\sharp),
		\qquad \Delta\in\mathscr B(\spc).
	\end{equation}
	In particular, \eqref{eq:extE EDelta} induces the following two
	$\mathcal B_J(V)$-valued spectral measures:
	\begin{equation}\label{eq:EJ}
		\begin{aligned}
			\widetilde E(\Delta)
			&:=\operatorname{ext}_E(E(\Delta))
			=E([\Delta]),
			&&\Delta\in\mathscr B(\spc^{\geqslant}),\\
			E_S(\Delta)
			&:=\operatorname{ext}_E(E(\Delta))=E(\Delta)
			=\widetilde E(\Delta\cap\spc^{\geqslant}),
			&&\Delta\in\mathscr B_S(\spc),
		\end{aligned}
	\end{equation}
	where
	\[
	\mathscr B_S(\spc)
	:=
	\{\Delta\in\mathscr B(\spc):\overline{\Delta}=\Delta\}.
	\]
\end{theorem}	

\begin{proof}
	Let $\Delta\in\mathscr B(\spc)$ and set
	$\Delta^\sharp=[\Delta\cap\spc^{\geqslant}]$. Since
	$\Delta^\sharp=\overline{\Delta^\sharp}$,
	Lemma~\ref{lem:EdJ=JEdbar} gives
	\[
	E(\Delta^\sharp)J
	=
	JE(\Delta^\sharp),
	\]
	and hence $E(\Delta^\sharp)\in\mathcal B_J(V)$. Clearly,
	$E(\Delta^\sharp)\in\mathcal B_E(V)$.
	
	By \eqref{eq:Ed=oplus} and the definition of
	$\widetilde{\Pi_E}=\mathcal I_{V_0}\oplus\Pi_E$, with
	$\Pi_E=E_1(\spc^+)$, we have
	\[
	E(\Delta)\widetilde{\Pi_E}
	=
	E_0(\Delta\cap\mathbb R)
	\oplus E_1(\Delta\cap\spc^+).
	\]
	Since
	\[
	\Delta^\sharp\cap\mathbb R=\Delta\cap\mathbb R,
	\qquad
	\Delta^\sharp\cap\spc^+=\Delta\cap\spc^+,
	\]
	it follows that
	\[
	E(\Delta^\sharp)\widetilde{\Pi_E}
	=
	E(\Delta)\widetilde{\Pi_E},\qquad
	\widetilde{\Pi_E}E(\Delta^\sharp)
	=
	\widetilde{\Pi_E}E(\Delta).
	\]
	
	On the other hand, by \eqref{eq:Ed=oplus},
	\[
	(E(\Delta))_0=E_0(\Delta\cap\mathbb R).
	\]
	Since $\Delta\cap\mathbb R$ is invariant under conjugation,
	Lemma~\ref{lem:EdJ=JEdbar} implies
	$(E(\Delta))_0\in\mathcal B_{J_0}(V_0)$. Hence
	part~(1) of Lemma~\ref{lem:extE prop} gives
	\[
	\operatorname{ext}_E(E(\Delta)),
	\operatorname{lif}_E(E(\Delta))
	\in\mathcal B_J(V).
	\]
	They also belong to $\mathcal B_E(V)$ by Definition~\ref{def:extT}.
	Using part~(2) of Lemma~\ref{lem:extE prop} and then
	Lemma~\ref{lem:uniquen extE}, we obtain
	\[
	\operatorname{ext}_E(E(\Delta))
	=
	E(\Delta^\sharp)
	=
	\operatorname{lif}_E(E(\Delta)),
	\]
	which proves \eqref{eq:extE EDelta}.

	We next verify the spectral-measure assertions. For
	$\Delta\in\mathscr B(\spc^{\geqslant})$,
	\[
	\widetilde E(\Delta)=E([\Delta]).
	\]
	If $\Delta_1,\Delta_2\in\mathscr B(\spc^{\geqslant})$, then
	\[
	[\Delta_1\cap\Delta_2]
	=
	[\Delta_1]\cap[\Delta_2].
	\]
	Furthermore, if $(\Delta_n)$ is pairwise disjoint in
	$\mathscr B(\spc^{\geqslant})$, then $([\Delta_n])$ is pairwise
	disjoint and
	\[
	\left[\bigcup_{n=1}^{\infty}\Delta_n\right]
	=
	\bigcup_{n=1}^{\infty}[\Delta_n].
	\]
	Therefore the projection property and strong countable additivity of
	$\widetilde E$ follow from those of $E$. Also,
	$\widetilde E(\varnothing)=0$ and
	$\widetilde E(\spc^{\geqslant})=E(\spc)=\mathcal I$.
	By Lemma~\ref{lem:EdJ=JEdbar}, $E([\Delta])\in\mathcal B_J(V)$.
	Thus $\widetilde E$ is a $\mathcal B_J(V)$-valued spectral measure
	on $\mathscr B(\spc^{\geqslant})$.
	
	Finally, let $\Delta\in\mathscr B_S(\spc)$. Since
	$\Delta=\overline{\Delta}$,
	\[
	[\Delta\cap\spc^{\geqslant}]=\Delta.
	\]
	Hence, by the first identity in \eqref{eq:EJ},
	\[
	\widetilde E(\Delta\cap\spc^{\geqslant})
	=
	E([\Delta\cap\spc^{\geqslant}])
	=
	E(\Delta)
	=
	E_S(\Delta).
	\]
	Thus $E_S$ is precisely the restriction of $E$ to
	$\mathscr B_S(\spc)$. Since $\mathscr B_S(\spc)$ is closed under
	complements in $\spc$ and countable unions, all the spectral-measure
	properties of $E_S$ follow directly from those of $E$; moreover,
	Lemma~\ref{lem:EdJ=JEdbar} yields
	$E_S(\Delta)\in\mathcal B_J(V)$ for every
	$\Delta\in\mathscr B_S(\spc)$. This completes the proof.
\end{proof}

{\begin{rem}
	Theorem~\ref{thm:spectral op thm} explains the occurrence of the
	spectral measure on $\mathscr B(\spc^{\geqslant})$ in quaternionic
	spectral theory.  Indeed, the complex spectral resolution $E$ is
	transferred to
	\[
	\widetilde E(\Delta)=E([\Delta]),
	\qquad
	\Delta\in\mathscr B(\spc^{\geqslant}),
	\]
	so that the spectral information in the lower half-plane is recovered
	automatically by complex conjugation.
	
	Equivalently, on the axially symmetric Borel sets one has
	\[
	E_S(\Delta)
	=
	\widetilde E(\Delta\cap\spc^{\geqslant})
	=
	E(\Delta),
	\qquad
	\Delta\in\mathscr B_S(\spc).
	\]
	Thus $\widetilde E$ and $E_S$ are two equivalent realizations of the
	same spectral resolution: the former is parametrized by Borel subsets
	of $\spc^{\geqslant}$, while the latter is the restriction of the
	original complex spectral resolution $E$ to axially symmetric Borel
	sets.  This is consistent with the formulation in
	\cite[Remark~4.9]{Gantner2020MAMSintr}.
\end{rem}
}

\subsection{Transfer of spectral integrals}
In this subsection, we apply the maps
\(\operatorname{ext}_E\) and \(\operatorname{lif}_E\) from
Definition~\ref{def:extT} to the classical functional
calculus of bounded spectral operators.
{
	Starting from the transferred spectral measure in
	Theorem~\ref{thm:spectral op thm}, we establish transfer
	formulas for spectral integrals and the scalar-type
	representation, and then derive the corresponding
	series representation of the transferred functional calculus.
}

We first recall the classical notions and results
that will be used below; see \cite{Dunford1971}.
\begin{rem}\label{rem:T+S+N}
	A bounded spectral operator $S$ is said to be of \textbf{scalar type}
	if
	\[
	S=\int_{\sigma(S)}\lambda\,dE(\lambda),
	\]
	where $E$ is its resolution of the identity. A bounded operator $N$ is
	called \textbf{quasinilpotent} if
	\[
	\lim_{n\to\infty}\|N^n\|^{1/n}=0,
	\]
	equivalently, $\sigma(N)=\{0\}$.
	
	Every bounded spectral operator $T$ admits a unique decomposition
	\[
	T=S+N,
	\]
	where $S$ is of scalar type, $N$ is quasinilpotent, and $SN=NS$.
	This is the \textbf{canonical decomposition} of $T$; $S$ and $N$ are
	called respectively the \textbf{scalar part} and the
	\textbf{radical part} of $T$. Moreover, $T$ and $S$ have the same
	spectrum and the same resolution of the identity.
	
	If $f$ is holomorphic on a neighborhood of $\sigma(T)$, then
	\[
	f(T)=\sum_{n=0}^{\infty}\frac{N^n}{n!}
	\int_{\sigma(T)}f^{(n)}(s)\,dE(s),
	\]
	where the series converges in the uniform operator topology.
\end{rem}

The following transfer formula will be used repeatedly.

\begin{lemma}
	\label{lem:spectral integral transfer}
	{Let $T\in\mathcal B_J(V)$ be a spectral operator with spectral
	resolution $E$, and let $\widetilde E$ be the spectral measure given by
	Theorem~\ref{thm:spectral op thm}. If $g$ is a bounded
	$E$-measurable complex-valued function on $\spc$, then
}	\begin{equation}\label{eq:spectral integral transfer}
		\begin{aligned}
			\operatorname{ext}_E
			\left(\int_{\spc}g(s)\,dE(s)\right)
			&=
			\int_{\spc^{\geqslant}}
			d\widetilde E(s)\,g(s)_E,\\
			\operatorname{lif}_E
			\left(\int_{\spc}g(s)\,dE(s)\right)
			&=
			\int_{\spc^{\geqslant}}
			g(s)_E\,d\widetilde E(s).
		\end{aligned}
	\end{equation}
\end{lemma}

\begin{proof}
	We first let
	$g=\sum_{k=1}^{m}a_k\chi_{\Delta_k}$ be a simple function.
	Then
	\[
	\int_{\spc}g(s)\,dE(s)
	=\sum_{k=1}^{m}a_kE(\Delta_k).
	\]
	By part~(4) of Lemma~\ref{lem:extE prop} and
	Theorem~\ref{thm:spectral op thm},
	\[
	\operatorname{ext}_E
	\left(\int_{\spc}g\,dE\right)
	=
	\sum_{k=1}^{m}
	\widetilde E(\Delta_k\cap\spc^{\geqslant})(a_k)_E,
	\]
	whereas
	\[
	\operatorname{lif}_E
	\left(\int_{\spc}g\,dE\right)
	=
	\sum_{k=1}^{m}
	(a_k)_E\widetilde E(\Delta_k\cap\spc^{\geqslant}).
	\]
	These are precisely the two integrals in
	\eqref{eq:spectral integral transfer}.
	
	For a general bounded $E$-measurable $g$, choose simple functions
	$g_n$ converging uniformly to $g$. The corresponding spectral
	integrals converge in operator norm. By the direct-sum definitions of
	$\operatorname{ext}_E$ and $\operatorname{lif}_E$, together with
	Lemma~\ref{lem:ext bd  proj}, these maps are bounded real-linear on
	$\mathcal B_E(V)$ and hence commute with these norm limits.
	Passing to the limit proves \eqref{eq:spectral integral transfer}.
\end{proof}

Recall Notation~\ref{nota:sE} for $\lambda_E$, $\lambda\in\spc$.

\begin{theorem}\label{thm:scalar type transfer}
	Let $V$ be a complex Banach space with an $\epsilon$-conjugation $J$, and let
	$S\in\mathcal B_J(V)$ be a scalar-type spectral operator with spectral
	resolution $E$. Then
	\begin{eqnarray}\label{eq:scalar dec}
		S
		=
		\int_{\spc^{\geqslant}}
		\lambda_E\,d\widetilde E(\lambda)
		=
		\int_{\spc^{\geqslant}}
		d\widetilde E(\lambda)\lambda_E .
	\end{eqnarray}
\end{theorem}

\begin{proof}
	Since $S$ is of scalar type,
	$S=\int_{\spc}\lambda\,dE(\lambda)$. By part~(3) of
	Lemma~\ref{lem:extE prop},
	$\operatorname{ext}_E(S)=\operatorname{lif}_E(S)=S$.
	Applying Lemma~\ref{lem:spectral integral transfer} to the identity
	function gives \eqref{eq:scalar dec}.
\end{proof}

Recall Remark~\ref{rem:T+S+N}.

\begin{lemma}\label{thm: SN in BJV}
	Let $V$ be a complex Banach space with an $\epsilon$-conjugation $J$. Let
	$T\in\mathcal B_J(V)$ be a spectral operator, $S$ its scalar part,
	$N$ its radical part, and $E$ its resolution of the identity.
	Then $S,N\in\mathcal B_J(V)$.
\end{lemma}

\begin{proof}
	Since $S$ and $T$ have the same resolution of the identity,
	$S=\int_{\spc}s\,dE(s)$. The identity function is intrinsic, so
	Theorem~\ref{thm:intrinsic measure} gives
	$S\in\mathcal B_J(V)$. Hence $N=T-S\in\mathcal B_J(V)$.
\end{proof}

\begin{mydef}\label{def:transferred spectral calculus}
	Let $V$ be a complex Banach space with an $\epsilon$-conjugation $J$, let $T\in\mathcal B_J(V)$ be
	a spectral operator with spectral resolution $E$, and let $f$ be
	holomorphic on a neighborhood of $\sigma(T)$. Define
	\begin{eqnarray}
		f_{\operatorname{ext}_E}(T)
		&:=&
		\operatorname{ext}_E(f(T))
		=
		f(T_0)\oplus f_{\operatorname{ext}_{\Pi_E}}(T_1),\\
		f_{\operatorname{lif}_E}(T)
		&:=&
		\operatorname{lif}_E(f(T))
		=
		f(T_0)\oplus f_{\operatorname{lif}_{\Pi_E}}(T_1).
	\end{eqnarray}
	Here $f_{\operatorname{ext}_{\Pi_E}}(T_1)$ and
	$f_{\operatorname{lif}_{\Pi_E}}(T_1)$ are defined in Definition \ref{def:fextflif}.
\end{mydef}

\begin{rem}
	If $f$ is intrinsic, then
	$f_{\operatorname{ext}_{\Pi_E}}(T_1)
	=f_{\operatorname{lif}_{\Pi_E}}(T_1)=f(T_1)$.
	Since $f(T)=f(T_0)\oplus f(T_1)$, we obtain
	\[
	f_{\operatorname{ext}_E}(T)
	=
	f_{\operatorname{lif}_E}(T)
	=
	f(T).
	\]
\end{rem}

\begin{theorem}
	\label{thm:Dunford ext lif}
	Let $V$ be a complex Banach space with an $\epsilon$-conjugation $J$. Let
	$T\in\mathcal B_J(V)$ be a spectral operator, $N$ its radical part,
	and $E$ its resolution of the identity. Then, for every function $f$
	holomorphic on a neighborhood of $\sigma(T)$, we have
	\begin{eqnarray}
		f_{\operatorname{ext}_E}(T)
		&=&
		\sum_{n=0}^{\infty}\frac{N^n}{n!}
		\int_{\spc^{\geqslant}}
		d\widetilde E(s)\,(f^{(n)}(s))_E,
		\label{eq:Dunford ext}\\
		f_{\operatorname{lif}_E}(T)
		&=&
		\sum_{n=0}^{\infty}\frac{1}{n!}
		\int_{\spc^{\geqslant}}
		(f^{(n)}(s))_E\,d\widetilde E(s)\,N^n,
		\label{eq:Dunford lif}
	\end{eqnarray}
	where both series converge in the uniform operator topology.
	Moreover,
	\[
	f_{\operatorname{ext}_E}(T)
	=
	f_{\operatorname{lif}_E}(T).
	\]
	If $f$ is intrinsic, their common value equals $f(T)$, and hence
	\begin{equation}\label{eq:Dunford intrinsic}
		\begin{aligned}
			f(T)
			&=
			\sum_{n=0}^{\infty}\frac{N^n}{n!}
			\int_{\spc^{\geqslant}}
			d\widetilde E(s)\,(f^{(n)}(s))_E=
			\sum_{n=0}^{\infty}\frac{1}{n!}
			\int_{\spc^{\geqslant}}
			(f^{(n)}(s))_E\,d\widetilde E(s)\,N^n .
		\end{aligned}
	\end{equation}
\end{theorem}

\begin{proof}
	By Remark~\ref{rem:T+S+N},
	\[
	f(T)
	=
	\sum_{n=0}^{\infty}\frac{N^n}{n!}A_n,
	\qquad
	A_n:=\int_{\spc}f^{(n)}(s)\,dE(s),
	\]
	with convergence in operator norm. Note that the radical part $N$
	commutes with every spectral projection $E(\Delta)$,
	$N\in\mathcal B_E(V)$; and by Lemma~\ref{thm: SN in BJV},
	$N\in\mathcal B_J(V)$.	
	By Lemma~\ref{lem:spectral integral transfer},
	\[
	\operatorname{ext}_E(A_n)
	=
	\int_{\spc^{\geqslant}}
	d\widetilde E(s)\,(f^{(n)}(s))_E,
	\qquad
	\operatorname{lif}_E(A_n)
	=
	\int_{\spc^{\geqslant}}
	(f^{(n)}(s))_E\,d\widetilde E(s).
	\]
	The bounded real-linearity of the transfer maps allows them to be
	passed through the norm-convergent  series. Part~(5) of
	Lemma~\ref{lem:extE prop} gives
	$\operatorname{ext}_E(N^nA_n)
	=N^n\operatorname{ext}_E(A_n)$, and therefore
	\eqref{eq:Dunford ext} follows.
	
	Since $N$ commutes with each $A_n$, the classical  expansion
	may also be written
	$f(T)=\sum_{n=0}^{\infty}A_nN^n/n!$. Applying the lifting identity
	in part~(5) of Lemma~\ref{lem:extE prop} yields
	\eqref{eq:Dunford lif}. Since $f(T_1)$ commutes with $\Pi_E$, its extension and lifting
	coincide. Both spectral transfer maps leave $f(T_0)$ unchanged,
	so $f_{\operatorname{ext}_E}(T)=f_{\operatorname{lif}_E}(T)$.  The intrinsic formula
	\eqref{eq:Dunford intrinsic} follows from
	$f_{\operatorname{ext}_E}(T)
	=f_{\operatorname{lif}_E}(T)=f(T)$.
\end{proof}

\begin{rem}
	\label{rem:spectral transfer range}
For a general holomorphic $f$, the common transferred operator
need not belong to $\mathcal B_J(V)$.
Its restriction to $V_1$ always commutes with $J_1$,
whereas its restriction to $V_0$ is unchanged and equals $f(T_0)$.
Consequently,
\[
f_{\operatorname{ext}_E}(T)
=f_{\operatorname{lif}_E}(T)\in\mathcal B_J(V)
\quad\Longleftrightarrow\quad
f(T_0)J_0=J_0f(T_0).
\]
\end{rem}

\subsection{{Spectral operators on Hilbert spaces}}

	In the Hilbert-space setting with $J^2=-\mathcal I$, the
	decomposition structure induced by the spectral resolution
	on the nonreal spectral subspace extends to the whole space.
	This yields representations of scalar-type spectral operators
	and series representations of the transferred functional calculus associated with a single
	decomposition structure $(J,\Pi)$ on $V$.
	\begin{lemma}\label{lem:V0=V0++JV0+}
		Let $V_0$ be a complex Hilbert space with an $\epsilon$-conjugation $J$ of type $-1$. Then there exists a closed complex linear subspace $V_{0,+}$ of $V_0$ such that
		$$V_{0,+}\perp JV_{0,+},\qquad V_0=V_{0,+}\oplus JV_{0,+}.$$
	\end{lemma}
	
	\begin{proof}
		Since $J$   is an anti-linear isometry and
		satisfies $J^2=-\mathcal I$,  it follows that $$\fx{x}{y}=\fx{Jy}{Jx},\qquad x,y\in V_0.$$
		Moreover, this implies that for any $x$,
		\[
		\langle x,Jx\rangle
		=\langle J(Jx),Jx\rangle
		=\langle -x,Jx\rangle
		=-\langle x,Jx\rangle.
		\]
		Hence $\langle x,Jx\rangle=0$.
		
		We construct a maximal orthonormal family of $J$-pairs.
		Let
		$\{e_\alpha\}_{\alpha\in A}\subset V_0$ be maximal with the property that
		\[
		\{e_\alpha,Je_\alpha:\alpha\in A\}
		\]
		is an orthonormal set. Such a family exists by Zorn's lemma. Put
		\[
		V_{0,+}:=\overline{\operatorname{span}_{\mathbb C}\{e_\alpha:\alpha\in A\}}.
		\]
		Then $V_{0,+}$ is a closed complex subspace and
		\[
		JV_{0,+}
		=\overline{\operatorname{span}_{\mathbb C}\{Je_\alpha:\alpha\in A\}}.
		\]
		Consequently $V_{0,+}\perp JV_{0,+}$, so in particular
		$V_{0,+}\cap JV_{0,+}=\{0\}$.
		
		It remains to prove that these two subspaces span $V_0$. Set
		$W:=V_{0,+}\oplus JV_{0,+}$. The space $W$ is closed and $J$-invariant. If
		$W\ne V_0$, choose a unit vector $x\in W^\perp$. Since $W$ is $J$-invariant and
		$J$ is antiunitary, $Jx\in W^\perp$. Note that $\fx{Jx}{x}=0$.
		Thus adjoining $x$ to the family $\{e_\alpha\}$ produces a strictly larger
		orthonormal family of $J$-pairs, contradicting maximality. Therefore
		$W=V_0$, and
		\[
		V_0=V_{0,+}\oplus JV_{0,+}.
		\]
	\end{proof}
	
	\begin{theorem}\label{thm:hilbert spectral op thm}
		Let $V$ be a complex Hilbert space with an $\epsilon$-conjugation $J$ of type $-1$,
		and let $T\in\mathcal B_J(V)$ be a spectral operator with spectral
		resolution $E$. Then there exists a projection $\Pi$ such that
		$(J,\Pi)$ is a decomposition structure on $V$ and
		\[
		\Pi E(\spc^+)=E(\spc^+)\Pi=E(\spc^+),\qquad
		\Pi E(\spc^-)=E(\spc^-)\Pi=0.
		\]
		Moreover, for any $\Delta\in\mathscr B(\spc)$,
		we have
		\[
		\operatorname{ext}_{\Pi}(E(\Delta))
		=
		\operatorname{lif}_{\Pi}(E(\Delta))
		=
		\operatorname{ext}_{E}(E(\Delta))
		=
		E(\Delta^\sharp),
		\]
		where
		$
		\Delta^\sharp:=[\Delta\cap\spc^{\geqslant}].
		$	Hence  this is  a $\mathcal B_J(V)$-valued spectral measure
		on $\mathscr B(\spc^{\geqslant})$  as shown in
		Theorem~\ref{thm:spectral op thm}.
	\end{theorem}
	
	\begin{proof}
		Set $V_0:=\operatorname{Ran}E(\mathbb R)$. Since $J^2=-\mathcal I$,
		Lemma~\ref{lem:V0=V0++JV0+} yields a closed complex linear subspace
		$V_{0,+}\subseteq V_0$ such that
		\[
		V_0=V_{0,+}\oplus JV_{0,+}.
		\]
		By Lemma~\ref{lem:JranEd=ranEbard},
		\[
		J\operatorname{Ran}E(\spc^+)
		=
		\operatorname{Ran}E(\spc^-).
		\]
		Therefore, with
		\[
		W:=\operatorname{Ran}E(\spc^+)\oplus V_{0,+},
		\]
		we have $V=W\oplus JW$.
		
		Let $\Pi$ be the projection onto $W$ along $JW$, and let $\Pi_0$ be
		the projection of $V_0$ onto $V_{0,+}$ along $JV_{0,+}$. Then
		$(J,\Pi)$ is a decomposition structure and
		\begin{equation}\label{eq:Pi=E++Pi0}
			\Pi=E(\spc^+)+\Pi_0 E(\R).
		\end{equation}
		In particular,
		\[
		\Pi E(\spc^+)=E(\spc^+)\Pi=E(\spc^+),\qquad
		\Pi E(\spc^-)=E(\spc^-)\Pi=0.
		\]
		
		Let $\Delta\in\mathscr B(\spc)$ and set
		$\Delta^\sharp=[\Delta\cap\spc^{\geqslant}]$. Since
		$\Delta^\sharp=\overline{\Delta^\sharp}$,
		Lemma~\ref{lem:EdJ=JEdbar} gives
		$E(\Delta^\sharp)\in\mathcal B_J(V)$. Moreover,
		\eqref{eq:Pi=E++Pi0} and the preceding relations imply
		\[
		E(\Delta^\sharp)\Pi=E(\Delta)\Pi,
		\qquad
		\Pi E(\Delta^\sharp)=\Pi E(\Delta),
		\]
		because $\Delta$ and $\Delta^\sharp$ have the same spectral part in
		$\mathbb R\cup\spc^+$, while $\Pi$ annihilates the spectral subspace
		corresponding to $\spc^-$.
		
		By the uniqueness characterizations of
		$\operatorname{ext}_{\Pi}$ and $\operatorname{lif}_{\Pi}$ established
		in Proposition \ref{prop:transfer universal},
		\[
		\operatorname{ext}_{\Pi}(E(\Delta))
		=
		E(\Delta^\sharp)
		=
		\operatorname{lif}_{\Pi}(E(\Delta)).
		\]
		On the other hand, Theorem~\ref{thm:spectral op thm} gives
		$\operatorname{ext}_{E}(E(\Delta))=E(\Delta^\sharp)$.
		Hence
		\[
		\operatorname{ext}_{\Pi}(E(\Delta))
		=
		\operatorname{lif}_{\Pi}(E(\Delta))
		=
		\operatorname{ext}_{E}(E(\Delta))
		=
		E(\Delta^\sharp).
		\]
		This completes the proof.
	\end{proof}
	
	The preceding theorem shows that, in the Hilbert-space case with
	$J^2=-\mathcal I$, the spectral transfer determined by $E$ is realized
	by a single decomposition structure $(J,\Pi)$. Consequently, the
	scalar-type representation and the series representation of the transferred functional calculus from
	the previous subsection admit the following fixed-$\Pi$ formulations.

	\begin{theorem}\label{thm:hil scalar}
		Let $V$ be a complex Hilbert space with an $\epsilon$-conjugation $J$ of type
		$-1$, and let $S\in\mathcal B_J(V)$ be a scalar-type spectral
		operator with spectral resolution $E$. Then there exists a
		decomposition structure $(J,\Pi)$ on $V$ such that
		\begin{eqnarray}\label{eq:Hil scalar dec}
			S
			=
			\int_{\spc^{\geqslant}}
			\lambda_{\Pi}\,d\widetilde E(\lambda)
			=
			\int_{\spc^{\geqslant}}
			d\widetilde E(\lambda)\lambda_{\Pi}.
		\end{eqnarray}
		Here $\widetilde E$ is the $\mathcal B_J(V)$-valued spectral measure
		on $\mathscr B(\spc^{\geqslant})$ defined by \eqref{eq:EJ}.
	\end{theorem}
	\begin{proof}
		Choose $(J,\Pi)$ as in
		Theorem~\ref{thm:hilbert spectral op thm}. Then, for every
		$\Delta\in\mathscr B(\spc)$,
		\[
		\operatorname{ext}_{\Pi}(E(\Delta))
		=
		\operatorname{lif}_{\Pi}(E(\Delta))
		=
		\operatorname{ext}_{E}(E(\Delta))
		=
		E(\Delta^\sharp).
		\]
		Hence the spectral measure obtained from the decomposition structure
		$(J,\Pi)$ is precisely the measure $\widetilde E$ defined in
		\eqref{eq:EJ}.
		
		Moreover, in the decomposition $V=V_0\oplus V_1$ used in the
		construction of $\operatorname{ext}_E$, the projection $\Pi$
		satisfies $	\Pi|_{V_1}=\Pi_E. $ Consequently,
		\[
		\lambda_\Pi|_{V_1}=\lambda_E|_{V_1},
		\qquad \lambda\in\spc.
		\]
		On the real spectral subspace, the integration variable is real, and
		for $\lambda\in\mathbb R$ we have
		\[
		\lambda_\Pi=\lambda_E=\lambda\mathcal I.
		\]
		Therefore $\lambda_\Pi$ and $\lambda_E$ determine the same left and
		right spectral integrals with respect to $\widetilde E$. Hence
		\eqref{eq:Hil scalar dec} follows from \eqref{eq:scalar dec}.
	\end{proof}

	\begin{theorem}\label{thm:hil fT}
		Let $V$ be a complex Hilbert space with an $\epsilon$-conjugation $J$ of type
		$-1$, and let $T\in\mathcal B_J(V)$ be a spectral operator with
		radical part $N$ and spectral resolution $E$. Then there exists a
		decomposition structure $(J,\Pi)$ on $V$ such that, for every
		function $f$ holomorphic on a neighborhood of $\sigma(T)$,
		\begin{eqnarray}
			f_{\operatorname{ext}_{\Pi}}(T)
			&=&
			\sum_{n=0}^{\infty}\frac{N^n}{n!}
			\int_{\spc^{\geqslant}}
			d\widetilde E(s)\,(f^{(n)}(s))_{\Pi},\\
			f_{\operatorname{lif}_{\Pi}}(T)
			&=&
			\sum_{n=0}^{\infty}\frac{1}{n!}
			\int_{\spc^{\geqslant}}
			(f^{(n)}(s))_{\Pi}\,d\widetilde E(s)\,N^n,
		\end{eqnarray}
		where both series converge in the uniform operator topology.
		Here $\widetilde E$ is the $\mathcal B_J(V)$-valued spectral measure
		on $\mathscr B(\spc^{\geqslant})$ defined by \eqref{eq:EJ}.
	\end{theorem}
	
\begin{proof}
	Choose $(J,\Pi)$ as in
	Theorem~\ref{thm:hilbert spectral op thm}. The same theorem shows that
	the extension and lifting of every spectral projection through $\Pi$
	coincide with their $E$-transfers. Consequently, the spectral-integral
	transfer formulas of Lemma~\ref{lem:spectral integral transfer} hold
	with the scalar operator $(\,\cdot\,)_E$ replaced by
	$(\,\cdot\,)_\Pi$.

		By the classical expansion formula recalled in
		Remark~\ref{rem:T+S+N}, we have
		\[
		f(T)
		=
		\sum_{n=0}^{\infty}\frac{N^n}{n!}A_n
		=
		\sum_{n=0}^{\infty}\frac{1}{n!}A_nN^n,
		\qquad
		A_n:=\int_{\spc}f^{(n)}(s)\,dE(s).
		\]
		Since $N\in\mathcal B_J(V)$ by
		Lemma~\ref{thm: SN in BJV}, applying
		$\operatorname{ext}_{\Pi}$ and
		$\operatorname{lif}_{\Pi}$ to the two expansions,
		respectively, and using Lemma~\ref{lem:product of extlif}
		together with the spectral-integral transfer formulas above,
		gives the asserted identities.
		The convergence follows from the norm convergence of the
		series in Remark~\ref{rem:T+S+N} and the boundedness of the
		transfer maps (Lemma~\ref{lem:ext bd  proj}).
\end{proof}

\begin{rem}
		For a general holomorphic function $f$, the two transferred
		operators $f_{\operatorname{ext}_{\Pi}}(T)$ and
		$f_{\operatorname{lif}_{\Pi}}(T)$ need not coincide.
		Indeed, although $\Pi|_{V_1}=\Pi_E$ commutes with
		$f(T)|_{V_1}$, the projection $\Pi|_{V_0}$ need not
		commute with $f(T)|_{V_0}$.
		For intrinsic $f$, however, both operators coincide
		with $f(T)$ by Theorem~\ref{thm:intrinsic fT}
		and Lemma~\ref{lem:ext bd  proj}.
\end{rem}

\section{{Quaternionic and Clifford spectral operators}}\label{sec:spectral realizations}
{We now specialize the abstract spectral transfer result of Section~\ref{sec:abstract spectral theory}.  The first subsection develops  spectral operators on right Banach $\mathbb R_{p,q}$-modules, with $q\geqslant1$ and $p+q\geqslant 2$, and assumes no left Clifford multiplication.  The final subsection compares the resulting spectral-system viewpoint with established quaternionic normal theories.}

\subsection{{Spectral operators on right Clifford Banach modules}}
\label{sec:Clpq spectral operators}

{The construction follows the architecture of Gantner's quaternionic spectral-system theory \cite{Gantner2020MAMSintr}: an intrinsic spectral system and its orientation are defined first, and their equivalence with  complex  spectral operators is proved afterwards.  The new point here is that the covariance is imposed simultaneously on the Clifford generators, including generators with positive square.  No  tensor-product structure, or left Clifford multiplication is assumed.}

{Throughout this subsection, $V$ is a right Banach $\mathbb R_{p,q}$-module in the sense of Definition~\ref{def:Clifford Banach module}, with $q\geqslant 1$ and $p+q\geqslant 2$. Let $\mathbb S$ be the negative unit sphere of \eqref{eq:Clpq imaginary units} defined in subsection \ref{sec:Clpq transfer calculus}. Set
	\[
	\mathcal W:=\bigcup_{i\in\mathbb S}\mathbb C_i.
	\]
	All axial sets and $S$-spectra in this subsection refer to $\mathcal W$, not to the whole paravector space of a Clifford algebra.  We write $\mathscr B_S(\mathcal W)$ for the axially symmetric Borel subsets of $\mathcal W$ and $[\Delta]$ for the axialization of a Borel set $\Delta\subseteq\mathbb C_i$.  For a fixed $i\in\mathbb S$, choose an orthogonal  unit $1$-vector $j$ with $j^2=\epsilon=\pm 1$ and use Lemma~\ref{lem:Clifford slice renorm} to regard $V$ as a complex Banach space $V_{\spc_i}$. Equivalent norms do not change boundedness, invertibility, spectra, spectral resolutions, or being a  spectral operator.}

Recall Definition \ref{def:spec measure}.
\begin{mydef}[Clifford spectral system]\label{def:Clifford spectral system}
	{A \textbf{Clifford spectral system} on $V$ is a pair $(E,L)$, where
		$E:\mathscr B_S(\mathcal W)\to\mathcal B_{\mathbb R_{p,q}}(V)$ is a projection-valued spectral  measure and $L\in\mathcal B_{\mathbb R_{p,q}}(V)$ satisfies
		\[
		LE(\Delta)=E(\Delta)L,\qquad LE(\mathbb R)=0,\qquad L^2=E(\mathbb R)-\mathcal I.
		\]
		The operator $L$ is called the \textbf{spectral orientation}}.
\end{mydef}

\begin{mydef}[Clifford spectral operator]\label{def:Clifford spectral operator}
	{An operator $T\in\mathcal B_{\mathbb R_{p,q}}(V)$ is a \textbf{Clifford spectral operator} if it admits a Clifford spectral system $(E,L)$ such that
		\begin{enumerate}
			\item $T$ commutes with $L$ and every $E(\Delta)$ for every $\Delta\in\mathscr B_S(\mathcal W)$;
			\item $\sigma_S(T|_{E(\Delta)V})\subseteq\operatorname{cl}(\Delta)$ for every $\Delta\in\mathscr B_S(\mathcal W)$;
			\item $((s_0\mathcal I-s_1L)-T)|_{E(\mathcal{W}\setminus \R)V}$ is boundedly invertible for every $s_0\in\mathbb R$ and $s_1>0$.
		\end{enumerate}
		The closure in (2) is taken in $\mathcal W$.}
\end{mydef}

\begin{theorem}
	\label{thm:Clifford spectral operator}
	Let $T\in\mathcal B_{\mathbb R_{p,q}}(V)$. Then the following
	assertions are equivalent:
	\begin{enumerate}

		\item for some $i\in\mathbb S$, the complex operator $T_i$
		is a  spectral operator;
		
		\item for every $i\in\mathbb S$, the complex operator $T_i$
		is a  spectral operator;
		\item $T$ is a Clifford spectral operator.
	\end{enumerate}
	
	In this case the Clifford spectral system $(E,L)$ of $T$ is unique.
	More precisely, if $i\in\mathbb S$ and $E_i$ denotes the complex
	resolution of $T_i$, then
	\begin{equation}
		\label{eq:Clifford spectral measure}
		E(\Delta)
		=
		E_i(\Delta\cap\mathbb C_i),
		\qquad
		\Delta\in\mathscr B_S(\mathcal W),
	\end{equation}
	and
	\begin{equation}
		\label{eq:Clifford spectral orientation}
		L
		=
		R_i
		\bigl(
		E_i(\mathbb C_i^+)-E_i(\mathbb C_i^-)
		\bigr),
		\qquad
		\mathbb C_i^\pm
		:=
		\{x+yi:\ \pm y>0\}.
	\end{equation}
	Both expressions are independent of the choice of $i\in\mathbb S$.

	Conversely, suppose that $(E,L)$ is the Clifford spectral system of
	$T$, and fix $i\in\mathbb S$. Set
	\[
	P_0:=E(\mathbb R),
	\qquad
	P_1:=\mathcal I-P_0,\qquad
	P_\pm
	:=
	\frac12\bigl(P_1\mp LR_i\bigr).
	\]
	Then $P_0,P_+,P_-$ are pairwise disjoint complex projections,
	\[
	P_0+P_++P_-=\mathcal I,
	\]
	and the complex  resolution of $T_i$ is given by
	\begin{equation}
		\label{eq:complex resolution from Clifford system}
		\begin{split}
			E_i(\Delta)
			={}&
			E(\Delta\cap\mathbb R)
			+
			E([\Delta\cap\mathbb C_i^+])P_+
			+
			E([\Delta\cap\mathbb C_i^-])P_-,
			\qquad
			\Delta\in\mathscr B(\mathbb C_i).
		\end{split}
	\end{equation}
	
\end{theorem}

\begin{proof}
	Let $i\in \mathbb S$.	Assume first that $T_i$ is a complex  spectral operator, with spectral
	resolution $E_i$. Complete $u_1=i$ to an orthogonal Clifford basis
	$u_1,\ldots,u_n$ such that ${u_r}^2=\pm 1$, and put
	\[
	J_r:=R_{u_r},
	\qquad r\geqslant 2.
	\]
	For each $r\geqslant2$, use the equivalent norm
	$\|\cdot\|_{i,u_r}$ of Lemma~\ref{lem:Clifford slice renorm}. With
	respect to this norm, $J_r$ is an anti-linear isometry satisfying
	$J_r^2=\pm\mathcal I$, hence an $\epsilon$-conjugation, and
	\[
	J_rT_i=T_iJ_r.
	\]
	The equivalent norm does not change the spectrum, the spectral
	resolution, or  being a complex spectral operator. Therefore
	Lemma~\ref{lem:EdJ=JEdbar}, applied for each $r$, gives
	\begin{equation}\label{eq:Clifford covariance generators}
		J_rE_i(\Delta)J_r^{-1}
		=
		E_i(\overline{\Delta}),
		\qquad
		\Delta\in\mathscr B(\mathbb C_i).
	\end{equation}
	
	For $\Delta\in\mathscr B_S(\mathcal W)$,
	$\Delta\cap\mathbb C_i$ is invariant under $\spc_i$-conjugation. Therefore
	\eqref{eq:Clifford covariance generators} shows that
	$E_i(\Delta\cap\mathbb C_i)$ commutes with every $J_r$, $r\geqslant 2$,
	and it commutes with $R_i$ by complex linearity. Hence it is right
	$\mathbb{R}_{p,q}$-linear.
	
	Moreover, this is precisely the axially symmetric spectral-measure
	construction of Theorem~\ref{thm:spectral op thm}, applied on the
	slice $\mathbb C_i$. Thus
	\[
	E(\Delta):=E_i(\Delta\cap\mathbb C_i)
	\]
	is a
	$\mathcal B_{\mathbb{R}_{p,q}}(V)$-valued spectral measure.
	
	Let
	\[
	P_0:=E_i(\mathbb R),
	\qquad
	P_1:=\mathcal I-P_0.
	\]
	On $P_1V$, Section~\ref{sec:abstract spectral theory} associates with
	$E_i$ the spectral projection
	\[
	\Pi_{E_i}
	=
	E_i(\mathbb C_i^+).
	\]
	By Theorem~\ref{thm:spectral J1Pi thm}, for every $r\geqslant 2$ the pair
$(J_r|_{P_1V},\Pi_{E_i})$
	is a decomposition structure on $P_1V$. Its associated compatible
	complex structure from Theorem~\ref{thm:cpt Sss} is
	\[
	R_i
	\bigl(
	E_i(\mathbb C_i^+)-E_i(\mathbb C_i^-)
	\bigr).
	\]
	Extending it by zero on $P_0V$ gives exactly the operator $L$ in
	\eqref{eq:Clifford spectral orientation}. Consequently,
	\[
	LP_0=0,
	\qquad
	L^2=-P_1.
	\]
	Furthermore, \eqref{eq:Clifford covariance generators} shows that both
	$R_i$ and
	$E_i(\mathbb C_i^+)-E_i(\mathbb C_i^-)$ change sign under conjugation
	by $J_r$. Hence their product $L$ commutes with every $J_r$.
	It also commutes with $R_i$, and therefore
$	L\in\mathcal B_{\mathbb{R}_{p,q}}(V).$
	Thus $(E,L)$ is a Clifford spectral system.
	
	The remaining spectral properties follow directly from the corresponding properties of the complex spectral resolution \(E_i\). Indeed,
	\[
	\sigma_S\bigl(T|_{E(\Delta)V}\bigr)
	\subseteq \operatorname{cl}(\Delta)
	\]
	by the slice-spectrum identity
	\eqref{eq:Clifford slice spectrum preliminary}. Moreover,
	\[
	L=R_i
	\quad\text{on }E_i(\mathbb C_i^+)V,
	\qquad
	L=-R_i
	\quad\text{on }E_i(\mathbb C_i^-)V.
	\]
	Hence, for \(s_1>0\), the restriction of
	\[
	s_0\mathcal I-s_1L-T
	\]
	to the two nonreal spectral subspaces is, respectively,
	\[
	R_{s_0-s_1i}-T
	\qquad\text{and}\qquad
	R_{s_0+s_1i}-T.
	\]
	Both operators are invertible by the corresponding spectral properties of the complex restrictions. Thus \(T\) satisfies Definition~\ref{def:Clifford spectral operator}, proving
$(1)\Rightarrow(3).$

	We next prove that $T$ can be viewed as a complex spectral operator is independent of the slice.
	Let $i'\in\mathbb S$ and define the canonical field isomorphism
	\[
	\theta_{i,i'}:\mathbb C_i\longrightarrow\mathbb C_{i'},
	\qquad
	\theta_{i,i'}(x+yi)=x+yi'.
	\]
	Choose an invertible Clifford element $u$ such that $iu=ui'$.
	If $i'\neq-i$, one may take $u=i+i'$. Since $i+i'\neq0$ belongs to
	the negative-definite space $E_-$, it is invertible. If $i'=-i$,
	choose a unit $1$-vector $u$ orthogonal to $i$; then $iu=-ui=ui'$.
	For $a+bi\in\mathbb C_i$,
	\[
	(a+bi)u=u(a+bi'),
	\]
	and hence
	\[
	R_u\bigl(v(a+bi)\bigr)=R_u(v)(a+bi').
	\]
	Thus
	\[
	R_u:V_{\spc_i}\longrightarrow V_{\spc_i'}
	\]
	is complex-linear under the identification $\theta_{i,i'}$. Since $T$
	is right $\mathbb{R}_{p,q}$-linear,
	\[
	R_uT_i=T_{i'}R_u.
	\]
	Therefore $T_i$ and $T_{i'}$ are complex-linearly similar, proving
	$(1)\Leftrightarrow(2)$.
	
	Suppose we have (2).	We prove that the Clifford spectral system $(E,L)$ of $T$ constructed above  is independent of $i$, and hence is unique.
	For every $\Lambda\in\mathscr B(\mathbb C_i)$, uniqueness of the
	complex  resolution gives
	\[
	E_{i'}\bigl(\theta_{i,i'}(\Lambda)\bigr)
	=
	R_uE_i(\Lambda)R_u^{-1}.
	\]
	If $\Delta\in\mathscr B_S(\mathcal W)$, then
	\[
	\theta_{i,i'}(\Delta\cap\mathbb C_i)
	=
	\Delta\cap\mathbb C_{i'}.
	\]
	Since the operators in
	\eqref{eq:Clifford spectral measure} and
	\eqref{eq:Clifford spectral orientation} are right $\mathbb{R}_{p,q}$-linear,
	they commute with $R_u$. Hence both $E$ and $L$ are independent of $i$.

	Conversely, suppose that $(E,L)$ is a Clifford spectral system and fix
	$i\in\mathbb S$. On $P_1V$ one has
	\[
	L^2=-\mathcal I,
	\]
	and, since $L$ is right $\mathbb{R}_{p,q}$-linear, it commutes with every
	anti-linear right multiplication $J=R_j$ associated with a direction
	$j$ orthogonal to $i$. Thus $L|_{P_1V}$ is a compatible complex
	structure in the sense of Section~2.
	By Theorem~\ref{thm:cpt Sss}, its associated decomposition projection is
	\[
	\Pi_L
	=
	\frac12(P_1-LR_i)
	=
	P_+,
	\]
	and its complementary projection is
	\[
	P_-
	=
	\frac12(P_1+LR_i).
	\]
	Hence $P_0,P_+,P_-$ are pairwise disjoint complex projections whose
	sum is $\mathcal I$.
	Define $E_i$ by
	\eqref{eq:complex resolution from Clifford system}. Since $P_\pm$
	commute with $T$ and with all axial projections $E(\Delta)$, this is a
	normalized strongly countably additive complex projection-valued
	measure commuting with $T_i$.

	It remains only to check the corresponding spectral inclusion.
	For any $\Delta\in\mathscr B(\mathbb C_i)$, put
	\[
	A_\pm:=\Delta\cap\mathbb C_i^\pm,
	\qquad
	M_\pm:=E([A_\pm])P_\pm V.
	\]
			Put $\widehat M_\pm:=E([A_\pm])V$. By condition~(2) of
		Definition~\ref{def:Clifford spectral operator} gives
		\[
		\sigma_S\bigl(T|_{\widehat M_\pm}\bigr)
		\subseteq\operatorname{cl}([A_\pm]).
		\]
		By the slice-spectrum identity
		\eqref{eq:Clifford slice spectrum preliminary}, the complex
		spectrum of $T_i|_{\widehat M_\pm}$ is contained in
		$\operatorname{cl}([A_\pm])\cap\mathbb C_i$.
		Since $P_\pm$ commute with $T_i$ and $E([A_\pm])$,
		$M_\pm=P_\pm\widehat M_\pm$ are complemented invariant
		complex subspaces. Consequently,
		\[
		\sigma(T_i|_{M_\pm})
		\subseteq\operatorname{cl}([A_\pm])\cap\mathbb C_i.
		\]
	Since
	$[A_+]\cap\mathbb C_i
	=
	A_+\cup\overline{A_+},
	$
	identifying $\spc$ with $\spc_i$, Theorem \ref{thm:sigT=sigST} {applied to $T|_{E([A_+])V}$ and the inclusion just proved imply}
	\[
	\sigma(T_i|_{M_+})
	\subseteq
	\operatorname{cl}(A_+)
	\cup
	\operatorname{cl}(\overline{A_+}).
	\]
	
	On $P_+V$ one has $L=R_i$. Hence condition~(3) of Definition~\ref{def:Clifford spectral operator} excludes the open
	lower half-plane from
	$\sigma(T_i|_{M_+})$. Therefore
	\[
	\sigma(T_i|_{M_+})
	\subseteq
	\operatorname{cl}(A_+).
	\]
	Similarly, on $P_-V$ one has $L=-R_i$, so condition~(3) of Definition~\ref{def:Clifford spectral operator} excludes the
	open upper half-plane and gives
	\[
	\sigma(T_i|_{M_-})
	\subseteq
	\operatorname{cl}(A_-).
	\]
	The real part is localized by condition~(2) of Definition~\ref{def:Clifford spectral operator}. Thus
	\eqref{eq:complex resolution from Clifford system} is the
	resolution of $T_i$, proving $(3)\Rightarrow(1)$.
\end{proof}

\begin{rem}\label{rem:Clifford L compatible}
	{On $V_1=P_1V$, fix $i\in\mathbb S$ and choose an orthogonal  unit $1$-vector $j$, so that $J=R_j$ is anti-linear on $V_{\spc_i}$.  Since $L$ commutes with $J$ whereas $R_iJ=-JR_i$, the operator $J$ exchanges $P_+V$ and $P_-V$.  Consequently $(J,P_+|_{V_1})$ is a decomposition structure on the nonreal spectral subspace, and the spectral orientation $L|_{V_1}$ is precisely the compatible complex structure associated with this decomposition.  On the real spectral subspace $P_0V$, the orientation vanishes.}
\end{rem}

\begin{rem}\label{rem:Clifford Gantner attribution}
	{The spectral-system definition, half-plane reconstruction and complex-realization strategy follow Gantner's quaternionic theory \cite[Definitions~4.19 and~5.1, Lemma~4.26, and Theorem~5.19]{Gantner2020MAMSintr}.  The present extension imposes the covariance simultaneously on the Clifford generators and allows both signs of the auxiliary anti-linear symmetries.  The standing hypotheses $q\geqslant 1$ and $p+q\geqslant 2$ guarantee an imaginary unit defining the slices and an orthogonal  direction.   No left $\mathbb R_{p,q}$-multiplication is used in this subsection.}
\end{rem}

\begin{theorem}
	\label{thm:Clifford Dunford realization}
	Let $T$ be a Clifford spectral operator with spectral system $(E,L)$.
	For every $i\in\mathbb S$, let
	\[
	T_i=S_i+N_i
	\]
	be the canonical complex Dunford decomposition of $T_i$.
	Then $S_i$ and $N_i$ are independent of $i$. Their common
	values, denoted by $S$ and $N$, belong to
	$\mathcal B_{\mathbb R_{p,q}}(V)$ and satisfy
	\[
	T=S+N,
	\qquad
	SN=NS,
	\]
	where $S$, regarded on each complex slice $V_{\spc_i}$, is a scalar-type
	spectral operator and $N$ is quasinilpotent.
	
	Moreover, if
	$s=x+rj\in\mathcal W$ with $r\geqslant0$, we put
	$\operatorname{Re}s=x$ and $|\operatorname{Im}s|=r$, and then
	\begin{equation}\label{eq:Clifford scalar part}
		S
		=
		\int_{\mathcal W}\operatorname{Re}s\,dE(s)
		+
		L\int_{\mathcal W}|\operatorname{Im}s|\,dE(s).
	\end{equation}
	
	Let $U\subseteq\mathcal W$ be an axially symmetric neighborhood of
	$\sigma_S(T)$ and let $h$ be intrinsic slice hyperholomorphic on $U$.
	For $i\in\mathbb S$, set $h_i:=h|_{U\cap\mathbb C_i}$. For every
	$m\geqslant0$, write, for $x+ri\in U\cap\mathbb C_i$ with $r\geqslant0$,
	\begin{equation}\label{eq:Clifford alpha beta derivatives}
		h_i^{(m)}(x+ri)
		=
		\alpha_m(x,r)+i\beta_m(x,r).
	\end{equation}
	By intrinsicity, $\alpha_m$ and $\beta_m$ are real-valued and
	independent of the choice of $i$; moreover,
	\[
	\beta_m(x,0)=0.
	\]
	We regard them as real-valued axial functions on $U$ by setting
	\[
	\alpha_m(x+rj):=\alpha_m(x,r),
	\qquad
	\beta_m(x+rj):=\beta_m(x,r),
	\qquad j\in\mathbb S.
	\]
	
	Then the complex  operators $h_i(T_i)$ are right
	$\mathbb R_{p,q}$-linear and independent of $i$. Denote their
	common value by $h(T)$. It satisfies
	\begin{equation}\label{eq:Clifford spectral system Taylor}
		{
			h(T)
			=
			\sum_{m=0}^{\infty}\frac{N^m}{m!}
			\left(
			\int_{\sigma_S(T)}\alpha_m(s)\,dE(s)
			+
			L\int_{\sigma_S(T)}\beta_m(s)\,dE(s)
			\right),
		}
	\end{equation}
	where the series converges in operator norm.
	
\end{theorem}

\begin{proof}
	Fix $i\in\mathbb S$. By Theorem~\ref{thm:Clifford spectral operator},
	$T_i$ is a complex  spectral operator with resolution $E_i$.
	Throughout this proof, the notation $(\cdot)_{E_i}$ and $\widetilde E_i$
	from Section~\ref{sec:abstract spectral theory} is transported from
	$\mathbb C$ to $\mathbb C_i$ through the canonical isomorphism
	$\tau_i:\mathbb C\to\mathbb C_i$.
	Let
	\[
	P_0:=E_i(\mathbb R),
	\qquad
	P_1:=\mathcal I-P_0.
	\]
	On $P_1V$, Section~\ref{sec:abstract spectral theory} associates with
	$E_i$ the decomposition projection
	\[
	\Pi_{E_i}=E_i(\mathbb C_i^+),
	\]
	and, by Theorem~\ref{thm:cpt Sss}, its compatible complex structure is
	$L|_{P_1V}$. Hence for $z=x+ri\in\mathbb C_i$ with $r\geqslant0$,
	\[
	z_{E_i}|_{P_1V}
	=
	x\mathcal I_{P_1V}+rL|_{P_1V}.
	\]
	On $P_0V$ the spectral variable is real, so $r=0$. Moreover, for every
	Borel set $A\subseteq\mathbb C_i^+\cup\mathbb R$,
	\[
	\widetilde E_i(A)=E_i(A\cup\overline A)=E([A]).
	\]
	Therefore Theorem~\ref{thm:scalar type transfer}, applied on the slice
	$\mathbb C_i$, gives
	\[
	S_i
	=
	\int_{\mathcal W}\operatorname{Re}s\,dE(s)
	+
	L\int_{\mathcal W}|\operatorname{Im}s|\,dE(s).
	\]
	This proves \eqref{eq:Clifford scalar part}. The right-hand side depends
	only on $(E,L)$ and is independent of $i$. Thus all $S_i$ have the same
	underlying operator $S$, and all $N_i=T-S_i$ have the same underlying
	operator $N$. Since $E(\Delta)$ and $L$ are right $\mathbb{R}_{p,q}$-linear,
	\eqref{eq:Clifford scalar part} shows that
	\[
	S,N\in\mathcal B_{\mathbb{R}_{p,q}}(V).
	\]
	The relations $SN=NS$ and the quasinilpotence of $N$ are the classical
	properties.

	We now consider the intrinsic functional calculus. By
	\eqref{eq:Clifford intrinsic reduction preliminary}, for every
	$i\in\mathbb S$ the complex Riesz--Dunford operator $h_i(T_i)$ is
	right $\mathbb{R}_{p,q}$-linear and independent of the choice of $i$. Denote
	its common value by
	\[
	h(T):=h_i(T_i)\in\mathcal B_{\mathbb{R}_{p,q}}(V).
	\]
	Moreover, every derivative $h_i^{(m)}$ is intrinsic. Hence, for
	$x\in U\cap\mathbb R$,
	\[
	h_i^{(m)}(x)\in\mathbb R,
	\]
	and therefore
	\[
	\beta_m(x,0)=0.
	\]

	It remains to rewrite the classical expansion formula from Remark~\ref{rem:T+S+N} in terms of the Clifford
	spectral system. For $z=x+ri\in\mathbb C_i$ with $r\geqslant0$,
	\eqref{eq:Clifford alpha beta derivatives} and the scalar transfer on
	$P_1V$ give
	\[
	\bigl(h_i^{(m)}(z)\bigr)_{E_i}|_{P_1V}
	=
	\alpha_m(x,r)\mathcal I_{P_1V}
	+
	\beta_m(x,r)L|_{P_1V}.
	\]
	On $P_0V$ one has $r=0$ and $\beta_m(x,0)=0$. Hence
	Lemma~\ref{lem:spectral integral transfer}, together with
	$\widetilde E_i(A)=E_i(A\cup\overline A)=E([A])$, yields
	\begin{equation}\label{eq:Clifford intrinsic spectral integral}
		\int_{\sigma_{\mathbb C_i}(T_i)}
		h_i^{(m)}(z)\,dE_i(z)
		=
		\int_{\sigma_S(T)}\alpha_m(s)\,dE(s)
		+
		L\int_{\sigma_S(T)}\beta_m(s)\,dE(s).
	\end{equation}
	Here $L$ may be placed on either side of the second spectral integral
	because $L$ commutes with every $E(\Delta)$.
	
	Finally, the classical expansion formula, equivalently the intrinsic
	case of Theorem~\ref{thm:Dunford ext lif}, gives
	\[
	h_i(T_i)
	=
	\sum_{m=0}^{\infty}\frac{N^m}{m!}
	\int_{\sigma_{\mathbb C_i}(T_i)}
	h_i^{(m)}(z)\,dE_i(z),
	\]
	with convergence in operator norm. Substituting
	\eqref{eq:Clifford intrinsic spectral integral} and using
	$h_i(T_i)=h(T)$ proves
	\eqref{eq:Clifford spectral system Taylor}.
\end{proof}

\begin{rem}[Intrinsic versus nonintrinsic spectral calculus]
	The restriction to intrinsic functions in
	Theorem~\ref{thm:Clifford Dunford realization} is essential if the
	functional calculus is to be expressed solely in terms of the spectral
	system $(E,L)$ on a right $\mathbb R_{p,q}$-module.
	Indeed, for an intrinsic function the restriction to every slice can be
	written as
	\[
	h_i(x+yi)=\alpha(x,y)+i\beta(x,y),
	\]
	with $\alpha$ and $\beta$ real-valued. Hence its spectral integral is
	reconstructed canonically from $E$ and $L$.
	
	For a general $\mathbb R_{p,q}$-valued slice
	hyperholomorphic function, however, the restriction to a fixed slice
	must first be decomposed into $\mathbb C_i$-valued components,
	\[
	f|_{\mathbb C_i}=\sum_A f_Au_A.
	\]
	The complex functional calculus applies to the functions $f_A$, while
	the Clifford coefficients $u_A$ have to be reassembled through the
	corresponding left multiplication operators. Thus the general
	nonintrinsic calculus requires additional left scalar structure, as in
	Section~\ref{sec:Clpq transfer calculus}, and is not determined by the
	right-module structure and the spectral system $(E,L)$ alone.
\end{rem}

\subsection{{Quaternionic normal operators and spectral systems}}

{Quaternionic normal spectral theory is already well developed.  Ghiloni--Moretti--Perotti constructed the continuous slice functional calculus and later the iqPVM spectral representation \cite{ghiloni2013slicefct,Ghiloni2017RMPsronopvm}; Alpay--Colombo--Kimsey established the bounded and unbounded normal spectral theorem based on the $S$-spectrum \cite{Alpay2016JMP}.  Viswanath's complex-symplectic reduction and spectral systems \cite{Viswanath1969PhD,Viswanath}, together with Gantner's one-sided intrinsic spectral integration \cite{Gantner2020MAMSintr}, provide complementary precedents.  The purpose of this subsection is only to identify how the abstract transfer of Section~5 appears inside these established normal theories.}

Let $V$ be a Hilbert right $\mathbb H$-module and let $T$ be a bounded normal operator on $V$.  Fix $i,j\in\mathbb S$ with $ij=-ji$.  Viewing $V$ as a complex Hilbert space over $\mathbb C_i$, $J:=R_j$ is an $\epsilon$-conjugation of type $-1$.

\subsubsection{{Spectral systems}}
Let $\mathscr B_S(\mathbb H)$ denote the $\sigma$-algebra of axially symmetric Borel sets on $\mathbb H$. Define $E_{\mathbb H}(\Delta):=\widetilde E(\Delta\cap\spc_i^{\geqslant})$ and decompose $V=V_0\oplus V_1$ as in Section~5.  The associated spectral orientation is
\[
L_E:=0_{V_0}\oplus\sqrt{-1}_{\Pi_E}|_{V_1}.
\]
Then $\ker L_E=V_0=\operatorname{Ran}E_{\mathbb H}(\mathbb R)$ and
$-L_E^2=E_{\mathbb H}(\mathbb H\setminus\mathbb R)$.  Thus $(E_{\mathbb H},L_E)$ has the standard spectral-system normalization of intrinsic quaternionic spectral theory. For an intrinsic $f$, write
$f(x+ri)=\alpha(x,r)+i\beta(x,r)$ for $r\geqslant0$,
and regard the real-valued functions $\alpha,\beta$ as axial
functions. The half-plane spectral integral then becomes
\[
f(T)=
\int_{\sigma_S(T)}\alpha(\lambda)\,dE_{\mathbb H}(\lambda)
+
L_E\int_{\sigma_S(T)}\beta(\lambda)\,dE_{\mathbb H}(\lambda).
\]

\subsubsection{{Compatible left complex multiplication}}
Gantner emphasizes that the full left multiplication appearing in the iqPVM approach is an additional structure from the point of view of a right quaternionic space \cite[Section~7]{Gantner2020MAMSintr}.  By contrast, the transfer formulas require only the more limited structural information encoded by the decomposition structure \((J,\Pi)\), rather than a full left quaternionic multiplication.  By Theorem~\ref{thm:hilbert spectral op thm} there is a projection $\Pi$ such that $(J,\Pi)$ is a decomposition structure, and Theorem~\ref{thm:cpt Sss} supplies the compatible complex structure $L=\sqrt{-1}_{\Pi}$ commuting with $J$.  This yields a compatible left $\mathbb C_i$-action.  A full left $\mathbb H$-multiplication, however, is not determined canonically by this complex action.

\begin{proposition}\label{prop:not full H left mult}
	{There exist two different left $\mathbb H$-multiplications on the same right quaternionic Hilbert space which induce the same decomposition structure $(J,\Pi_i)$.}
\end{proposition}
\begin{proof}
	{Take $V=\mathbb H^2$ with its standard right quaternionic Hilbert-space structure and let $L_q$ be componentwise left multiplication. Fix $i,j\in\mathbb S$ with $ij=-ji$, and put
		\[
		U=\begin{pmatrix}L_i&0\\0&\mathcal I\end{pmatrix},
		\qquad L'_q:=UL_qU^{-1}.
		\]
		Then $L'_i=L_i$, whereas $L'_j=\operatorname{diag}(-L_j,L_j)\neq L_j$.  Thus both left multiplications induce the same complex left multiplication $L_i$.  Since, for the complex structure $R_i$ and $J=R_j$, the associated projection is $\Pi_i=\frac12(\mathcal I-L_iR_i)$, both left multiplications determine the same pair $(J,\Pi_i)$.}
\end{proof}

\bigskip

\textbf{Declaration of AI assistance}

OpenAI's ChatGPT (GPT-6)  was used during the revision of this manuscript to assist with mathematical proof checking and English-language editing. The mathematical research and main results were developed by the authors. All AI-assisted suggestions and revisions incorporated into the manuscript were independently verified by the authors. The authors take full responsibility for the content and correctness of the manuscript.

\end{document}